\documentclass[leqno,11pt, a4]{amsart}

\usepackage{fullpage}
\usepackage{lineno}
\usepackage{graphicx} 
\usepackage[utf8]{inputenc}
\usepackage{amsthm}
\usepackage{amsmath}
\usepackage{color}
\usepackage{tikz-cd}
\usepackage{tikz}
\usetikzlibrary{calc}
\usepackage{mathtools}
\usepackage{mathrsfs}
\usepackage[shortlabels]{enumitem}
\usepackage{enumitem}
\usepackage{amsfonts}
\usepackage{amssymb}
\usepackage{hyperref}
\hypersetup{
	colorlinks=true,
	linkcolor=blue,
	citecolor=blue,
	urlcolor=blue,
	pdfauthor={Diego Corro and Gustavo May Custodio},
	pdftitle={Coxeter polar foliations}
}

\usepackage[normalem]{ulem}
\usepackage{comment}

\allowdisplaybreaks 

\newcommand{\lra}{\longrightarrow}
\newcommand{\mrm}{\mathrm}

\newcommand{\grad}{\mrm{grad}\;}
\newcommand{\R}{\mathbb R}
\renewcommand{\S}{\mathbb S}

\newcommand{\D}{\mrm{d}}
\newcommand{\FF}{\mathcal F}
\newcommand{\id}{\operatorname{Id}}
\newcommand{\GG}{\mathcal G}

\newcommand{\tube}{\mrm{Tub}}

\newtheorem{mtheorem}{Theorem}  
 
\newtheorem{mcorollary}[mtheorem]{Corollary}

\newtheorem{thm}{Theorem}[section]
\newtheorem{lem}[thm]{Lemma}
\newtheorem{prop}[thm]{Proposition}
\newtheorem{cor}[thm]{Corollary}

\theoremstyle{definition}
\newtheorem{definition}[thm]{Definition}
\newtheorem{example}[thm]{Example}
\newtheorem{rmk}[thm]{Remark}
\title{Coxeter Polar foliations}

\author[D. CORRO]{Diego Corro$^{*}$}
\address[D. CORRO]{School of Mathematics, Cardiff University, Cardiff, UK.}
\email{diego.corro.math@gmail.com}
\urladdr {www.diegocorro.com}
\thanks{$^{*}$Supported by a UKRI Future Leaders Fellowship [grant number MR/W01176X/1; PI: J Harvey]}

\author[G. MAY]{Gustavo May-Custodio$^{\dagger}$}
\address[G. MAY]{
	Dipartimento di Scienze Matematiche, Fisiche e Informatiche, Università degli studi di Parma, Parma, Italy}
\email{victorgustavo.maycustodio@unipr.it}
\thanks{$^\dagger$ Supported by ``National Group for Algebraic and Geometric Structures, and their Applications'' (GNSAGA - INDAM)}

\date{\today}

\usepackage[reftex]{theoremref}

\usepackage[normalem]{ulem}

\begin{document}

     \begin{abstract}
     We classify up to section-preserving diffeomorphism all Coxeter polar foliations, by giving a complete list of local invariants. In particular, this classification gives a complete classification of polar foliations on simply-connected manifolds. We also give a construction to lift metrics from the quotient space of a locally polar foliation.
    \end{abstract}
    
	\maketitle

	\section*{Introduction}

     A \emph{singular Riemannian foliation} is a decomposition of a Riemannian manifold into injectively immersed submanifolds called \emph{leaves}, which are locally equidistant, and moreover the tangent spaces of the leaves make a singular distribution, i.e. locally there exist smooth vector fields spanning the tangent spaces of the leaves. A large family of examples of singular Riemannian foliations is given by actions of Lie groups via isometries, known as \emph{homogeneous polar foliations}.

     When dealing with a singular Riemannian  foliation $(M,\FF)$, the \emph{basic} geometric objects on $M$, i.e. those that are constant along each leaf and thus induce corresponding geometric objects on the leaf space $M^\ast=M/\FF$, which is in general not a smooth manifold. But there are examples of singular Riemannian foliations $(M,\FF)$ for which there exists a totally geodesic submanifold $\Sigma$ which intersects all leaves in an orthogonal fashion known as a \emph{section}. These types of singular Riemannian foliations are known as \emph{polar foliations} and $\Sigma$ is called a \emph{section}. If $(M,\FF)$ is polar with section $\Sigma$, then the leaf space of $(M,\FF)$ is isometric to the quotient $\Sigma/W(\Sigma)$ for some discrete group of isometries $W(\Sigma)$ on $\Sigma$. In particular, $M^\ast$ is a Riemannian orbifold and moreover, the study of geometric objects on $M^\ast$ reduces to the study of $W(\Sigma)$-invariant objects on the smooth Riemannian submanifold $\Sigma$. Observe that polar foliations are also the ones for which the horizontal distribution over the leaves of maximal dimension can be integrated.

     Polar foliations have been extensively studied in the case when the foliation is induced by a Lie group $G$ acting by isometries, known as \emph{polar actions} (see for example \cite{Olmo,PalTerng88,Dadok85,Kollross-Lytchak,Gor-Kollross}). In this case the group $W(\Sigma)$ is a subgroup of $G$. Moreover, they have been classified up to an equivariant diffeomorphism by Grove and Ziller \cite{GroZi12}. They reduce the classification problem to the problem of classifying the so-called \emph{Coxeter polar actions}. These actions are the ones where $W(\Sigma)$ is generated by elements that act as reflections on $\Sigma$ along totally geodesic submanifolds, and there are no exceptional orbits of the $G$-action. 

     In the general context of polar foliations, we define a notion of Coxeter polarity as follows: we consider the universal Riemannian covering $\widetilde \Sigma$ of a section $\Sigma$. 
     Then there exists a group of isometries on $\widetilde \Sigma$, denoted by $\widetilde W(\Sigma)$,  which is determined by the immersion of $\Sigma$ and the foliation. We say that the polar foliation is \emph{Coxeter polar} if $\widetilde W (\Sigma)$ is generated by reflections along totally geodesic submanifolds consisting only of the preimages under $\widetilde \Sigma\lra \Sigma$ of points contained in singular leaves of $\FF$. We point out that this definition agrees with the one in \cite{GroZi12} when the leaf space is simply connected. We also point out that by \cite{Ale11} any polar foliation on a simply-connected manifold is Coxeter polar. 

Given a Coxeter polar foliation $(M,\FF)$, the leaf space $M^\ast$ is isometric to a closed chamber $C$ of $(\widetilde W,\widetilde \Sigma)$, a \emph{Coxeter domain} (see Section 3). We construct a system of invariants, called \emph{weights}, attached to each face of $C$ that contain both the information of the collapse of a regular leaf onto the singular leaves, and the geometry of the normal bundles of the singular leaves. When one face is incident to another, their weights must describe compatible local geometry. We formulate this requirement through two compatibility conditions. A Coxeter domain carrying weights that satisfy these conditions is said to be \emph{legally weighted}.

We are now in a position to state our main result.

    \begin{mtheorem}\th\label{MT: Classification}
    Let $(C,\mathcal D)$ be a legally weighted Coxeter domain. There exists a Coxeter polar foliation $(M(\mathcal D),\FF(\mathcal D))$ whose weighted leaf space is weight-preserving diffeomorphic to $(C,\mathcal D)$. Conversely, if $(M,\FF)$ is some Coxeter polar foliation whose weighted leaf space is weight-preserving diffeomorphic to $(C,\mathcal D)$, then $(M,\FF)$ is section-preserving foliated diffeomorphic to $(M(\mathcal D),\FF(\mathcal D))$.
    \end{mtheorem}

    As in \cite{GroZi12}, a key construction needed in the reconstruction of a manifold from the legally weighted domain is the lift of any Riemannian metric on the leaf space to a new Riemannian metric, making $(M,\FF)$ a singular Riemannian foliation again. In the homogeneous case this was done by Mendes \cite{Mendes16}, but we present an extension to singular Riemannian foliations which are locally polar. 

    A naive approach to proving a statement along the lines of \th\ref{MT: Lift of metric}, would be to make use of the existence of basic partitions of unity, see \cite{CoFePe23,MenRad19}, to do a weighted sum of Riemannian metrics defined locally. But as shown in \cite[Example 2.1.3]{delHoyoFernandes2018}, this approach fails in general, since the horizontal spaces defined locally may not agree on the overlaps. Thus the condition of local polarity is necessary in \th\ref{MT: Lift of metric}.

    In \cite[Section 3]{GroveWilkingYeager2019} Grove, Wilking and Yeager lift metrics of constant sectional curvature from the orbit space of a group action. Moreover, they point out that in the case when the orbit space is an orbifold, a similar strategy would prove that any Riemannian orbifold metric can be lifted. \th\ref{MT: Lift of metric} gives an independent  proof of this. Furthermore, our proof also preserves the local polarity of the foliation. We also point out that even though our proof follows the same strategy as the one of Mendes \cite{Mendes16}, there are several particular technicalities that need to be overcome, which do not appear in the homogeneous case.

    \begin{mtheorem}\th\label{MT: Lift of metric}
        Let $(M,\FF,\mathtt{g})$ be a locally polar foliation. For any orbifold metric $\mathtt h^*$ on $M^*$
			compatible with the given orbifold structure 
		(not necessarily equal to $\mathtt{g}^\ast$), there exists a Riemannian metric $\mathtt h_M$ on $M$ such that $\FF$ is a locally polar foliation on $(M,\mathtt h_M)$ and the induced metric $\mathtt h_M^*$ on $M^*$ coincides with $\mathtt h^\ast$. Moreover, the (local) sections for $(M,\FF,\mathtt h_M)$ coincide with the (local) sections for $(M,\FF,\mathtt g)$. Moreover, if $\mathtt h^*$ is complete, then $\mathtt h_M$ may be chosen to be a complete Riemannian metric on $M$, so that $(M,\FF)$ is a polar foliation.
    \end{mtheorem}

    As in the codimension 1 case, there exist inhomogeneous Coxeter polar foliations. For example, one can take the product of two inhomogeneous polar foliations of codimension 1. But using the description of the weights, we can exhibit also inhomogeneous polar foliations that are not a product of  polar foliations of codimension 1. 
    
    \begin{mcorollary}\th\label{MC: non homogeneous new example}
        There exists a closed smooth Riemannian manifold $M$ of dimension 16, that admits a codimension-two Coxeter polar non-homogeneous Riemannian foliation, which is not induced as a product of  polar foliations of codimension 1.
    \end{mcorollary}

    We point that that the inhomogeneous  singular Riemannian foliations on round spheres constructed in \cite{Ra14} are polar only when they are of codimension 1. This is because  polar foliations on spheres decompose as spherical joins of foliations on totally geodesic subspheres \cite{Terng85}. Moreover, for each spherical factor in the join, if the induced foliation  has codimension two, then it is homogeneous by \cite{Thorb91}. 

    The classification of singular Riemannian foliations has been done in certain cases. As mentioned above, \cite{GroZi12} gives a classification of homogeneous polar foliations. In \cite{CorroA}, codimension-two singular Riemannian foliations whose leaves are aspherical on simply-connected compact manifolds  were classified, showing that they are foliated diffeomorphic to polar actions by a torus. The classification of isoparametric hypersurfaces of the round sphere has been recently completed (see \cite{Chi09,Chi11,Chi11-2,Chi13,Chi20}). Polar actions on the sphere are the restrictions of polar representations. Irreducible polar representations were classified by Dadok in \cite{Dadok85}.
    By the work of Thorbergsson and Terng, this gives a complete classification of polar foliations on round spheres. 

     We point out that there are results on the study of polar foliations under geometric constraints. For example in \cite{MeyerPhd} it is proven that for a polar foliation, the presence of positive sectional curvature implies that the section is diffeomorphic to a sphere or a real projective space, and under extra assumptions on the codimension and singular leaves of the foliation more can be said about the diffeomorphism type of the foliation, or its cohomology ring. In \cite{KranichLytchakRadeschi2025} it was already proven that for a fixed dimension, and bounded diameter, sectional curvature, bounded fundamental group, and bounded diameter, there exists only finitely many different foliated diffeomorphism types of isoparametric foliations induced by  isoparametric functions on closed manifolds. Recall that  isoparametric foliations is a family of  polar foliations of codimension one. 

     Combining this with \th\ref{MT: Classification}, we conclude that under the same geometric constraints there is a finite family of legally weighted Coxeter chambers.

    Our manuscript is arranged as follows: In Section 1 we present all necessary preliminaries, including the description of $W(\Sigma)$. In Section 2, we present our proof of \th\ref{MT: Lift of metric} (see \th\ref{extendingthemetric}). In Section 3 we describe the geometry of the fundamental domain of a simply-connected Riemannian manifolds acted upon by a group of isometries generated by reflections.  In Section 4 we introduce the notion of Coxeter polar foliations, and describe the leaf spaces of general polar foliations. In Section 5 we introduce the definition of legal weights, and show that Coxeter polar foliations have such weights (see \th\ref{thm-geometric-compatibility}). In Section 6, we present the proof of \th\ref{MT: Classification} (see \th\ref{reconstruction thm}). In Section 7 we explain how our legal weights compare to other local invariants already present in the literature of polar foliations. As last in Section 8, we present the proof of \th\ref{MC: non homogeneous new example} (see \th\ref{ex-inhomogeneous-weighted-square}).

    \subsection*{Acknowledgments}\hfill\\
    The authors would like to thank Marcos Alexandrino for instructive conversations about polar foliations and for pointing out the geometry of chambers described in \cite{AKLM07} and \cite{GorLyt}.
    
	\section{Preliminaries}
	
	In this section we recall some well-known facts about singular Riemannian foliations. In particular we will discuss the holonomy of leaves, following \cite{MenRad19} and use this to describe the Slice Theorem which will be heavily used throughout this paper. We will also discuss some of the differential geometric properties of polar foliations; we refer the reader to \cite{Alex06,Alex07,Alex12}.
	
	\subsection{Singular foliations and transnormal systems}\label{sect srf}\hfill\\[1em]
	We start by recalling the basic definitions.
	
	\begin{definition}
		Let $M$ be a smooth Riemannian manifold and let $\FF$ be a partition of $M$ into connected immersed submanifolds (called leaves). 
		\begin{enumerate}[(1)]
			\item We say that $\FF$ is a \emph{smooth singular foliation} on $M$ if the $C^\infty(M)$-module $\mathfrak X_\FF$ of smooth vector fields on $M$ that are everywhere tangent to the leaves of $\FF$ acts transitively on $\FF$; i.e.\ for every $p\in M$ and every $v\in T_pM$ tangent to the leaf passing through $p$, there exists $X\in \mathfrak X_\FF$ such that $X(p)=v$. 
			
			\item  We say that $\FF$ is a \emph{transnormal system} if every geodesic that starts at a leaf of $\FF$ remains always orthogonal to every leaf it meets.
		\end{enumerate}
		
		If $\FF$ satisfies both conditions \emph{(1)} and \emph{(2)}, we say that $(M,\FF)$ is a \emph{singular Riemannian foliation}. For each $p\in M$ we will denote by $L_p$ the unique leaf of $\FF$ passing through $p$. The codimension of $\FF$, denoted by $\mrm{codim}\,\FF$ is the minimal codimension (in $M$) of the leaves of $\FF$. A leaf of $\FF$ is called \emph{regular} if it has maximal dimension (equivalently, minimal codimension); otherwise it is called \emph{singular}. We denote by $M_{\mrm{reg}}$ the union of all regular leaves and call it the \emph{regular stratum}. Furthermore, $(M,\FF)$ admits a Whitney stratification given by connected components of the union of leaves of the same codimension. We denote the strata of $(M,\FF)$ by $M_{(k)}$, where $k$ ranges over a countable set of indices. It is well-known that the restriction of $\FF$ to any stratum $M_{(k)}$ yields a regular Riemannian foliation (see \cite{Molino88}); whether the converse holds or not is still an open question. Nonetheless, a partial converse holds true (see \th\ref{lemma regular rf on strata}). Finally, we say that $\FF$ is \emph{closed} if every leaf of $\FF$ is a closed subset of $M$. When $\FF$ is closed, it follows that every leaf of $\FF$ is embedded.
		
	\end{definition}
	
	\begin{example}
		Let $M$ be a Riemannian manifold and let $H$ be a Lie group acting on $M$ by isometries. Then the decomposition $\FF\coloneqq \{H(x)\mid x\in M\}$ of $M$ into the $H$-orbits defines a singular Riemannian foliation on $M$. Any singular Riemannian foliation arising from such an orbit decomposition is said to be \emph{homogeneous}, otherwise it is called \emph{inhomogeneous}. If the $H$-action on $M$ is proper, then the singular Riemannian foliation it defines is closed. We point out that there are several examples of inhomogeneous singular Riemannian foliations (see for example \cite{Ra14}).  
	\end{example}

	Let $(M,\FF)$ be a singular Riemannian foliation. The leaf space $M^*$ is the set of equivalence classes given by the partition of $\FF$ endowed with the quotient topology, where the quotient map $\pi\colon M\lra M^*$ is called the  \emph{leaf projection map} and is given by $p\mapsto p^*$, where $p^*$ denotes the leaf $L_p$ passing through $p$ as an element of $M^*$.  The image of any set $A\subset M$ under $\pi$ will be denoted $A^*$. A subset $A\subset M$ is called \emph{saturated} if $A=\pi^{-1}(A^\ast)$; i.e.\ if $A$ is a union of leaves of $\FF$.

	Suppose now that the closed singular Riemannian foliation $(M,\FF)$ is full; i.e.\ for each leaf $L$, the normal exponential map is defined on some $\epsilon$-tube of the zero section in the normal bundle $\nu L$; i.e.\ $\exp^\perp\colon\nu^\epsilon L\lra M$ is defined and the image $\exp^\perp(\nu^\epsilon L)$ is saturated. Then $M^*$ inherits a metric space structure $d^\ast$. Moreover the leaf projection map $\pi\colon(M,d)\lra (M^*,d^*)$ is a submetry, i.e.\ for any $p\in M$ and every $r>0$, $\pi$ sends the open ball $B_r(p)$ of radius $r$ centered at $p$ onto the ball $B_r(p^*)$ of radius $r$ in $M^*$ centered at $p^*$. 
	
	Let $\FF$ be a closed, full singular Riemannian foliation on a Riemannian manifold $(M,\mathtt g)$. Fix a leaf $L$ of $\FF$. Since $L$ is closed, then $L$ is embedded in $M$. We denote by $\nu L$ the normal bundle of $L$ in $M$ (see \cite{Mendes16}). When $\epsilon$ is small enough, the normal exponential map $\eta\coloneqq \exp^\perp\colon\nu ^\epsilon L\lra M$ sends $\nu^\epsilon L$ diffeomorphically onto an open subset of $M$, which we call the \emph{$\varepsilon$-tubular neighborhood of }$L$ and we denote it by $U=\tube(L,\epsilon)$. Fix $p\in L$ and let $V=\nu_pL$. Denote by $V^\epsilon$ the $\epsilon$-ball centered at the origin in $V$ with respect to $\mathtt g_p$. We have that $\eta$ sends $V^\epsilon$ diffeomorphically onto the submanifold $S_p^\epsilon\coloneqq \eta\bigr(V^\epsilon \bigr)$ of $M$ called the \emph{$\varepsilon$-slice at }$p$.  We define a partition $\FF\vert_{S_p^\epsilon}$ of $S_p^\epsilon$ by the connected components of the intersections of the leaves of $\FF$ with $S_p^\varepsilon$. The Homothethic Transformation Lemma \cite[Lemma 6.2]{Molino88} implies that for any $p\in M$ and any non-zero $\vert\lambda\vert<1$, the homothetic transformation $h_\lambda\colon S_p^{\epsilon}\lra S_p^{\lambda\epsilon}$ defined as $\eta(v)\mapsto \eta(\lambda v)$ is a \emph{foliated diffeomorphism}, i.e.\ it sends the leaves of $\FF\vert_{S_p^{\epsilon}}$ onto leaves of $\FF\vert_{S_p^{\lambda\epsilon}}$. 
	
	\begin{definition}
		We consider the pullback of $\FF\vert_{S_p^\epsilon}$ on $\nu^\epsilon_p L$ via $\eta\vert_{\nu_p^\epsilon L}\colon\nu_p^\epsilon L\lra S_p^\epsilon$. By the Homothethic Transformation Lemma, we may extend this partition in a well-defined way to a partition $\FF_p$ of $V=\nu_pL$, where $\{0\}$ is a leaf. We call $(V,\FF_p)$ the \emph{infinitesimal foliation of $\FF$ at} $p$. Moreover, $\FF_p$ is a singular Riemannian foliation with compact leaves on the Euclidean space $(V,\mathtt g_p)$. 
	\end{definition} 
	\noindent Observe that since $\{0\}$ is a leaf of $\FF_p$ and $(V,\mathtt g_p, \FF_p)$ is a singular Riemannian foliation, then any leaf $\mathcal{L}_v\in \FF_p$ is contained in the sphere $\S^\perp_p(\|v\|)\subset V$. Thus, $\FF_p$ induces a singular Riemannian foliation $\FF_p(\|v\|)$ on the sphere $\S^\perp_p(\|v\|)$ with the round metric induced by $\mathtt g_p$. By the Homothethic Transformation Lemma, the foliations $(\S^\perp_p(\|v\|),\FF_p(\|v\|))$ and $(\S^\perp_p(\|w\|),\FF_p(\|w\|))$ are foliated diffeomorphic for any $v,w\in \nu_pL$. Moreover, the foliation $\FF_p$ can be recovered from $\FF_p(\|v\|)$. Thus, by abusing the notation, we set $(\S^\perp_p,\FF_p)\coloneq (\S^\perp_p(1),\FF_p(1))$ and refer to it also as the infinitesimal foliation of $\FF$ at $p$.
	
	\begin{rmk}
		A singular Riemannian foliation $\FF$ on an Euclidean space $(V,\langle \cdot ,\cdot  \rangle)$ is called an \emph{infinitesimal singular Riemannian foliation} if it is closed and $\{0\}$ is a leaf of $\FF$.
	\end{rmk}

	Let $\gamma\colon[0,1]\lra L$ be a piecewise $C^1$-continuous curve in a closed leaf $L$ with $p=\gamma(0)$ and $q=\gamma(1)$. There exists a foliated linear isometry $G_\gamma\colon\nu_{p}L\lra \nu_{q}L$, called a \emph{holonomy lift of $\gamma$}, such that for every $v\in \nu^\epsilon_{p}L$, we have that $\eta(G_\gamma(v))$ and $\eta(v)$ lie in the same leaf of $\FF\vert_U$ \cite[Corollary 15]{MenRad19}. We point out that there could be several different holonomy lifts of $\gamma$. However, if $L$ is a regular leaf, there is a unique holonomy lift $G_\gamma$ of $\gamma$ and it is given by normal parallel translation along $\gamma$.
	
	\begin{rmk}
		Consider two piecewise $C^1$-continuous curves $\gamma,\beta\colon[0,1]\lra L$ with the same initial point $p$,  and the same end point, and that are homotopic to one another in $L$. By the connectedness of the leaves of $\FF_p$, the composition  $G_\gamma\circ G_\beta^{-1}$ is an isometry that sends each leaf of $\FF_p$ to itself. In particular, when $\gamma\colon [0,1]\lra L$ is a loop at $p\in L$ that is null-homotopic in $L$, then $G_\gamma\colon\nu_pL\lra \nu_p L$ sends each leaf of $\FF_p$ to itself. 
	\end{rmk}
	
	Let $\mathrm O(V,\FF_p)$ denote the group of foliated linear isometries of the infinitesimal foliation $(V,\FF_p)$ and we denote by $\mathrm O(\FF_p)$ the normal subgroup of foliated linear isometries of $V$ that leave the foliation invariant; i.e.\ that preserve each leaf of $\FF_p$. The group $\mathrm O(V,\FF_p)/\mathrm O(\FF_p)$ can be identified with the group of bijections of the leaf space $V^*=V/\FF_p$ that may be lifted to foliated isometries of $(V,\FF_p)$. Indeed two foliated isometries $G_1,G_2\in \mathrm O(V,\FF_p)$ descend to the same bijection of $V^*$ if and only if $G_1\circ G_2^{-1}\in \mathrm O(\FF_p)$.
	
	One can show (see \cite{MenRad19} for details) that given a piecewise $C^1$-continuous curve $\gamma$ in $L$, any two holonomy lifts of $\gamma$ represent the same coset in $\mathrm O(V,\FF_p)/\mathrm O(\FF_p)$.  It follows that there is a group homomorphism $\varrho\colon\pi_1(L,p)\lra \mathrm O(V,\FF_p)/\mathrm O(\FF_p)$ given by $\varrho([\gamma])=[G_\gamma]$.
	\begin{definition}
		We denote by $\Gamma_p$ the image of $\pi_1(L)$ under the homomorphism $\varrho$. We call $\Gamma_p$ the \emph{leaf holonomy group} of $L$ at $p$.
	\end{definition} 
	\noindent There is a natural effective action of $\Gamma_p$ on the infinitesimal leaf space $V^*$ with finite orbits. It follows that $\Gamma_p$ is a finite group. Note that there is no natural action of $\Gamma_p$ on $V$, but the (compact) group $H_p\leqslant\mrm{O}(V,\FF_p)$ generated by all holonomy lifts of loops in $L$ and based at $p$ acts linearly on $V$. Of course, $\Gamma_p=H_p/(H_p\cap \mrm{O}(\FF_p))$. The group $H_p$ is called the \emph{group of holonomy lifts} at $p$. Mendes and Radeschi proved in \cite{MenRad19} the following slice theorem.
	
	\begin{thm}[The Slice Theorem {{\cite[Theorem A]{MenRad19}}}]\th\label{slice-theorem}
		Let $(M,\FF)$ be a closed, full singular Riemannian foliation. Let $L$ be a leaf with infinitesimal foliation $(V,\FF_p)$ at a point $p\in L$. There exists a principal $H_p$-bundle $\xi_p\colon P\lra L$ such that for $\epsilon>0$ small enough, the tubular neighborhood $U=\tube(L,\epsilon)$ with the induced foliation $\FF\vert_{U}$ is foliated diffeomorphic to the homogeneous bundle $E=P\times_{H_p} V^\epsilon$ over $L$ with the foliation $P\times_{H_p} \FF_p$.
	\end{thm}
	We point out that the construction of the principal bundle $P\lra L$ in the slice theorem is such that $E$ is isomorphic, as a disk bundle, to $\nu^\epsilon L$. Under this identification, the foliated diffeomorphism $E\lra U$ is given by the normal exponential $\eta\colon\nu^\epsilon L\lra U$. It follows that a neighborhood of $p^*$ in $M^*$ is homeomorphic to $V^*/\Gamma_p$. We record this fact in a proposition· for future reference.
	
	\begin{prop}
		The normal exponential map $\eta_p\coloneqq \exp_p^\perp\colon V^\epsilon \lra U$ induces a map $\overline \eta_p \colon (V^{\epsilon})^*\lra U^*$ that is invariant under the action of the leaf holonomy group $\Gamma_p$. Moreover, the induced map $\tilde \eta_p\colon (V^{\epsilon})^*/\Gamma_p\lra U^*$ is a homeomorphism.
	\end{prop}

	\subsection{Polar and locally polar foliations}\label{sect polar}\hfill\\[1em]
	A full singular Riemannian foliation $(M,\FF)$  with closed leaves is called a \emph{polar foliation} (\emph{locally polar}, resp.) if for every point $p\in M$ there is an immersed submanifold $\Sigma$ of $M$ that meets all the leaves of $\FF$ (all the leaves in a neighborhood of $p$, resp.) and does so orthogonally. A manifold $\Sigma$ as above is called a \emph{section} (\emph{local section}, resp.). Polar foliations are generalizations of the so called \emph{polar actions}. Another large class of examples of polar singular Riemannian foliations is given by \emph{isoparametric foliations}. We will denote a global section by $\Sigma$, and a local section by $\sigma$. It turns out that every local section, and consequently every global section, is totally geodesic; furthermore, if $\FF$ is polar, then every global section has the same Riemannian universal cover (see \cite{ToDi06}). Of course, a locally polar foliation on a complete Riemannian manifold is polar. Alexandrino showed in \cite{Alex06} that $(M,\FF)$ is locally polar if and only if the horizontal distribution $T\FF^\perp\vert_{M_0}$ on the regular stratum $M_{\mathrm{reg}}$ is integrable. In this section we will recall some of the basic properties of polar and locally polar foliations. We refer the reader to \cite{Alex06,Alex07,Alex12,AlexToben08,ToDi06} for more details on polar foliations.

	For the rest of this section, $(M,\FF)$ will be a locally polar foliation. Fix a leaf $L$ and a point $p\in L$.  The infinitesimal foliation $(V=\nu_pL_p,\FF_p)$ at $p$ is an isoparametric foliation and, therefore, polar. The sections of $(V,\FF_p)$ are the linear subspaces $T_p\Sigma$, where $\Sigma$ ranges over all local sections passing through $p$ (see \cite{Alex04}). Conversely, every section of $(V,\FF_p)$ is the tangent space at $p$ for some local section passing through $p$. The following is a relevant result of Alexandrino \cite{Alex04} to understand the local structure of a locally polar foliation. He proved it for a polar foliation on a complete Riemannian manifold, but the same proof extends to locally polar foliations.
	
	\begin{prop}[{{\cite[Proposition 2.1]{Alex04}}}]\th\label{Prop slice is union of sections}
		Let $(M,\FF)$ be a locally polar foliation and $S$ denote the slice $S=\eta_p(V^\epsilon)$ at $p\in M$. Then $S$ is the union of all local sections passing through $p$, and for every $q\in S$, the slice $S_q$ at $q$ is contained in $S$.
	\end{prop}
	
	\noindent We point out that this is not true in the non-polar setting, even in the homogeneous case, as the following example illustrates.
	
	\begin{example}
		Consider the diagonal action of $G=SO(3)$ on $M=\R^3\oplus \R^3$ and let $\FF$ be the singular Riemannian foliation given by the $G$-orbits. Let $p=(e_1,e_1)\in M$. 
			The reader can check that the tangent space of the orbit $G(p)$ at $p$ is $T_pG(p)=\{(v,v)\in \R^3\times \R^3\mid \langle v,e_1\rangle=0\}+p$, 
		and the slice at $p$ is the linear subspace $S_p=\{(u,v)\in M\mid u+v\in \R e_1\}$. Note that $q=(e_2,e_1-e_2)$ lies in $S_p$ and the slice $S_q$ at $q$ is not contained in $S_p$. Indeed, 
			the reader may check that $T_q G(q)=\{((a_1,0,a_3),(-a_1,-a_1,b_1-a_3))\mid a_1,a_3,b_1\in \R\}+q$, and the slice $S_q$  
		is given by $S_q=\{(u,v)\in M\mid  u\times e_2+v\times(e_1-e_2)=0\}$ and $x=(e_2,0)$ lies in $S_q$ but not in $S_p$. We also remark that the infinitesimal foliation $(V_z,\FF_z)$ is polar for every non-zero $z\in M$; however, there is no local section passing through $z$. 
	\end{example} 
	
	\th \ref{Prop slice is union of sections} and the fact that local sections are totally geodesic imply the following. 
	\begin{cor}\th\label{horizontal vectors}
		Let $(M,\FF)$ be a locally polar foliation and let $p\in M$. The foliated diffeomorphism $\eta_p\colon(\nu_p^\epsilon L_p,\FF_p)\lra (S,\FF\vert_S)$ onto the slice at $p$ sends horizontal tangent vectors in $(\nu_pL,\mathtt g_p)$ to horizontal tangent vectors in $(S,\mathtt g\vert_{S})$. 
	\end{cor}
	\begin{proof}
		Let $V^\epsilon= \nu_p^\epsilon L$ and let $\xi\in T_vV^\epsilon$ be a horizontal tangent vector with respect to $\mathtt g_p$. It follows from \th\ref{Prop slice is union of sections} that $\xi$ is tangent to some section $Y$ of $(V,\FF_p)$. We have that $Y=T_p\sigma$ for some local section $\sigma$ through $p$. Since local sections are totally geodesic, it follows that $(\mrm d\eta_p)_v(\xi)$ is tangent to $\sigma$ and is, therefore, horizontal with respect to $\mathtt g$.
	\end{proof}
	
	We now recall the construction of the Weyl pseudogroup  of a local section (see \cite{Alex06,ToDi06}). Let $L_0$ be a regular leaf of the locally polar foliation $(M,\FF)$ and let $\beta\colon [0,1]\lra L_0$ be a smooth curve and let $\sigma_i,\;i=0,1$ be the unique maximal local section passing through $p_i=\beta(i), \;i=0,1$. The composition $\eta\circ P_{[\beta]} \circ \eta^{-1}$, where $P_{[\beta]}$ is the parallel transport map along $\beta$, extends to a well-defined isometry $\varphi_{[\beta]}\colon V_0\lra V_1$, where $V_i$ is an open neighborhood of $p_i$ in $\sigma_i$. Since the set $M_r$ of regular points is open and dense in $M$, the restriction of $\FF$ to $M_r$ is a regular Riemannian foliation with closed leaves. It follows that each regular leaf has discrete  holonomy group (see \cite{Molino88}). Therefore, $\varphi_{[\beta]}$ depends only on the homotopy type of $\beta$. For any $x\in V_0$, we have that $\varphi_{[\beta]}(x)$ lies in the same leaf as $x$. The Weyl pseudogroup $W(\sigma)$ of a fixed section $\sigma$ is the pseudogroup of isometries generated by the set of local isometries
	\[
	\{\varphi_{[\beta]}\mid \beta \;\text{ is a curve in a regular leaf with }\; \beta(0),\beta(1)\in \sigma\}.
	\]
	Now, let $U$ be a sufficiently small tubular neighborhood of a (possibly singular) leaf $L$. Given any regular leaf $L_0$ contained in $U$, and any smooth curve $\beta\colon[0,1]\lra L_0$, the local isometry $\varphi_{[\beta]}$ restricts to an isometry $\sigma_0\lra \sigma_1$, where $\sigma_0$ and $\sigma_1$ are local sections contained in $U$, we will also denote this isometry by $\varphi_{[\beta]}$.  For any local section $\sigma$ contained in $U$, the group $W_U(\sigma)$ generated by the set
	\[
	\{\varphi_{[\beta]}\mid \beta \text{ is a curve in a regular leaf in $U$ with }\beta(0),\beta(1)\in \sigma\}
	\]
	is called the \emph{Weyl group of }$(\sigma,U)$. We clearly have that the $W_U(\sigma)$-orbit of a point $x\in \sigma$ equals the intersection $\sigma\cap L_x$. It follows that $\sigma/W(\sigma)$ is isometric to $U^*$. In particular, $M^*$ is a Riemannian orbifold. By the theory of isoparametric foliations (see \cite{PalTerng88,Terng85}) there exists a normal finite subgroup $R(\sigma)\subset W_U(\sigma)$, called \emph{the reflection subgroup of $\sigma$}, generated by reflections on $\sigma$, and satisfying $R(\sigma)(x)=\mathcal L_x\cap \sigma$ for all $x\in \sigma$; here $\mathcal L_x\in \FF\vert_S$ is the leaf passing through $x$ for the singular Riemannian foliation $\FF\vert_S$ on the unique slice $S\subset U$ containing $\sigma$.
	
	We finish this section by relating the Weyl group of a local section contained in a tubular neighborhood to the leaf holonomy group. We begin with the following lemma.
	
	\begin{lem}\th\label{lemma holonomy-weyl transf}
		Let $\gamma\colon[0,1]\lra L$ be a vertical curve joining $p$ to $q$ and let $G_\gamma\colon\nu_p L\lra \nu_q L$ be a holonomy lift of $\gamma$. Let $U$ be a small tubular neighborhood of $L$ and let $\sigma_0$ be any local section passing through $p$ and contained in $U$. Then, for any regular point $x\in \sigma_0$, there exists a vertical curve $\beta\colon [0,1]\lra L_x$ such that 
		\begin{enumerate}
			\item $\beta$ projects to $\gamma$ along the closest-point projection $\rho\colon U\lra L$.
			\item The holonomy lift $G_\gamma$ sends  $T_p\sigma_0$ onto $T_q\sigma_1$, where $\sigma_1$ is the unique local section in $U$ passing through $\beta(1)$.
			\item By means of the exponential map, the restriction of the holonomy lift $G_\gamma$ to $\sigma_0$ equals the local isometry $\varphi_{[\beta]}\colon\sigma_0\lra \sigma_1$; i.e.\ $ \varphi_{[\beta]} =(\eta\circ G_\gamma\circ \eta^{-1})\vert_{\sigma_0}$.
		\end{enumerate}
	\end{lem}
	
	\begin{proof}
		There exists a unique $\xi\in \nu_p^\epsilon L$ such that $x=\eta(\xi)$. For $t\in [0,1]$, we set $\gamma_t$ to be the restriction of $\gamma$ to the subinterval $[0,t]$. Choose a coherent family of holonomy lifts $\{G_{\gamma_t}\}$ as in \cite[Corollary 15]{Mendes16}. We define the curve $\beta(t)\coloneqq \eta\left(G_{\gamma_t}(\xi)\right)$. Item \emph{(1)} follows from the fact that $G_{\gamma_t}$ maps $\nu_pL$ onto $\nu_{\gamma(t)}L$.
		
		Now, recall that $V_0=T_p\sigma_0$ is the maximal subspace of $\nu_pL$ that is orthogonal to the leaf $\mathcal L_\xi$ through $\xi$ in $\FF_p$. Set $V_1=G_\gamma(V_0)$. Since $G_\gamma$ is a foliated linear isometry, it follows that $V_1$ is the maximal linear subspace of $\nu_qL$ orthogonal to the infinitesimal leaf through $G_\gamma(\xi)$ in $\FF_q$. Item \emph{(2)} now follows from \th\ref{horizontal vectors}.
		
		Finally, we prove item \emph{(3)}. Let $y\in \sigma_0$ be any point and let $\alpha\colon[0,1]\lra \sigma_0$ be the minimizing geodesic in $\sigma_0$ joining $x$ to $y$. In \cite[Lemma 4.6]{ToDi06}, T\"oben showed that there exists a unique map $H\colon[0,1]\times [0,1]\lra M$ that satisfies
		\begin{enumerate}[a)]
			\item $H(0,\cdot)=\beta$;
			\item $H(\cdot,0)=\alpha$;
			\item $t\mapsto H(s,t)$ is a vertical curve for every $s\in [0,1]$;
			\item $s\mapsto H(s,t)$ is contained in a local section for every $t\in [0,1]$.
		\end{enumerate}
		We define two maps $H_1,H_2\colon[0,1]\times [0,1]\lra M$. First, we let $\hat \alpha$ be the curve in $\nu_p^\epsilon L$ that exponentiates to $\alpha$; i.e.\ $\alpha(s)=\eta_p(\hat \alpha(s))$ for $s\in [0,1]$. We set  $H_1(s,t)=\eta\left( G_{\gamma_t}(\hat \alpha(s))\right)$ and $H_2(s,t)=\varphi_{[\beta_t]}(\alpha(s))$, where $\beta_t$ is the restriction to $[0,t]$. By construction, $H_2$ satisfies items a) to d). We claim that also $H_1$ satisfies items a) to d). Indeed, items a) to c) are satisfied immediately. We need only to prove item d). 
		
		Since $\alpha$ is contained in $\sigma_0$ and $\sigma_0$ is totally geodesic, it follows that $\hat \alpha$ is contained in $T_p\sigma_0$.  By item \emph{(2)}, we have that the curve $G_{\gamma_t}\circ \hat \alpha$ is completely contained in $T_{\gamma(t)}\sigma_t$ for some local section $\sigma_t$, which is the statement of Item d) above. Consequently, by uniqueness, $H_1(s,t)=H_2(s,t)$ for all $s,t\in [0,1]$. In particular, setting $s=t=1$, we have that $\varphi_{[\beta]}(y)=\eta \circ G_\gamma \circ \eta^{-1}(y)$. Since $y$ was arbitrary, we have that the equality in item \emph{(3)} holds.
	\end{proof}

	\begin{prop}\th\label{P: isomorphism of weyl and holonomy}
		Let $(M,\FF)$ be a locally polar foliation. Let $p\in M$ and let $U$ be a small tubular neighborhood of the leaf $L$ through $p$. Let $\sigma$ be a local section contained in $U$. There exists an isomorphism $\Theta\colon W(\sigma)/R(\sigma)\lra \Gamma_p$.
	\end{prop}
	\begin{proof}
		Let $\beta\colon[0,1]\lra L_0$ be a curve in a regular leaf $L_0\subset U$ so that $\varphi_{[\beta]}$ is an element of $W(\sigma)$. Let $\gamma\colon[0,1]\lra L$ be the projected curve $\gamma=\rho\circ \beta$, where $\rho\colon U\lra L$ is the nearest point projection. 
			Observe that $\varphi_{[\beta]}$ is an isometry from $\sigma$ onto itself. Since $\sigma$ is contained in the slice  $S=S_p$ at $p$, and $S_p=\rho^{-1}(p)$. Thus, we have that $\rho(\beta(1))=p$. 
		We set $\Theta\left([\varphi_{[\beta]}]\right)=[G_\gamma]$. We point out that both $G_{\gamma}$ and $\varphi_{[\beta]}$ descend to bijections of the quotients $V^*=\nu_pL^*$ and $\sigma/R(\sigma)$, respectively. Since $(V,\FF_p)$ is an isoparametric foliation, we have that the immersion $T_p\sigma\hookrightarrow V$ induces an isometry $T_p\sigma/R(\sigma)\lra V^*$ (see \cite{Terng85}). Moreover, the restriction of $\eta_p$ to $T_p\sigma$ yields an homeomorphism $T_p\sigma/R(\sigma)\lra\sigma/R(\sigma)$. Therefore, we may identify, up to homeomorphism, $V^*$ with $\sigma/R(\sigma)$. Under this identification both the class $[G_\gamma]$ and the coset $[\varphi_{[\beta]}]$ define the same bijection of $V^*\cong \sigma/R(\sigma)$. That is, for all $x=\eta_p(\xi)\in \sigma$, $\varphi_{[\beta]}(x)$ and $\eta_p(G_\gamma(\xi))$ lie in the same leaf of $\FF\vert_S$. Indeed, there is a partition $0=t_0<t_1<\dots<t_k=1$ of the interval $[0,1]$ for which $\gamma_i\coloneqq \gamma\vert_{[t_{i-1},t_i]}$ is contained in a plaque $P_i$ of $L$ over which $\nu P_i$ admits a trivialization with respect to the structure group $H_p$. The distinguished tubular neighborhood $U_i\coloneqq \eta ( \nu P_i)$ has a natural foliation $(U_i,\FF\vert_{U_i})$ that is foliated diffeomorphic to $(P_i\times V, P_i\times \FF_p)$ and the diffeomorphism sends the slice $(S_i,\FF\vert_{S_i})$ at $q_i\coloneqq \gamma(t_{i-1})$ onto $\{q_i\}\times (V,\FF_p)$. Now set $\alpha(t)=\varphi_{[\beta_t]}(x)$, where $\beta_t$ denotes the restriction of $\beta$ to $[0,t]$, and $\lambda(t)=\eta(G_{\gamma_t}(\xi))$, where $\gamma_t$ is the restriction of $\gamma$ to $[0,t]$. Note that $\alpha(0)=\lambda(0)=x$. Suppose that $\alpha(t_{i-1})$ and $\lambda(t_{i-1})$ lie in the same infinitesimal leaf of $\FF_{q_i}$. Then, by the connectedness of the leaves, $\alpha(t_i)$ and $\lambda(t_i)$ lie in the same leaf of $\FF\vert_{U_i}$. Since both $\alpha(t_{i})$ and $\lambda(t_i)$ lie in $S_{i+1}$ by construction, we see that $\alpha(t_i)$ and $\lambda(t_i)$ lie in the same leaf of $\FF\vert_{S_{i+1}}$. Therefore, by induction, $\alpha(1)=\varphi_{[\beta]}(x)$ and $\lambda(1)=\eta_p(G_\gamma(\xi))$ lie in the same leaf of $\FF \vert_{S}$.
		
		We show that $\Theta$ is well-defined. Suppose that $\beta'$ is a curve in $L_0$ such that $\varphi_{[\beta']}=\varphi_{[\beta]}\cdot r$ for some $r\in R(\sigma)$. Let $\gamma'=\rho\circ \beta'$. Since elements of $R(\sigma)$ leave the foliation $\FF\cap \sigma$ invariant, then $[G_\gamma]$ and $[G_{\gamma'}]$ define the same bijection on the infinitesimal leaf space $V^*$.
		Thus $\Theta$ is a well-defined group homomorphism, since the group operation is given by concatenation of curves. 
		
		Now we show that $\Theta$ is a group isomorphism. Surjectivity is immediate by the definition of $\Theta$ and \th\ref{lemma holonomy-weyl transf}, thus we need only to prove injectivity. Suppose that $\Theta[\varphi_{[\beta]}] =[\mathrm{Id}]\in \Gamma_p$. That means that  $[\varphi_{[\beta]}]$ descends to the trivial bijection on $V^*$. Recall that reflections act transitively over all Weyl chambers of $W(\sigma)$ in $\sigma$. Thus, up to composing with reflections in $R(\sigma)$, we may assume that $\varphi_{[\beta]}$ sends a closed Weyl chamber $C$ onto itself. Since the projection $\pi_\sigma\colon\sigma\lra \sigma/R(\sigma)$ restricts to an isometry $\mathrm{int}(C)\lra (V_\mrm{reg})^*$ and $\varphi_{[\beta]}^\ast\colon V^\ast \lra V^\ast$ is the identity by hypothesis, then $\varphi_{[\beta]}\vert_C\colon C\lra C$ is the identity. This is because, over $\mathrm{int}(C)$, if $\varphi_{[\beta]}(c)\neq c$, then we have that $\varphi_{[\beta]}^\ast(c^\ast)\neq c^\ast$ which is a contradiction. It follows that $\varphi_{[\beta]}$ is the identity as an isometry $\sigma\lra \sigma$. Indeed, it is well known that an isometry is determined by its value and differential at a point (see \cite{doCarmo}), but $\varphi_{[\beta]}$ is the identity on an open subset of its domain.
	\end{proof}

		With this isomorphism between $W(\sigma)/R(\sigma)$ and $\Gamma_p$, for a local section through $p$, and the fact that $R(\sigma)$ and $\Gamma_p$ are finite, we obtain the following corollary.
	
	\begin{cor}
			For a local section $\sigma$ of a locally polar foliation, 
		the Weyl group $W(\sigma)$ is finite.
	\end{cor}
	
	\section{Lifting the metric}

	In this section we consider a locally polar foliation $\FF$ on the Riemannian manifold $(M,\mathtt g)$. Since, locally, the leaf space $M^*$ is isometric to the quotient of a local section by a finite group, we obtain an orbifold structure on $M^*$, which we fix. We prove the following.
	
	\begin{thm}\th\label{extendingthemetric}
		Let $(M,\FF,\mathtt{g})$ be a locally polar foliation. For any orbifold metric $\mathtt h^*$ on $M^*$ compatible with the given orbifold structure 
		(not necessarily equal to $\mathtt{g}^\ast$), there exists a Riemannian metric $\mathtt h_M$ on $M$ such that $\FF$ is a locally polar foliation on $(M,\mathtt h_M)$ and the induced metric $\mathtt h_M^*$ on $M^*$ coincides with $\mathtt h^\ast$. Moreover, the (local) sections for $(M,\FF,\mathtt h_M)$ coincide with the (local) sections for $(M,\FF,\mathtt g)$. Moreover, if $\mathtt h^*$ is complete, then $\mathtt h_M$ may be chosen to be a complete Riemannian metric on $M$, so that $(M,\FF)$ is a polar foliation.
	\end{thm}
	
	Since this theorem deals with a change of metric on an existing singular Riemannian foliation, the following lemma is relevant.
	
	\begin{lem}[{{\cite[Proposition 2.14]{Ale10}, cf.\ \cite[Proposition 6.4]{Molino88}}}] \th\label{lemma regular rf on strata}
		Let $(M,\FF)$ be a singular Riemannian foliation with respect to a metric $\mathtt g$ on $M$. If $\tilde{\mathtt g}$ is another metric on $M$ for which $(M^{(k)},\FF\vert_{M^{(k)}})$ is a regular Riemannian foliation with respect to $\tilde{\mathtt g}$, for all strata $M^{(k)}$, then $(M,\FF)$ is a singular Riemannian foliation with respect to $\tilde{\mathtt g}$.
	\end{lem}
	
	\subsection{Proof of Theorem~\ref{extendingthemetric}}
	
	We start by arguing locally. Let $p\in M$ be arbitrary. Let $L=L_p$ be the leaf passing through $p$ with infinitesimal foliation $(V=\nu_pL,\FF_p)$ and let $\sigma$ be some local section passing through $p$ with Weyl group $W=W(\sigma)$. Since $(W,\sigma)$ is an orbifold chart for $M^*$ over a neighborhood $U^*$ of $p^*$, the metric $\mathtt h^*\vert_{U^*}$ lifts to a $W$-invariant Riemannian metric $\mathtt h_\sigma$ on $\sigma$. Let $X=T_p\sigma$ and denote by $X^\epsilon$ the $\epsilon$-ball in $X$ centered at the origin.
	
	By shrinking $\sigma$ if necessary, we may assume that $W$ fixes $p$ and therefore $W$ acts linearly, effectively and isometrically on $(X,\mathtt g_p\vert_X)$. We have that the normal exponential $\eta_p\colon\nu_p^\epsilon L\lra M$ restricts to a $W$-equivariant diffeomorphism $\eta_\sigma\colon X^\epsilon \lra \sigma$ and the pullback metric $\eta_\sigma^*\mathtt h_\sigma$ on $X^\epsilon$ extends to a $W$-invariant Riemannian metric $\mathtt h_X$ on $X$. Since $W$ contains a finite group $R=R(\sigma)$ generated by reflections, the Hessian Theorem \cite[Theorem 4.1]{Mendes16} implies that $\mathtt h_X$ is of the form  $\mathtt h_X=\sum_ia_i\,\mathrm{Hess}(b_i)$, where the $a_i$'s and the $b_i$'s are smooth $R$-invariant functions on $X$, and the Hessian is with respect to the flat metric $\mathtt g_p\vert_X$. Keeping in mind that $(V,\FF_p,\mathtt g_p)$ is an isoparametric foliation with section $X$, the functions $a_i$ and $b_i$, respectively, on $X$ extended uniquely to smooth functions $A_i$ and $B_i$, respectively, on $V$ that are constant along the leaves of $\FF_p$ (see \cite[Theorem 1.2]{AleGod07}, cf.\ \cite[Theorem 4.15]{PaTe87} and \cite[Theorem C]{Terng85}). Next, we define the symmetric $(0,2)$-tensor field $\mathtt h_V'$ on $V$ by $\mathtt h_V'=\sum_i A_i\,\mathrm{Hess}(B_i)$, where the Hessian is with respect to $\mathtt g_p$. The following lemmata say that, by choosing $\epsilon$ small enough, $\mathtt h_V'\vert_V^{\epsilon}$ is a Riemannian metric that is compatible with $(V^\epsilon,\FF_p\vert_V^\epsilon)$.
	
	\begin{lem}\th\label{propertiesofhV}
		The tensor field $\mathtt h'_V$ on $V$ satisfies
		\begin{enumerate}[(i)] 
			\item\label{propertiesofhV i} Let $Z$ and $\xi$ be tangent vectors of $V$. If $Z$ is vertical and $\xi$ is horizontal (in the Euclidean metric $\mathtt g_p$), then $\mathtt h_V'(Z,\xi)=0$.
			\item\label{propertiesofhV ii} $\mathtt h'_V$ is invariant under the action of $\mathrm O(\FF_p)$.
			\item\label{propertiesofhV iii} Let $\sigma_0$ and $\sigma_1$ be two local sections passing through $p$ with tangent spaces $Y_0=T_p\sigma_0$ and $Y_1=T_p\sigma_1$ at $p$, respectively. For any transformation $\varphi _{[\beta]}\colon\sigma_0\lra \sigma_1$ as in Section \ref{sect polar}, we have that $\phi_{[\beta]}^*(\mathtt h_V'\vert_{Y_1})=\mathtt h_V'\vert_{Y_0}$, where $\phi_{[\beta]}=(\mrm d \varphi_{[\beta]} )_p\colon Y_0\lra Y_1$.
			\item\label{propertiesofhV iv} $\mathtt h'_V$ is positive definite in a neighborhood of the origin in $V$.
		\end{enumerate}
	\end{lem}
	\begin{proof}
		The proof of \ref{propertiesofhV i} is completely analogous to the proof in the homogeneous case, which can be found in \cite[Section 4]{Mendes16}. For the sake of completeness and ease of reading, we reproduce its proof here.  It suffices to assume that $\mathtt h_V'=A \mrm{Hess}(B)$ for two basic functions $A,B\in C^\infty(V)^{\FF_p}$. Let $Z,\xi\in T_vV\cong V$. Suppose that $Z$ is vertical and $\xi$ horizontal (with respect to $\mathtt g_p$). We may extend $Z$ and $\xi$ to parallel vector fields on $V$ (with respect to $\mathtt g_p$) that we still denote by $Z$ and $\xi$. By \th\ref{Prop slice is union of sections}, there is some section $Y$ on $(V,\FF_p)$ such that $v\in Y$ and $\xi(v)$ is tangent to $Y$. Let $f\coloneqq\D B(Z)$. Since $Z(v)$ is vertical and $Y$ is a linear subspace of $V$, we have that $Z(w)$ is vertical for all regular points $w\in Y$. Keeping in mind that $B$ is constant along the leaves, it follows that $f\equiv 0$ on the set of regular points of $Y$, which is dense in $Y$. Therefore, $f$ vanishes identically on $Y$. Now we compute: $\mrm{Hess}(B)_v(Z(v),\xi(v))=df(\xi(v))=0$, since $\xi(v)$ is tangent to $Y$. This proves item \ref{propertiesofhV i}.
		
		To prove \ref{propertiesofhV ii} we again assume that $\mathtt h_V=A\mrm{Hess}(B)$ as above. An element $g\in \mathrm O(\FF_p)$ is a linear foliated isometry $g\colon (V,\mathtt g_p)\lra 
		(V,\mathtt g_p)$ that sends each leaf of $\FF_p$ to itself. Moreover, by construction, we have $B\circ g=B$ and $A\circ g =A$. A direct computation using the linearity of $g$ shows that $\mrm{Hess}(B)=g^*\mrm{Hess}(B)$, and therefore $g^*\mathtt h_V=\mathtt h_V$. This completes the proof of \ref{propertiesofhV ii}.
		
		Now we prove \ref{propertiesofhV iii}. First, assume that $\beta$ is contained in the slice $S=\eta(V)$ at $p$. Therefore  $\eta^{-1}\circ \beta\colon[0,1]\lra \mathcal L'$ is contained in the same infinitesimal leaf $\mathcal L'$ of $\FF_p$. By construction, $\phi_{[\beta]}$ is a linear foliated isometry with respect to the induced flat metrics $g_p$ and the disconnected foliations given by the orbits of the respective reflection groups. It suffices to assume that $\mathtt h_V'=A\,\mrm{Hess}(B)$ for some two smooth basic functions $A,B$. Since $\phi$ is linear, as in the proof of \ref{propertiesofhV ii}, we have that $\phi_{[\beta]}^*(\mathtt h_V'\vert_{Y_1})=(A\vert_{Y_1}\circ \phi_{[\beta]})\cdot \mrm{Hess} (B\vert_{Y_1}\circ \phi_{[\beta]})$. The fact that $\phi_{[\beta]}$ is foliated implies that $A\vert_{Y_0}=A\vert_{Y_1}\circ \phi_{[\beta]}$ and $B\vert_{Y_0}=B\vert_{Y_1}\circ \phi_{[\beta]}$. The statement follows. 
		
		Now we consider the general case where $\beta\colon[0,1]\lra M$ are not necessarily contained in the slice at $p$. Note that any two local sections that are contained in the same slice can be mapped to one another by some $\varphi_{[\beta']}$, where $\beta'$ is contained in the slice. Therefore, by the discussion in the previous paragraph, we may assume that both $Y_0$ and $Y_1$ coincide with $X=T_p\sigma$. That is, $\phi_{[\beta]}$ is an element of the Weyl group $W$. Moreover, by construction, $\mathtt h_V'\vert_{X}=\mathtt h_X$ is $W$-invariant. Thus, we have proved \ref{propertiesofhV iii}.

		We point out that \ref{propertiesofhV iii} implies, in particular, that $\mathtt h_V'(\xi,\xi)>0$ for all non-zero tangent vectors $\xi$ that are tangent to some section, since $h_X$ is positive definite on $X$ and $\mathtt h_V'\vert_X=\mathtt h_X$. Since $\{0\}$ is a leaf of $\FF_p$, by \th \ref{Prop slice is union of sections} we have that $T_0V\cong V$ is the union of all sections $Y$ of $\FF_p$. Hence, we have that $\mathtt h_V'(\xi,\xi)$ is positive for all $\xi\in T_0V$. This implies that $h_V'$ is positive definite at $0$. Now \ref{propertiesofhV iv} follows from the fact that positive definiteness of a symmetric bilinear form is an open condition.
	\end{proof}
	
	\begin{lem}\th\label{lem hV is foliated}
		Let $\mathtt h_{V^\epsilon}$ denote the restriction of $\mathtt h_V'$ to $V^\epsilon$ and let $\FF_p^\epsilon=\FF_p\vert_{V^{\epsilon}}$. For $\epsilon$ small enough, $(V^\epsilon,\FF_p^\epsilon,\mathtt h_{V^\epsilon})$ is a polar foliation.
	\end{lem}
	\begin{proof} We start by showing that $(V^\epsilon,\FF_p^\epsilon,\mathtt h_{V^\epsilon})$ is a singular Riemannian foliation. By \th\ref{lemma regular rf on strata}, we need only to prove that the restriction of $\FF_p^\epsilon$ to any stratum $V_{(k)}^\epsilon$ of $V^\epsilon$ is a regular Riemannian foliation with respect to $\mathtt h_V'$. It is well known that a ·regular foliation is Riemannian if and only if the metric is bundle-like;
		i.e.\ for any vertical vector field $Z$, the Lie derivative of horizontal component $\mathtt{h}^h$ of the  Riemannian metric along $Z$  is zero \cite[Theorem 1.2.1]{GromollWalschap}. Hence, it suffices to show that $(\mathfrak  L_Z\mathtt h_{V}')(\xi_1,\xi_2)=0$ for any vertical vector field $Z$ and any horizontal (with respect to $\mathtt h_V'$) tangent vectors $\xi_1,\xi_2\in T_vV^\epsilon _{(k)}$, where $\mathfrak L_Z$ denotes the Lie derivative along $Z$. 
		
		First of all, by \th\ref{propertiesofhV} \ref{propertiesofhV i}, $\xi_1$ and $\xi_2$ are also horizontal with respect to $\mathtt g_p$. Therefore, we may extend $\xi_1$ and $\xi_2$ to horizontal vector fields $\tilde \xi_1$ and $\tilde \xi_2$ on $V^\epsilon_{(k)}$ which are basic with respect to $\mathtt g_p$. Denoting by $\nabla$ the Levi-Civita connection on $V^\epsilon_{(k)}$ with respect to $\mathtt g_p$, we compute:
		\begin{align*}
			(\mathfrak  L_Z\mathtt h_{V}')(\xi_1,\xi_2)&=Z\left( \mathtt h_V'(\tilde \xi_1,\tilde \xi_2)\right)(v) -\mathtt h_V'\left([Z,\tilde \xi_1](v), \xi_2\right)-\mathtt h_V'\left(\xi_1,[Z,\tilde\xi_2](v)\right) \\
			&=Z\left( \sum_i A_i \,\mrm{Hess}(B_i)(\tilde \xi_1,\tilde \xi_2) \right)(v)\\
			&= \sum_i A_i(v) \cdot Z\left( \tilde \xi_1(\tilde \xi_2(B_i))-\nabla_{\tilde \xi_1} \tilde \xi_2(B_i)  \right)(v).
		\end{align*}
		In the first equality, the last two terms vanish by \th\ref{propertiesofhV} \ref{propertiesofhV i} because both $\tilde \xi_1$ and $\tilde \xi_2$ are basic (with respect to $\mathtt g_p$), $Z$ is vertical and, therefore, both $[Z,\tilde \xi_1]$ and $[Z,\tilde\xi_2]$ are vertical. Now, clearly, $\tilde \xi_1(\tilde \xi_2(B_i))$ is a basic function; since  
			any local section is totally geodesic with respect to $\mathtt{g}_p$, 
		it follows that $\nabla_{\tilde \xi_1} \tilde \xi_2(B_i)$ is also basic. It follows that every term in the last equality vanishes because $Z$ is vertical. We conclude that $(V^\epsilon,\FF_p^\epsilon,\mathtt h_{V^\epsilon})$ is a singular Riemannian foliation.
		
		Finally, we note that by \th\ref{horizontal vectors}, both $(V^\epsilon,\FF_p^\epsilon,\mathtt h_{V^\epsilon})$ and $(V^\epsilon,\FF_p^\epsilon,\mathtt g_p)$ have the same horizontal distribution on the regular stratum. Since this horizontal distribution is integrable, it follows that $(V^\epsilon,\FF_p^\epsilon,\mathtt h_{V^\epsilon})$ is polar, as sections are defined globally on $V$.
	\end{proof}
	
	Now let $[G_{1}],\dots,[G_m]$ be the (finitely many) elements of $\Gamma_p$. Let us fix the representatives $G_1,\dots,G_m$. We define the new (0,2)-tensor $\mathtt h_V$ on $V$ by
	\[
	\mathtt h_V\coloneqq \frac 1 m \sum_{i=1}^m G_i^*\mathtt h_V'.
	\]
	Since each $G_i$ is a linear foliated diffeomorphism of $V$ onto itself, we have that both \th\ref{propertiesofhV} and \th\ref{lem hV is foliated} hold for $\mathtt h_V$; in particular, $\mathtt h_V\vert_X=\mathtt h_X$.  By \th\ref{propertiesofhV} \ref{propertiesofhV ii} $\mathtt{h}_V$ is invariant under the action of $\mrm{O}(\FF_p)$. Now recall that  $H_p$ is a finite disjoint union of copies of a subgroup of $\mathrm{O}(\FF_p)$ (see Section \ref{sect srf}). Thus by the construction (i.e.\ by taking average under $G_i$ that represents a connected component of $H_p$), $\mathtt h_V$ is $H_p$-invariant. Now, by \th\ref{slice-theorem}, there exists a principal $H_p$-bundle $P$ over $L$ such that $E=P\times_{H_p}V^\epsilon$, together with the singular foliation $\FF_E=P\times_{H_p}\FF_p$, is foliated diffeomorphic to a tubular neighborhood $U$ of $L$. Let $\mathtt h_P$ be any $H_p$-invariant metric on $P$.
	We remark that, since $H_p$ is compact, $\mathtt h_P$ can be chosen to be complete (see \cite[Proposition 2.1]{BilMayMin25}). 
	The metric $\mathtt h_P\oplus \mathtt h_V$ on $P\times V^\epsilon$, descends to a Riemannian metric $\mathtt h_E$ on $E$  for which $(E,\FF_E,\mathtt h_E)$ is a polar singular Riemannian foliation (see \cite[Proposition 19]{MenRad19}). Identifying $E$ with $U$, we obtain a new metric $\mathtt h_U$ on $U$. Summing up, we have proved the following.
	\begin{prop}\th\label{localextendingthemetric}
		For any $p\in M$ there exists $\epsilon>0$, depending on $L_p$,  
		such that there is a Riemannian metric $\mathtt h_{U}$ on the tubular neighborhood $U=\mathrm{Tub}(L_p,\epsilon)$ that lifts the original orbifold metric $\mathtt h\vert_{U^*}$ on $U^*$ with respect to the quotient map $\pi_U\colon(U,\FF\vert_U)\lra U^*$ and such that the horizontal tangent vectors with respect to $\mathtt h_U$ coincide with the horizontal tangent vectors with respect to $\mathtt g\vert_U$. 
		Moreover, $\mathtt h_U$ induces a complete Riemannian metric on each leaf $L'$ contained in $U$.
	\end{prop}
	
	Let us now cover $M$ with a locally finite open cover ${U_\alpha}$ such that each $U_\alpha$ is a small enough tubular neighborhood of a leaf $L_\alpha$ of $\FF$, so that \th\ref{localextendingthemetric} holds on $U_\alpha$. Let $\mathtt h_\alpha$ be the Riemannian metric on $U_\alpha$ as in \th\ref{localextendingthemetric}. Then, by using a basic partition of unity $\{f_\alpha\}$ subordinated to $\{U_\alpha\}$ (see \cite[Lemma 3.6]{CoFePe23}), we may glue these metrics to yield a metric $\mathtt h_M=\sum_\alpha f_\alpha \mathtt h_\alpha$ on $M$ for which the leaves of $\FF$ are locally equidistant. Therefore, $(M,\FF,\mathtt h_M)$ is a singular Riemannian foliation. Since on each $U_\alpha$, the horizontal vectors coincide with the original horizontal vectors, we have that $\FF$ is locally polar with respect to $\mathtt h_M$.   
	Finally, we claim that if $\mathtt h^\ast$ is complete, then $\mathtt h_M$ is complete. 
	Indeed, in this case the leaves are complete submanifolds of $M$  and $M^\ast$ is complete. We prove that $M$ is sequentially complete. This suffices. Let $\{x_n\}$ be a Cauchy sequence in $M$. Since $M^\ast$ is complete it follows that the projected sequence $\{x_n^\ast\}$ converges in $M^\ast$, say $x_n^\ast\lra y^\ast$ for some $y\in M$. Let $\alpha$ be an index such that $y\in U_\alpha$ and $f_\alpha >c\geq 0$ in a neighborhood of $y$. We may assume that $\{x_n\}\subset U_\alpha$. Note that $U_\alpha$ is foliated diffeomorphic to an associated bundle $P\times_{H_p}V^\epsilon$. In this model $\mathtt h_\alpha$ is of the form $\mathtt h_P\times_{H_p}\mathtt h_V\vert_{V^\epsilon}$. We may modify $\mathtt h_V$ so that it remains unchanged on $V^\epsilon$ and coincides with the standard Euclidean metric outside a compact subset of $V$ containing $V^\epsilon$. In this way $(P\times_{H_p}V,\mathtt h_P\times_{H_p}\mathtt h_V)$ is a complete metric space and $U$ is a tubular neighborhood of the central leaf $P\times_{H_p}\{0\}$. Hence, $x_n\lra x$ for some $x\in P\times_{H_p}V$. Since $x_n^\ast\lra y^\ast$, we have that $x$ and $y$ lie in the same leaf of $P\times_{H_p}\FF_p$. Since $U$ is saturated and $y\in U$, we have that $x\in U$ and therefore $x_n\lra x$ in $M$.·
	  	
	\hfill \qed
	
	\begin{rmk}\th\label{remark leaves are complete subspaces}
		Observe that by construction for each leaf $L$, the metrics $\mathtt h_\alpha$ restrict to a complete metric $\mathtt h_\alpha\vert _L$. After gluing, the final metric on $M$ is of the form $\mathtt h_M=\sum_{\alpha} f_\alpha \mathtt h_\alpha$, where each $f_\alpha$ is a non-negative smooth function that is constant along the leaves and $\sum_\alpha f_\alpha =1$; In particular, each $f_\alpha$ is constant along $L$. Therefore, $\mathtt h_M\vert_L$ is a convex sum of complete metrics on $L$. Thus, the restricted metric  $(\mathtt{h}_M)|_L$to each leaf $L$ is a complete metric on $L$.
	\end{rmk}

	\section{Chambers}\label{sect corners}
	
	In this section we define the chambers, the objects that are the candidates for the leaf space of a Coxeter polar foliation. We begin by recalling some concepts of Riemannian manifolds with corners. Afterwards, we analyze the chambers that are realized as fundamental domains of reflection group actions on simply connected Riemannian manifolds. We refer the reader to \cite{AKLM07} for details.
	
	 Let us recall some basic facts about manifolds with corners. 	Let $C$ be a connected Riemannian manifold with corners of dimension $n$. Recall that a point $q\in C$ is said to be a \emph{corner of index} $k$ if there is a chart $(U,\phi)$ around $q$ such that $\phi(q)=0$ and $\phi(U)\subset \R^n$ is a quadrant of order $k$ in $\R^n$; i.e. a subset of the form
	\[
	Q_k=\{\underline x\in \R^n\mid \lambda_1(x)\geq 0,\dots,\lambda_k(x)\geq 0\},
	\]
	for some linearly independent linear functionals $\lambda_1,\dots,\lambda_k$ on $\R^n$. The boundary $\partial C$ is the union of all corners of index $\geq 1$. Let $\partial^kC$ denote the set of all corners of index $k$. A \emph{codimension-$k$ face} of $C$ is a connected component of $\partial^k C$. Note that $c=C\setminus \partial C$ is the unique face of codimension $0$. We denote by $\mathcal S=\mathcal S(C)$ the set of all faces of $C$. Of course, $\mathcal S$ defines a stratification of $C$ and this gives a natural poset structure $\preceq$ on $\mathcal S$: Two faces $F,G\in \mathcal S$ are related by $G\preceq F$ if and only if $G$ is contained in $\overline{F}$, the closure (in $C$) of $F$. In this case we say that $F$ is an  \emph{incident face} at $G$. We call the relation $G\preceq F$ an \emph{incidence}. 
	
	Let $x\in \partial ^k C$. We say that a tangent vector $v\in T_x C$ is \emph{inner} if there exists a curve $\gamma\colon [0,1]\lra C$ with $\gamma(0)=x$ and $\gamma'(0)=v$. We define the \emph{tangent cone} $K_x C$ of $C$ at $x$ as the set of all inner tangent vectors based at $x$. We have that $K_xC$ is a convex polyhedral cone; in fact given by the intersection of $k$-many half spaces. Also observe that $K_x C$ is the Euclidean cone over the space of directions at $x$. Suppose that $\mathtt g$ is a Riemannian metric on $C$. We say that $C$ is a \emph{Riemannian chamber} if all of its faces are totally geodesic and if the intersection angle of the closures of any two faces of codimension $1$  is independent of the connected component of these intersections. If $C$ is a Riemannian chamber, then $\exp_x$ is defined for all inner tangent vectors $v\in K_x C$ with $\Vert v \Vert<\epsilon$ for some $\epsilon$.  We define $K^\epsilon _x C$ as the set of all such vectors. Moreover, up to choosing a smaller $\epsilon$, we have that $\exp_x\colon K_x^\epsilon C\lra C$ is a diffeomorphism onto its image $C(x,\epsilon)=\exp_x \bigr(K_x^\epsilon C \bigr)$.  If $\epsilon$ is small enough, then distance from $x$ to any point $y\in C(x,\epsilon)$ may be realized by the geodesic $t\mapsto \exp_x(tv)$ for some $v\in K_x^\epsilon C$; in this case we say that $C(x,\epsilon)$ is a \emph{metric ball} of $C$ centered at $x$. 
	
	Recall that a \emph{reflection} on a Riemannian manifold $\Sigma$ is an involutive isometry $r \colon\Sigma\lra \Sigma$ whose fixed point set $\Sigma^r$ contains a connected component of codimension $1$ in $\Sigma$. A codimension-$1$ connected component of $\Sigma^r$ is called a \emph{wall} of $r$; or \emph{reflecting hypersurface}. If $\Sigma$ is simply connected, it was proved in \cite{AKLM07}, that for every reflection $r \colon\Sigma\lra \Sigma$, the fixed point set is a connected, orientable, totally geodesic, closed hypersurface of $\Sigma$ and its complement is not connected; i.e. $r$ \emph{separates} $\Sigma$. A \emph{reflection group} on $\Sigma$ is a discrete group of isometries $R$ on $\Sigma$ generated by reflections. From now on we suppose that $\Sigma$ is a simply connected
	 Riemannian manifold and $R$ is a reflection group on $\Sigma$.  
	 An open chamber $c$ of $(R,\Sigma)$ is a connected component of the complement of the union of all walls. The closure $C=\overline c$ of $c$ in $\Sigma$ is called a \emph{closed chamber}, or simply a \emph{chamber}. It was proven in \cite{AKLM07} that $C$ is a fundamental domain of the $R$-action on $\Sigma$ and therefore, the inclusion $C\hookrightarrow \Sigma$ induces an homeomorphism $C\lra \Sigma/R$. Moreover, $C$ is simply connected and $R$ acts transitively on the set of chambers. In particular, all chambers of $(R,\Sigma)$ are isometric.
	 
	 The chamber has naturally a structure of a Riemannian manifold with corners, the faces are the connected components of the sets of points whose $R$-isotropies are generated by a fixed subset of reflections. In particular, the faces are totally geodesic in $C$ and thus $C$ is a Riemannian chamber. Let $F$ be a face of $C$. If $H_i$ is a wall passing through $F$, associated to a reflection $r_i$. Since $r_i$ separates $M$, there is a unit normal field $\xi_i$ along $H_i$, whose restriction to $F$ points inward to $C$. This unit normal field is parallel with respect to the Levi Civita connection, and in particular, is normal parallel with respect to the normal connection on $\nu F$. The tangent cone $K_xC$ at a point $x\in F$ splits as $K_xC=T_xF+K^\perp_xC$, where $K^\perp_xC$ is the \emph{normal cone} of $F$ at $x$, and is given by 
	 \[
	 	K^\perp_xC=\Bigr\{v\in T_xF^\perp\mid \langle v,\xi_i(x)\rangle\geq 0  \Bigr\},
	 \]  
	 the indices in the expression above range among the walls $H_i$ passing through $F$. The (parallel) fields $\xi_i$ along $F$ are called the \emph{inward wall normals} of $H_i$ along $F$. It follows that parallel transport $P_\gamma \colon K_{\gamma(0)}C\lra K_{\gamma(1)}C$ along a curve $\gamma$ in $F$ splits accordingly as the sum $P_\gamma^F+P_\gamma^\perp$, where $P_\gamma^F \colon T_{\gamma(0)}F\lra T_{\gamma(1)}F$ is the usual parallel transport map along the face, and
	 \begin{equation}\label{parallel transport in chamber}
	 P_\gamma^\perp \colon K_{\gamma(0)}^\perp C\lra K_{\gamma(1)}C^\perp,\qquad v=\sum_{i}c_i\xi_i(\gamma(0))\longmapsto \sum_i c_i\xi_i(\gamma(1)).
 	\end{equation}
	Since the normal cone at different points of the same face $F$ are canonically identified by parallel transport, we may identify all of them together, and write $K_F^\perp\coloneqq K_x^\perp C$, for any $x\in F$. Similarly, we put $S_F\coloneqq T_xF^\perp\subset T_xC$ for any $x\in F$, where we identify all of these spaces by means of parallel transport as in equation \eqref{parallel transport in chamber}. We point out that $S_F$ is the linear span of the inward wall normals through $F$.
	
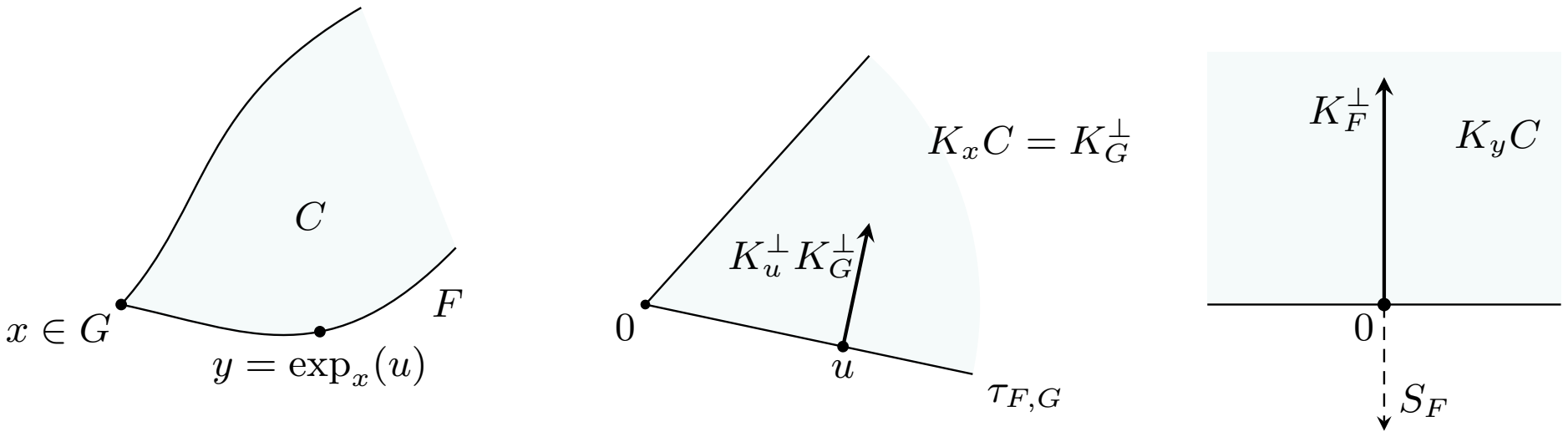
\begin{figure}[!htbp]
	\centering
	\begin{tikzpicture}[
		x=1cm,y=1cm,
		line width=.45pt,
		>=stealth,
		font=\footnotesize
		]
        
		\begin{scope}[shift={(10,0)}]
			\path[fill=teal!4]
			(-1.40,2) -- (-1.40,0) -- (1.40,0) -- (1.40,2)-- cycle;
			
			\draw (-1.40,0)--(1.40,0);
			\fill (0,0) circle (1.5pt) 
			node[below left,inner sep=2pt] {$0$};
 			
			\node at (0.9,1.31) {$K_yC$};
			\draw[->,line width=.8pt] (0,0)--(0,1.8)
			node[below left,inner sep=2pt] {$K^\perp_F$};
			\draw[->, densely dashed] (0,0) -- (0,-1) node[above right, inner sep=3pt] {$S_F$};
		\end{scope}
		
		\begin{scope}[shift={(4.15,0)},rotate=-12]
			\path[fill=teal!4]
			(0,0)--(2.65,0)
			arc[start angle=0,end angle=60,radius=2.65]
			--cycle;
			
			\draw (0,0)--(2.65,0);
			\draw (0,0)--(60:2.65);
			
			\fill (0,0) circle (1.1pt)
			node[below left,inner sep=2pt] {$0$};

			\fill (1.60,0) circle (1.3pt)
			node[below,inner sep=3pt] {$u$};
			
			\node at (3.1,-0.1) {$\tau_{F,G}$};
			
			\draw[->, line width=.8pt] (1.6,0) -- (1.6,1)
			node[below left, inner sep=2pt] {$K^\perp_uK^\perp_G$};
		\end{scope}
	
	\node at (7.2,1.3) {$K_xC=K^\perp_G$};

		\begin{scope}[shift={(0,0)}]
			\path[fill=teal!4]
			(0,0)
			.. controls (.70,.7774) and (.60,1.60) ..
			(1.90,2.35)
			--(2.65,.45)
			.. controls (1.65,-.58) and (1,-.2126) ..
			(0,0)
			--cycle;
			
			\draw (0,0)
			.. controls (1,-.2126) and (1.65,-.58) ..
			(2.65,.45);
			
			\draw (0,0)
			.. controls (.70,.7774) and (.60,1.60) ..
			(1.90,2.35);
			
			\fill (0,0) circle (1.3pt)
			node[below left,inner sep=2pt] {$x\in G$};
			
			\fill (1.5732,-.2145888) circle (1.3pt)
			node[below,inner sep=3pt] {$y=\exp_x(u)$};
			
			\node[below right,inner sep=2pt] at (2.38,.20)
			{$F$};
			
			\node at (1.5,.7) {$C$};
		\end{scope}
	
	\end{tikzpicture}	

\caption{Normal cones of a two-dimensional chamber.}

\label{fig: normalcones}
		
\end{figure}

	 Now suppose that there is an incidence $G\preceq F$ of faces of $C$. Write $\tau_{F,G}\subset K_G^\perp$, for the subset of inward normal vectors $v\in K_{G}^\perp$ that are tangent to $F$ and set $U_{F,G}=\mrm{span}(\tau_{F,G})\subset S_G$.
	 For any inward wall normal $\xi^F_i$ along $F$, we have that there is an associated inward wall normal $\xi^G_i$ along $G$ associated to the same wall $H_i$. This gives a unique isometric embedding  $\kappa_{F,G} \colon  S_F \lra S_G$, given by the linear extension of $\xi^F\mapsto \xi^G$ (see Figure \ref{fig: normalcones}). Then, for any $u\in \tau_{F,G}$, we have 
	\[
		T_uK_G^{\perp}=U_{F,G}\oplus \kappa_{F,G}S_{F}, \qquad K_{u}^\perp K_G^\perp=\kappa_{F,G}K_F^\perp.
	\]
	
	 We end this section by recalling the main theorem in \cite{AKLM07}, in a special case that will be useful for our purposes. We remark, that the main theorem in \cite{AKLM07} is much more general and deals with a reconstruction theorem for reflection manifolds. Recall that a \emph{Coxeter orbifold} is a Riemannian chamber that is complete and whose Riemannian metric defines an orbifold metric on $C$ (see \cite{GorLyt}).

	 \begin{thm}[Alekseevski-Kriegl-Losig-Michor]
	 	Let $C$ be a simply-connected Coxeter orbifold subject to the following two conditions.
        \begin{itemize}
             \item[(1)] Every codimension $2$ face of $C$ is incident to two different codimension $1$ faces of $C$.
             \item[(2)] Two different codimension $2$ faces have (finite) orbifold isotropy groups of the same order whenever they are both incident to the same pair of different codimension $1$ faces. 
         \end{itemize}
        Then, there exists a simply connected Riemannian manifold $\Sigma$ and a reflection group $R$ on $\Sigma$ such that $C$ is isometric to a chamber of $(R,\Sigma)$. If $(R',\Sigma')$ is any other such pair, then $(R,\Sigma)$ and $(R',\Sigma')$ are equivariantly isometric with respect to some isomorphism of groups $R\lra R'$. 
	 \end{thm}
 
 Throughout this paper, we refer to a Coxeter orbifold satisfying the hypotheses of the theorem above as a \emph{Coxeter domain}. The reflection manifold $(R,\Sigma)$ as above is called the \emph{universal reflection space} of $C$. We point out that the theorem above was stated in \cite{AKLM07} without conditions \emph{(1)} and \emph{(2)} above. In \cite{GorLyt}, it was already noted that this conditions were missing in the original source. The proof presented in \cite{AKLM07} is correct when assuming the conditions above.
 
 Let $C$ and $C'$ be Coxeter domains with universal reflection spaces $(R,\Sigma)$ and $(R',\Sigma')$, respectively. Let $f \colon U\lra V$ be a face-preserving diffeomorphism between open subsets of $C$ and $C'$. We say that $f$ is a \emph{reflection diffeomorphism} if there exists an equivariant diffeomorphism $\widetilde f \colon R(U)\lra R(V)$ between saturated open spaces of $\Sigma$ and $\Sigma'$, respectively that extends $f$; i.e. $\widetilde f\vert_U=f$. The following observation is easy to verify.
 
 \begin{lem}\th\label{lem reflection diffeos}
 	Let $f \colon U\lra V$ be a reflection diffeomorphism between connected open sets of Coxeter domains $C$ and $C'$, respectively. Then the following statements hold true.
 	
 	\begin{enumerate}
 		\item There exists a bijection $\alpha$ from the walls of $(R,\Sigma)$ through $U$ onto the walls of $(R',\Sigma')$ through $V$ in such a way that if $x\in U$ lies in a wall $H$, then $f(x)$ lies in the wall $\alpha(H)$. In particular $\alpha$ extends to a bijection for the set of faces of $C$ through $U$ onto the set of faces of $C'$ through $V$.
 		\item For any face $F$ and any wall $H$ through $F$, the derivative of $f$ at $x\in U\cap F$ sends the positive ray spanned by inward wall normal of $H$ in $S_F$ into the positive ray spanned by the inward wall normal of $\alpha(H)$ in $S_{\alpha(F)}$.
 		\item For any face $F$ of $C$ with $F\cap U\neq \emptyset$, put $F'=\alpha(F)$. The \emph{normal derivative} of $f$ at $x\in F$ defines a face-preserving diffeomorphism 
 		\[
 			A_x=d^\perp f_x \colon S_F\lra S_{F'}	
 		\]
 		that maps $K_F^\perp$ diffeomorphically onto $K_{F'}^\perp$.
 		\item  Let $A_F$ denote the orthogonal part of $A_x$; i.e. $A_F=A_x(A_x^*A_x)^{-1/2}$. Then, $A_F$ restricts to an isometry $A_F \colon K_{F}^\perp\lra K_{F'}^\perp$ that is independent of the choice of $x\in F$. Moreover, for any incidence $G\preceq F$, we have
 		\[
 			A_G\circ \kappa_{F,G} = \kappa'_{F',G'} \circ A_{F}.
 		\] 
 	\end{enumerate}
 \end{lem}
\begin{proof}
	Keeping in mind that $f$ extends to an equivariant map, we have that $f$ sends isotropy types into isotropy types. Since walls are the fixed point sets of a reflection, and faces are isotropy type sets of the reflection group actions, we have that $f$ sends walls to walls and faces to faces in a bijective manner. Thus $f$ induces the bijection $\alpha$ of item \emph{(1)}.
	
	To see \emph{(2)}, let $F$ be a face and fix a point $x\in F$ on which $f$ is defined. Let $H$ be a wall and $\xi$ be its associated inward wall normal. There is a reflection $r$ on the universal reflection space $\Sigma$ for which $rx=x$ and $r_*\xi(x)=-\xi(x)$. Set $H'=\alpha(H)$ and $F'=\alpha(F)$. Since $f$ extends to an equivariant map, we have that $r'=f\circ r \circ f^{-1}$ is the reflection along the wall $H'$. Therefore, $r'_*(f_*\xi)=-f_*\xi$ so that $f_*\xi$ lies in the linear span of the inward wall normal in $S_{F'}$. Note that $f_*$ maps $\xi$ to a positive multiple of the inward wall normal $\xi'$ of $H'$, because $f$ sends $C$ into $C'$. Hence, we obtain \emph{(2)} and consequently \emph{(3)}.The independence of the choice of $x$ in the orthogonal part of the normal derivative is immediate once one sees that $A_F$ is obtained by mapping the inward wall normal of $H$ through $F$ to the inward wall normal of $H'$ through $F'$. This in turn also proves the commutativity relation $A_G\circ \kappa_{F,G}=\kappa_{F',G'}'\circ A_F$.
\end{proof}
 
	
	\section{Leaf Space of Polar Foliations}
	
	In this section, we describe the leaf space of a polar foliation. We also define the family of Coxeter polar foliations and describe their leaf space. From now on we only consider a given polar foliation $(M,\FF)$ on a complete Riemannian manifold.
	
	Recall that if $M$ is complete, then there exist global immersed sections in $M$ that are complete and totally geodesic. By an appropriate choice of a section $\Sigma$, every local isometry of the type $\varphi_{[\beta]}\colon\sigma_1\subset \Sigma\lra \sigma_2\subset \Sigma$ extends to a global isometry $\overline{\varphi}_{[\beta]}\colon \Sigma \lra \Sigma$, see \cite{ToDi06}. 
	Therefore, there is a well-defined Weyl group $W(\Sigma)$ acting  effectively and by isometries on $\Sigma$ and such that $\Sigma/W(\Sigma)$ is isometric to the leaf space $M^*=M/\FF$. The intersection of $\Sigma$ with the singular stratum $M_{\mrm{sing}}$ of $M$ is the union of totally geodesic hypersurfaces of $\Sigma$, whose connected components we call \emph{$ \Sigma$-walls}. The reflections in the $\Sigma$-walls are elements of $W(\Sigma)$ and generate a normal subgroup $R(\Sigma)$. Recall that $M^*=\Sigma/W(\Sigma)$ is a Riemannian orbifold. Since singular points lie inside the $\Sigma$-walls, it immediately follows that $M^*_{\mrm{sing}}\subset \partial M^*$ (c.f. \cite{CorroMoreno2022}). Note that in $M^*$, the image of the exceptional leaves may lie in $\partial M^*$ or in the interior of $M^*$ (but with codimension at least 2).
	
	Now consider the Riemannian universal cover $\pi_\Sigma\colon\widetilde \Sigma\lra \Sigma$ of $\Sigma$, which by \cite[Proposition 4.9]{ToDi06} is the same  
	for any choice of section $\Sigma$ (i.e. are all isometric). It is a standard fact that there is a group $\widetilde W$ of isometries of $\widetilde \Sigma$ containing $\pi_1(\Sigma)$ as a normal subgroup and such that $\widetilde W/\pi_1(\Sigma)=W(\Sigma)$ (see \cite[Remark 2.5]{Ale11}). The group $\widetilde W$ is called the \emph{lifted Weyl group}  and is independent of $\Sigma$. One may define a \emph{lifted reflection group} $\widetilde R$ as follows. Let $\widetilde H$ be a connected totally geodesic hypersurface of $\widetilde \Sigma$ such that $\pi_\Sigma(\widetilde H)=H$ is a $\Sigma$-wall. We say that $\widetilde H$ is a \emph{$\widetilde \Sigma$-wall}. The reflection in $\widetilde H$ is an element of $\widetilde W$. We define $\widetilde R$  
	as the (normal) subgroup of $\widetilde W$ generated by such reflections. We point out that a priori it may look as if $\widetilde R$ depends on the choice of section $\Sigma$, but later on we show it is actually independent of $\Sigma$. Hence $(\widetilde R,\widetilde \Sigma)$ is a simply-connected reflection manifold as in Section \ref{sect corners}, and therefore a chamber $C$ of $(R,M)$ is a Coxeter domain.

	Let $\iota\colon\widetilde \Sigma \lra M$ denote the composition of the Riemannian universal covering $\widetilde \Sigma\lra \Sigma$ with the immersion $\Sigma\hookrightarrow M$. Let $\sigma$ be a local section around some point $\iota(p)\in M$, i.e. a connected component of the intersection of $\Sigma$ with a tubular neighborhood of the leaf $L_{\iota(p)}$. Recall that there is a well-defined Weyl group $W(\sigma)$ and a well-defined reflection group $R(\sigma)$ of $\sigma$ (see Section \ref{sect polar}). Note that $W(\sigma)=W(\Sigma)_p$; however,  $R(\sigma)$ does not need to equal $R(\Sigma)_p$. Instead, $R(\sigma)\cong\widetilde R_p$ and, moreover, $W(\sigma)=\widetilde W_p$. The immersion $\iota\colon\widetilde \Sigma\lra M$ induces an isometry $\Phi_{\widetilde \Sigma}\colon\widetilde \Sigma/\widetilde W\lra M^\ast$, see \cite{Alex04,ToDi06}. It follows that, for a fixed chamber $C$, the inclusion $\iota\vert_C\colon C\lra M$ induces an isometry $\Phi_C\colon C/\widetilde W_C\lra M^\ast$, where $\widetilde W_C$ is the subgroup of $\widetilde W$ that stabilizes the chamber $C$. Note that the isotropy $\widetilde W_{C,p}$ at $p$ for the $\widetilde W_C$ action on $C$ is isomorphic to $\widetilde W_p/\widetilde R_p$: An element $\tilde w$ of $\widetilde W_p$ sends the chamber $C$ onto another chamber $\tilde w(C)$ while fixing $p$. In the case that $\tilde w (C)\neq C$, we can find a composition of reflections that fix $p$ that map $\tilde w (C)$ to $C$, thus showing that the map $\widetilde W_{C,p}\lra \widetilde W_p/\widetilde R_p$ given by $\tilde \gamma\mapsto \tilde\gamma \widetilde R_p$ is onto; it is easy to verify that this map is injective, since $C$ is a fundamental domain of $\widetilde R$. 
	Therefore, \th\ref{P: isomorphism of weyl and holonomy} implies the following.
	
	\begin{prop}\th\label{leaf holonomy and lifted weyl group}
		Let $(M,\FF)$ be a polar foliation with section $\Sigma$. Let $\iota\colon\widetilde \Sigma\lra M$ be the induced immersion of the Riemannian universal cover $\widetilde \Sigma$ of $\Sigma$. Fix a chamber $C$ of $(\widetilde R, \widetilde \Sigma)$. The leaf holonomy group $\Gamma_{\iota(p)}$ at $\iota(p)$ is isomorphic to $ \widetilde W_{C,p}$. 
	\end{prop}

	\subsection{The stratification by faces}

	For any codimension-$k$ face $F$ of $C$, we consider the 
	saturated subset $N_F$ of $M$ given by $N_F = \pi^{-1}(\Phi_C(\pi_C(F)))$  where $\pi \colon M \lra M^\ast$ is the canonical projection to the leaf 
	space and $\pi_C \colon C \lra C/\widetilde{W}_C$ is the natural projection 
	to the orbit space. We claim that $(N_F, \FF|_{N_F})$ is a smooth submanifold with a regular 
	Riemannian foliation. Indeed, fix $q \in N_F$. Since $\pi$ and $\pi_C$ are surjective and $\iota$ induces the isometry $\Phi_C$  we have
	that $q \in L_{\iota(p)}$ for some $p \in F$. It clearly 
	suffices to show that the infinitesimal leaf $\mathcal{L}_v \in \FF_q$ 
	through $v$ is zero-dimensional for any $v \in \nu_q L_{\iota(p)}$ for which the curve 
	$t\mapsto \exp_q(tv)$ lies in $N_F$ for sufficiently small $t$. To see this, note that $\mathcal{L}_v$ is a focal 
	submanifold of a principal infinitesimal leaf $\mathcal{L}_{v_0}\in \FF_{q}$ for 
	some $v_0 \in T_q\Sigma$. Since $\mathcal{L}_{v_0}$ is an isoparametric 
	submanifold of a Euclidean space, there exists a submersion 
	$\tau \colon \mathcal{L}_{v_0} \lra \mathcal{L}_v$ such that the kernel 
	of the differential $(\mathrm{d}\tau)_{v_0}$ is the sum of all the 
	curvature distributions associated to every reflection in the Coxeter 
	group $\widetilde{R}_p$ that fixes $v$ (see, e.g., \cite{PalTerng88}). 
	In this case $v$ is fixed by $\widetilde{R}_p$ by hypothesis, and 
	therefore $\mathcal{L}_v$ is zero-dimensional. This implies that $T_qN_F\cap \nu_q L_{q}$ is the subspace of $(\nu_qL_q,\FF_q)$ consisting of point leaves. In particular, $N_F$ is a saturated smooth submanifold of $M$ whose leaves have constant dimension. This in turn implies the following. 
	
	\begin{prop}\th\label{generic leaf}
		Let $C$ be a closed Weyl chamber of $(M,\FF)$ and $F$ a codimension-$k$ face of $C$. 
		There exists an open and dense subset $F_{\mrm{princ}}$ of $F$ such that there exists a leaf $L_F$ in $\FF$,  and for any $p\in F_{\mrm{princ}}$ the leaf $L_{\iota(p)}$ is diffeomorphic to $L_F$.
	\end{prop}
	
	The diffeomorphism type of the leaf $L_F$ above is called the \emph{generic leaf} of $F$. Note that, by the Slice Theorem (\th \ref{slice-theorem}) and analogous to the discussion in the paragraph above \th\ref{generic leaf} that for any $p\in F$, there exists a fiber bundle
	\begin{align}\label{eq projection leaves in face}
		\Gamma_{p}^F \hookrightarrow L_F \lra  L_{\iota (p)},
	\end{align}
	where $\Gamma_p^F$ is some quotient of $\widetilde W_{C,p}$. The partition of $M$ into the submanifolds $N_F$, as $F$ varies among the faces of $C$, provides a stratification of $M$. This stratification is called the \emph{face stratification} of $M$. Similarly, we obtain the face stratification on $M^\ast$ by the manifolds $(N_F)^\ast$. It is clear that the isometry $\Phi_C\colon C/\widetilde W_C\lra M^\ast$ sends the image $\pi_C(F)$ of each face $F$ onto the face stratum $(N_F)^\ast$.
	
	Let $x\in N_F$, consider the infinitesimal foliation $(V_x,\FF_x)$ at $x$ with respect to $(M,\FF)$. Observe that there exists an orthogonal decomposition $(V_x,\FF_x)=(V_x^F\oplus V_x^\perp,\{\mathrm{points}\}\times \FF_x^\perp)$, where $V_x^F$ is the subspace of $V_x$ tangent to the face stratum $N_F$, and $V_x^\perp$ is the orthogonal complement of $V_x^F$ in $V_x$. The isoparametric foliation $(V_x^\perp,\FF_x^\perp)$ is called the \emph{stratum slice foliation} at $x$. The group of holonomy lifts $H_x$ acts effectively on $V_x^F\oplus V_x^\perp$ preserving the foliations, and thus splits into a product action. 
	Hence, we may consider $H_x$ as a subgroup of $\mrm{O}(V_x^F)\times \mrm{O}(V_x^\perp,\FF_x^F)$. 
	Moreover, the stratum slice $V_x^\perp$ contains a principal infinitesimal leaf $\mathcal L\in \FF_x$ as a substantial submanifold; i.e. $\mathrm{span}_{\R}(\mathcal L)=V_x^\perp$. Now we prove that the stratum slice foliation $(V_x^\perp,\FF_x^\perp)$ is constant along $N_F$. We need the following lemma.
	
	\begin{lem}\th\label{lem from isomor to isomet}
		Let $A \colon (V_1,\FF_1)\lra (V_2,\FF_2)$ be a foliated vector space isomorphism between infinitesimal polar foliations. Then, its orthogonal part $Q=A(A^*A)^{-1/2}$ is a foliated isometry.
	\end{lem}
	\begin{proof}
		First, we claim that $B=A^*A \colon V_1\lra V_1$ preserves the sections of $(V_1,\FF_1)$. Indeed, consider the function $f \colon V_1\lra \R$ given by $f(x)=\tfrac 1 2\Vert Ax\Vert^2$. Since $A$ is foliated, then $f$ is basic. Note that $\grad f(x)=Bx$. Since $f$ is basic we have that $Bx\in \nu_{x}\mathcal L_x$. In particular, for any section $\Sigma$ and any regular point $x \in \Sigma$, we have $Bx\in \Sigma$. This implies that $B\Sigma\subset \Sigma$, and consequently $B^{-1/2}$ also preserves every section of $(V_1,\FF_1)$. By \th\ref{Prop slice is union of sections}, we have that $B^{-1/2}$ preserves each normal space $\nu_x\mathcal L_x$, and setting $y=B^{-1/2}x$, we have $\nu_x\mathcal L_x=\nu_{y}\mathcal L_{y}$. Since $B^{-1/2}$ is self adjoint, we have that $B^{-1/2}$ preserves $T_x\mathcal L_x=T_y\mathcal L_y$. Thus $B^{-1/2}$ is foliated. 
	\end{proof}
	
	\begin{prop}\th\label{prop inf foliation along face strata}
		Let $C$ be a closed Weyl chamber and $F$ a codimension-$k$ face of $C$. Let $x,y\in N_F$. The infinitesimal foliations $(V_x,\FF_x)$ and $(V_y,\FF_y)$ are foliated isometric. In particular, the stratum slice foliations $(V_x^\perp,\FF_x^\perp)$ and $(V_y^\perp,\FF_y^\perp)$ are foliated isometric.
	\end{prop}
	
	\begin{proof}
		Let us fix $x\in N_F$ and consider $U$ the set of all points $y\in N_F$ for which the thesis of the proposition holds. We show that $U$ is both open and closed (in $N_F$). The result  then follows by the connectedness of $N_F$. First we show openness. Let $y\in U$ be arbitrary. Using the Slice Theorem, we find a saturated open neighborhood of $y$ in $M$ of the form $\mathcal O=P\times_{H_y} V_y$ with the foliation given by $P\times_{H_y}\FF_y$. Let $z=[e,v]\in \mathcal O\cap N_F$. Clearly, $v\in V_y^F$. Since $V_y^F$ is trivially foliated by points, it follows that the infinitesimal foliation at $z$ is foliated isomorphic to $(V_y,\FF_y)$. By \th\ref{lem from isomor to isomet}, we have that the infinitesimal foliation at $z$ is foliated isometric to $(V_y,\FF_y)$. This shows that $U$ is open in $N_F$. Now we prove that $U$ is closed (in $N_F$). Suppose that $y$ lies in the closure (in $N_F$) of $U$. Using again the local model $(\mathcal O,\mathcal F\vert_{\mathcal O})$, we have that there exists some $v\in V_y^F$ whose infinitesimal foliation is foliated isometric to $(V_x,\FF_x)$. Again, since $V_y^F$ is foliated by points, the infinitesimal foliation of $v$, with respect to $(V_y,\FF_y)$ is foliated isomorphic  to $(V_y,\FF_y)$. Again, by \th\ref{lem from isomor to isomet} we may improve the foliated isomorphism, to a foliated isometry. This shows that $y\in U$.
	\end{proof}

	We point out that by \th\ref{generic leaf}, each codimension-$k$  face of $C$ is a connected component of a dimensional stratum of $\FF$, and since $C/\widetilde W_C$ is isometric to $M/\FF$, then if $C'$ is a chamber for another section $\Sigma'$, we have a bijection preserving the information of intersections from  codimension-$k$ faces of $C$ to codimension-$k$ faces of $C'$. Since $C$ and $C'$ are fundamental domains for the reflections groups $\widetilde R$ and $\widetilde R'$, and the presentation of each group is given by the intersection information, we conclude that $\widetilde R$ is isomorphic to $\widetilde R'$, and $C$ is isometric to $C'$.

	\subsection{Coxeter polar foliations}
	\label{sect cox polar fols}
	We  focus now on polar foliations $(M,\FF)$ for which the strata of the face stratification of $M$ are as simple as possible.
	\begin{definition}\th\label{def Cox polar}
		A polar foliation $(M,\FF)$ on a complete Riemannian manifold $M$ is said to be \emph{Coxeter polar} if $\widetilde W=\widetilde R$.
	\end{definition}
	
	\begin{rmk}\th\label{rmk simplyconn-coxeterpolar}
		It was proved in \cite{Ale11} that a polar foliation $(M,\FF)$ on a simply-connected complete Riemannian manifold $M$ is Coxeter polar.
	\end{rmk}
	
	From the definition, it follows that if $(M,\FF)$ is Coxeter polar, then the restriction of $\iota\colon\widetilde \Sigma\lra M$ to a closed chamber $C$ is injective. Indeed, if $p_1,p_2\in C$ are such that $\iota (p_1)=\iota (p_2)$, then $p_1,p_2$ lie in the same $\widetilde W_C$ orbit. Since $\FF$ is Coxeter polar and $C$ is an $\widetilde{R}$ fundamental domain, then $\widetilde W_C=\{e\}$. This implies that $p_1=p_2$. Therefore, we abuse the notation and write $p=\iota(p)$, when fixing a closed chamber $C$ and a point $p\in C$. It also follows that along any codimension-$k$ face $F$ of $C$, the diffeomorphism type of the leaf $L_q$ is constant for all $q\in F$; this diffeomorphism type is $L_F$, the generic leaf of $F$. Indeed $\widetilde W_{C,q}=\widetilde R_{C,q}$, but $\widetilde R$ acts simply transitively on chambers, so that $\widetilde W_{C,q}$ is trivial and, consequently, the fiber bundle in (\ref{eq projection leaves in face}) is a diffeomorphism. Moreover, by \th\ref{leaf holonomy and lifted weyl group}, the leaf holonomy group $\Gamma_q$ at $q$ is trivial and in particular $H_q$ is contained in $\mrm{O}(\FF_q)$, the maximal subgroup $\mathrm O(\nu_qL_q)$ that preserves each leaf of $\FF_q$. In addition, the face stratification of $M^\ast$ (and of $M$) coincides with the fine stratification of $M^\ast$ (and of $M$) defined in \cite{GroveMorenoPetersen2019}. 
	
	In what follows we consider a Coxeter polar foliation $(M,\FF)$ and a fixed chamber $C\subset \widetilde \Sigma$. For any regular point $p\in M_{\mrm{reg}}$ there is a unique embedding $\iota_{C,p}\colon C\lra M$ such that $p\in \iota_{C,p}(C)$ and such that $\iota_{C,p}$ is a (single valued) cross-section for the leaf space projection $\pi\colon M\lra M^\ast\cong C$. Now consider the closure $\overline N\coloneqq \overline{N_F}$ (in $M$) of a face stratum $N_F$ for some codimension-$k$ face $F$ of $C$. For any $p\in N_F$, there exists a unique embedding $\iota_{F,p}\colon \overline F\lra \overline N$ with $p\in \iota_{F,p}(F)$ and such that $\iota_{F,p}$ is a cross-section of the leaf space projection $\pi\vert_{\overline N}\colon \overline N\lra \overline N^\ast\cong \overline F$. We will refer to each of the maps $\iota_{F,p}\colon \overline F\lra \overline N$ as a \emph{face cross-section}. Recall that $c$ denotes the interior face $c=C\setminus \partial C$. If $F=c$, the face cross-section $\iota_{C,p}\colon C\lra M$ is called a \emph{chamber cross-section}, or simply a  \emph{cross-section}.

	Let $F,G$ be two faces of $C$ of codimension-$k$ and codimension-$k'$, respectively. Suppose that $G\preceq F$; i.e. $G\subset \overline F$. Fix two points $p\in F$ and $q\in G$. Let $j\colon \overline F\lra \overline{N_F}$ be a fixed face cross-section. We define the map $\phi_{p,q}\colon L_{j(p)}\lra L_{j(q)}$ as $x\mapsto \iota_{F,x}(q)$. Now suppose that $\alpha\colon[0,1]\lra \overline F$ is a curve joining $p$ to $q$ with $\alpha([0,1))\subset F$. Then it's easy to see that for every $x\in L_{j(p)}$, the curve $t\mapsto \phi_{p,\alpha(t)}(x)$ is the unique horizontal lift of $\alpha$ to $N_F$ with initial value $x$. It follows that the map $\phi_{p,q}$ is smooth and, moreover, a smooth locally trivial fiber bundle with typical fiber $\mathcal L_v$, an infinitesimal leaf of the infinitesimal foliation $(V_q,\FF_q)$ for some $v\in V_q$ for which $\exp_q(v)\in N_F$ (the same argument as in \cite[Lemma 4.6]{MendesMinuzzoRadeschi25} shows this). 
	We easily see that $\phi_{p_0,p_2}=\phi_{p_1,p_2}\circ \phi_{p_0,p_1}$ whenever these maps are defined. Consider, in particular, the incidence $F\preceq c$. Fix points $q\in c$ and $p_1,p_2\in F$. Then, since $\phi_{p_1,p_2}\colon L_{j(p_1)}\lra L_{j(p_2)}$ is a diffeomorphism, the linear fiber bundles $\phi_{q,p_i}\colon L_{q}\lra L_{p_i}$, $i=1,2$ are isomorphic. ·

	As discussed above, the holonomy of the regular Riemannian foliation $(N_F,\FF\vert_{N_F})$ is trivial and therefore $\pi\vert_{N_F}\colon N_F\lra (N_F)^\ast=F$ is a locally trivial fiber bundle with typical fiber $L_F$, the generic leaf of $F$. Next we show that this fiber bundle is actually trivial in the Coxeter case.
	\begin{lem}\th\label{lem N_F=FxL_F}
		Let $(M,\FF)$ be a Coxeter polar manifold with section $\Sigma$. Let $C$ be a closed chamber of $(\widetilde \Sigma,\widetilde R)$ and fix a codimension-$k$ face $F$ of $C$. The face stratum $(N_F,\FF\vert_{N_F})$ is foliated diffeomorphic to $(F\times L_F, \{\mrm{points}\}\times L_F)$. 
	\end{lem}
	\begin{proof}
		Fix a base point $x\in N_F$. Let $p\in F$ be the unique point for which $\iota_{F,x}(p)=x$. We define the map $\Psi\colon F\times L_{x}\lra N_F$ as $\Psi(q,y)=\phi_{p,q}(y)$. This map is clearly, smooth and its inverse is given by $z\mapsto (q, \phi_{q,p}(z))$, where $q=\Phi_C^{-1}(\pi(z))$. Both of these maps are clearly foliated and therefore, after identifying $L_{x}\cong L_F$, the result follows.
	\end{proof}
	
	\begin{rmk}
		Note that \th\ref{lem N_F=FxL_F} implies that once fixed $p\in N_F$ in a face stratum, all leaves $L_q\subset N_F$ may be identified with $L_p$ with a preferred diffeomorphism $\phi\colon L_q\lra L_p$. Moreover, this identification is ``horizontal'' in the sense that for every $x\in L_q$ we have that every section $\Sigma$ passing through $x$ passes also through $\phi(x)$.
	\end{rmk}
	
	Now let $F$ be a codimension-$k$ face and consider a face cross-section $j \colon F\lra N_F$. The next result shows that, along the image of $j$, the normal geometry of $N_F$ is parallel. Given a point $q=j(x)\in N_F$, after identifying the leaf space $V^\perp_q/\FF^\perp_q$ with the normal cone $K_F^\perp\subset K_xC$, we obtain a leaf projection $\pi_{q}^\perp \colon V_q^\perp\lra K_F^\perp$.  
	
	\begin{lem}\th\label{lem stratum slice bundle is trivial}
		Let $(M,\FF)$ be a Coxeter polar foliation. Let $x,y\in F$ and let $\gamma \colon [0,1]\lra F$ be a piecewise smooth curve from $x$ to $y$. Then, parallel transport in $M$ along $j\circ\gamma$ restricts to a foliated linear isometry
		\[
		P^j_{x,y} \colon (V_{j(x)}^\perp,\FF_{j(x)}^\perp)\lra
		(V_{j(y)}^\perp,\FF_{j(y)}^\perp)
		\]
		that is independent of the choice of $\gamma$, and satisfies
		$
		\pi_{j(y)}^\perp\circ P^j_{x,y}=\pi_{j(x)}^\perp.
		$
		In particular, the induced map on the quotient normal cones is the identity on $K_F^\perp$.
	\end{lem}
	\begin{proof}
			Fix $x,y\in F$ and put $q=j(x)$, $p=j(y)$. Let $v\in V_q^\perp$ be fixed. The vector $v$ belongs to the tangent space of a section through $q$. Choose in that section a chamber whose tangent cone at $q$ contains $v$, and parameterize it by a chamber cross-section $\iota \colon C\lra M$. Then $\iota(x)=q$. By uniqueness of the face cross-section through $q$, we have $\iota\vert_F=j$. Moreover, $v$ is orthogonal to $(\mathrm d j)_x(T_xF)$, so it belongs to the inward normal cone of $F$ in this chamber. Thus there is a unique $u\in K_F^\perp$ such that
		$
		v=(\mathrm d\iota)_x\bigl(u(x)\bigr) $, and consequently $\pi_q^\perp(v)=u.$
		
		We may regard $u\in K_F^\perp$ as a field along $F$ that is normal and parallel in $\widetilde \Sigma$ and points inwardly to $C$. Now, for $z\in F$, set $V(z)\coloneqq (d\iota)_z(u(z))$. Then, we have that $V(z)\in V_{j(z)}^\perp$ for all $z\in F$. Since sections are totally geodesic, by Gauss formula, the covariant derivative of $V$ along $j\circ \delta$ is zero for any curve $\delta$ in $F$. It follows that parallel transport of $v$ along $j\circ\gamma$ is $V(y)$. We remark that $V(y)$, does not depend on the choice of the curve $\gamma$. Since this construction applies to every $v\in V_q^\perp$, then ambient parallel transport along $j\circ \gamma$ maps $V_q^\perp$ onto $V_p^\perp$. Thus its restriction is a linear isometry $P^j_{x,y}\colon V_q^\perp\lra V_{p}^\perp$, independent of the path.
		
		Note that, by construction, $V(y)$ lies in the inward normal cone of the same cross-section and has the same quotient coordinate $u$. It follows that
		\[
		\pi_{p}^\perp\bigl(P^j_{x,y}v\bigr)
		=\pi_{p}^\perp\bigl(V(y)\bigr)
		=u=\pi_q^\perp(v).
		\]
		The fibers of $\pi_q^\perp$ are precisely the leaves of $\FF_q^\perp$. Hence $P^j_{x,y}$ sends every such leaf into the corresponding leaf of $\FF_{j(y)}^\perp$. This completes the proof.
	\end{proof}

			\begin{rmk}
				Parallel transport is path-independent only on the stratum slice factor. The full normal space is $V_{j(x)}=V^F_{j(x)}\oplus V^\perp_{j(x)}$, where the first factor is identified with $T_xF$. Ambient parallel transport along a curve $\gamma$ in $F$ is then the usual parallel transport along $F$ of the tangent bundle of $F$, which may be path-dependent.·
			\end{rmk}
		
		Next we obtain a model for the tubular neighborhood $\mrm{Tub}(N_F)$ of a face stratum $N_F$ of $M$.
		\begin{thm}\th\label{th tubneigh of stratum}
			Let $(M,\FF)$ be a Coxeter polar foliation. Let $N_F$ be a face-stratum of $M$ and let $x\in N_F$. Consider a principal $H_x$-reduction $P\lra L_x$ from the Slice Theorem. The product $F\times P$ is the total space of a principal $H_x$-bundle over  $N_F$. Moreover, the normal bundle $\nu N_F$  of $N_F$ in $M$ is  diffeomorphic to the homogeneous bundle $(F\times P)\times_{H_x} V_x^\perp$. 
		\end{thm}
		
		\begin{proof}
			By \th\ref{lem N_F=FxL_F}, we may identify $N_F$ with $F\times L_x$ by, say, $\Phi\colon F\times L_x\lra N_F$ with $\Phi(p,y)=y$ at the basepoint $p\in F$. A frame $a\in P_y$ is a foliated isometry $a \colon V_y\lra V_x$. Its restriction to the stratum slice yields a foliated isometry $\overline a \colon V_y^\perp\lra V_x^\perp$. By \th\ref{lem stratum slice bundle is trivial}, after parallel transporting along the horizontal face cross-section $q\mapsto \Phi(q,y)$, we obtain a foliated isometry $\overline a_q \colon V_{\Phi(q,y)}^\perp\lra V_{x}^\perp$ and is independent of the choice of path in $F$. 
			It is easy to see that $F\times P$ is a principal $H_x$ bundle over $F\times L_x=N_F$ and the evaluation map $(F\times P)\times_{H_x}V_x^\perp\lra \nu N_F$ given by $[(q,a),v]\mapsto \overline a_q(v)$ is the desired vector bundle isomorphism.
		\end{proof}
		
		It follows that along a face stratum $N_F$ the only non-trivial factor of the normal geometry is given by the restriction of the normal stratum bundle $\nu N_F$ to any leaf $L_F=L_x$, $x\in F$. We call $E_F=\nu N_F\bigr\vert_{L_F}$, the \emph{essential normal bundle} of $F$. We remark that since we are assuming that $(M,\FF)$ is Coxeter polar, we have that $E_F=P\times_{\mrm{O}(\FF_p^\perp)}V_p^\perp$ for some (and any) $p\in N_F$, where $P\lra L_p=L_F$ is a principal $\mrm{O}(\FF_p)$-bundle.  It thus carries a foliation $\FF_{F}=P\times_{\mrm{O}(\FF_p^\perp)} \FF_p^\perp$ whose leaf space, with respect to some adapted metric as in \cite[Proposition 19]{MenRad19}, is isometrically identified with the normal cone $K_F^\perp$ and realizes a section given by $S_F$.
	\section{Weighted leaf spaces}
	
		Fix a Coxeter domain $C$ with the normal cones $K_F^\perp\subset S_F$ for any face $F$ as in  Section \ref{sect corners}. For every singular face, choose a point $r_F\in\mrm{int}K_F^\perp$ satisfying the condition (G) below.
		\[
			\text{For any }A\in O(S_F) \text{ preserving $K_F^\perp$ set-wise, we have }Ar_F=r_F \Longleftrightarrow A=\mrm{Id}. \tag{G}
		\]
		These are auxiliary reference parameters. Note that since $K_F^\perp$ is a pointed cone, and an element of $\mrm{O}(S_F)$ fixing $K_F^\perp$ permutes the finitely many walls through $K_F^\perp$, then condition (G) holds in an open and dense subset of $\operatorname{int}K_F^\perp$. We now define the weights for an abstract Coxeter domain, the weights seem a priori to depend on the fixed points $r_F\in \mrm{int}K_F^\perp$ satisfying condition (G). However, any choice of such a point gives the same information as we see in \th \ref{change of generic parameter}. 
		
		\begin{definition}\th\label{def-weights}
			A system of weights on $C$ consists of a connected smooth manifold $L_0$ and, for every singular face $F$, the following objects:
			\begin{enumerate}[(i)]
				\item An infinitesimal polar foliation $(V_F^\perp,\GG_F^\perp)$ whose leaf space $V_F^*$ is isometrically identified with $K_F^\perp$, realizing $S_F$ as a section of $\GG_F^\perp$. We set $H_F=\mrm{O}(\GG_F^\perp)$, the group of foliated isometries of $(V_F^\perp,\GG_F^\perp)$ preserving each leaf. 
				\item A principal $H_F$-bundle $P_F\lra L_F$ with a complete $H_F$-invariant Riemannian metric $\mathtt g_{P_F}$.
				\item A diffeomorphism $J_F\colon L_0\lra X_F\coloneqq P_F\times_{H_F}\mathcal L_{r_F}$, where $\mathcal L_{r_F}$ is the leaf of $(V_F^\perp,\GG_F^\perp)$ having quotient coordinate $r_F\in K_F^\perp=V_F^*$.
			\end{enumerate}
		\end{definition}
	
		Note that the infinitesimal polar foliation $(V_F^\perp,\GG_F^\perp)$ has point leaf factor $\{0\}$. Indeed, its quotient is the pointed cone $K_F^\perp$. Therefore, there exists no linear subspace of positive dimension contained in the leaf space of $V_F^\perp$. We denote by $\pi_F \colon V_F^\perp\lra K_F^\perp$ the corresponding leaf space projection.
		
		Out of a weight system on $C$, for each face $F$ we obtain a vector bundle $E_F=P_F\times_{H_F}V_F^\perp$ which we endow with the Riemannian metric $\mathtt g_{E_F}\coloneqq \mathtt g_{P_F}\times_{H_F} \mathtt g_{V_F^\perp}$, where $\mathtt g_{V_F^\perp}$ is the Euclidean metric on $V_F^\perp$. With respect to this metric, $\FF_F\coloneqq P_F\times_{H_F}\GG_F^\perp$ is a singular Riemannian foliation by \cite[Proposition 19]{MenRad19}. One sees directly that it is actually a Coxeter polar foliation. The leaf space projection of $E_F$ is denoted by $\pi_{E_F} \colon E_F\lra K_F^\perp,$ $[a,v]\mapsto \pi_F(v)$. The base projection of $E_F$ is denoted by $\rho_F \colon E_F\lra L_F$. 
		Define
		\[
			\phi_F=\rho_F\circ J_F \colon L_0\lra L_F.
		\]
		It is a locally trivial bundle with compact connected fiber $\mathcal L_{r_F}$; in particular it is a proper surjective submersion. For every $z\in L_0$ the point $J_F(z)\in E_F$ is regular. Keeping in mind that $(E_F,\FF_F)$ is Coxeter polar, we have that there exists a unique chamber cross-section $I^F_z \colon K_F^\perp\lra E_F$ passing through $J_F(z)$. This allows us to construct the end-point maps
		\[
			\eta_F \colon L_0\times K_F^\perp\lra E_F,\qquad
			\eta_F(z,s)=I_{z}^F(s).
		\]
	Note that we have $\eta_F(z,r_F)=J_F(z)$ and $\pi_{E_F}\circ \eta_F(z,\cdot) \colon K_F^\perp\lra K_F^\perp$ is the identity. For a fixed $s\in K_F^\perp$, the map $\eta_F(\cdot,s) \colon L_0\lra P$ is a surjective submersion onto $\pi_{E_F}^{-1}(s)$, which is the leaf of $(E_F,\FF_F)$ with quotient coordinate $s$.

\subsection{Compatibility conditions}
Let $C$ be a weighted Coxeter domain with weights \[\mathcal D=\bigl\{L_0,((V_F^\perp,\GG_G^\perp),P_F,J_F)_F\bigr\}.\] Fix an incidence $G\preceq F$, with $G$ singular. Recall that $\tau_{F,G}$ denotes the face of $K_G^\perp$ corresponding to vectors pointing to $F$. We also write $U_{F,G}=\mrm{span}\tau_{F,G}$. 

Choose $u\in\tau_{F,G}$ and consider the leaf $Z_{F,G}=\pi_{E_G}^{-1}(u)$; i.e. $Z_{F,G}=P_G\times_{H_G}\mathcal L_u$, where $\mathcal L_u$ is the leaf of $(V_G^\perp,\GG_G^\perp)$ with quotient coordinate $u$. Denote by $\mathcal N_{F,G}=\nu N_{\tau_{F,G}}\bigr\vert_{Z_{F,G}}$ the essential normal bundle of $Z_{F,G}$ in $E_G$. We have that $\mathcal N_{F,G}\lra Z_{F,G}$ is a smooth Euclidean vector bundle. The fiber at any $w\in Z_{F,G}$ with $\rho_G(w)=b$ is the stratum slice at $w$  with respect to the infinitesimal polar foliation on the fiber $(E_G)_b$. The fibers of $\mathcal N_{F,G}$ carry infinitesimal polar foliations, whose quotient cones are identified with $\kappa_{F,G}K_F^\perp$. Since $(E_G,\FF_G)$ is Coxeter polar, then the essential normal bundle $\mathcal N_{F,G}$ carries a Coxeter polar foliation compatible with the foliation on each of its fibers and whose leaf space is like-wise isometrically identified with $\kappa_{F,G}K_F^\perp$.

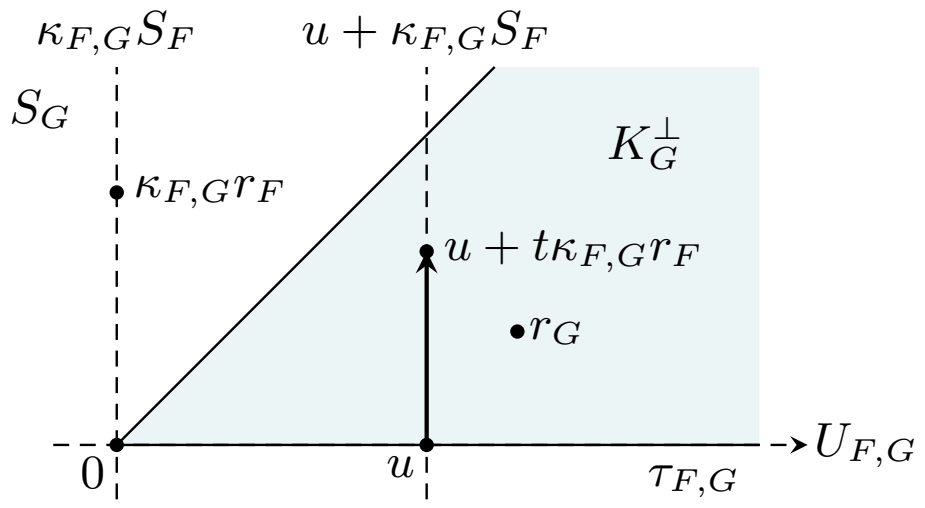
\begin{figure}[h!]
	\centering
	\begin{tikzpicture}[x=1cm,y=1cm,
		line width=.45pt,>=stealth,font=\footnotesize]
		\path[fill=teal!8] (0,0)--(4.25,0)--(4.25,2.50)--(2.5,2.50)--cycle;
		\draw (2.5,2.50)--(0,0)--(4.25,0);
		\node at (3.5,2.0) {$K_G^\perp$};
		\node at (-0.5,2.22) {$S_G$};
		\draw[densely dashed,->] (-.42,0)--(4.57,0)
		node[right,inner sep=1pt] {$U_{F,G}$};
		\node[below] at (3.82,0) {$\tau_{F,G}$};
		\coordinate (u) at (2.05,0);
		\coordinate (a) at (3.03,0);
		\draw[densely dashed] (0,-.36)--(0,2.50)
		node[above,inner sep=2pt] {$\kappa_{F,G}S_F$};
		\draw[densely dashed] (2.05,-.36)--(2.05,2.50)
		node[above,inner sep=2pt] {$u+\kappa_{F,G}S_F$};
		\draw[->,line width=.8pt] (u)--(2.05,1.28)
		node[midway,left,inner sep=3pt] {};
		\fill (u) circle (1.35pt) node[below left,inner sep=2pt] {$u$};
		\fill (0,1.67) circle (1.35pt)
		node[right,inner sep=3pt] {$\kappa_{F,G}r_F$};
		\fill (2.05,1.28) circle (1.35pt)
		node[right,inner sep=3pt] {$u+t\kappa_{F,G}r_F$};
		\fill (2.65,0.75) circle (1.35pt) node[right,inner sep=2pt] {$r_G$};
		\fill (0,0) circle (1.35pt) node[below left, inner sep=2pt] {$0$};
	\end{tikzpicture}
	\caption{Parameters occurring in the definition of $J_{F,G}$.}
	\label{fig: infinitesimal-parameters}
\end{figure}

The end-point maps extend by linearity in the chamber coordinates to maps $\eta_G \colon L_0\times S_G\lra E_G$ and to section immersions $I_z \colon S_F\lra E_G$.  Using this, we obtain two maps $\rho_{F,G} \colon L_0\lra Z_{F,G}$ and $J_{F,G} \colon L_0\lra \mathcal N_{F,G}$ defined as follows. For $z\in L_0$, we set
	\begin{align*}
		\rho_{F,G}(z)&\coloneqq \eta_G(z,u)=I_z^G(u), & 
		J_{F,G}(z)&\coloneqq \eta_G(z,\kappa_{F,G}r_F)=I_z^G(\kappa_{F,G}r_F),
	\end{align*}
where the value $J_{F,G}(z)$ is to be regarded as tangent vector based at $\rho_{F,G}(z)$ and normal to the leaf $Z_{F,G}$. We point out that $J_{F,G}(z)=\tfrac 1 t \bigl( \eta_G(z,u+t\kappa_{F,G}r_F)-\eta_G(z,u) \bigr)$ for a sufficiently small parameter $t>0$ (see Figure \ref{fig: infinitesimal-parameters}).

\begin{figure}[h!]
	\centering
	\begin{tikzpicture}[
		x=0.8cm,y=0.8cm,
		line width=.45pt,
		>=stealth,
		font=\scriptsize,
		every node/.style={inner sep=2pt}
		]
		
		\path[fill=teal!4]
		(0,.68)
		.. controls (.75,.98) and (2.55,.98) .. (3.30,.68)
		arc[start angle=90,end angle=-90,x radius=.28,y radius=.68]
		.. controls (2.55,-.98) and (.75,-.98) .. (0,-.68)
		arc[start angle=-90,end angle=-270,x radius=.28,y radius=.68]
		-- cycle;
		\draw (0,.68)
		.. controls (.75,.98) and (2.55,.98) .. (3.30,.68);
		\draw (0,-.68)
		.. controls (.75,-.98) and (2.55,-.98) .. (3.30,-.68);
		\node at (2.52,-0.4) {\tiny $\phi^{-1}_F(b)$};
		\draw[densely dashed] (0,0) ellipse (.28 and .68);
		\draw[densely dashed] (3.30,0) ellipse (.28 and .68);
		\node at (1.65,1.17) {$L_0$};
		.
		\draw[line width=.95pt] (1.65,0) ellipse (.36 and .90);
		\coordinate (sourcepoint) at (1.926,.579);
		\fill (sourcepoint) circle (1.45pt)
		node[above right] {$z$};
		
		\coordinate (endpoint) at (1.65,-2.12);
		\draw[->] (1.65,-1.00) -- (1.65,-2.02)
		node[midway,left,xshift=-2pt] {$\rho_{F,G}$};
		\draw (-.15,-2.28)
		.. controls (.50,-2.00) and (1.20,-2.05) .. (endpoint)
		.. controls (2.20,-2.22) and (2.95,-2.24) .. (3.40,-2.02);
		\fill (endpoint) circle (1.45pt) node[below] {$w$};
		\node[right] at (3.40,-2.02) {$Z_{F,G}$};
		
		\draw[->,line width=.75pt] (3.88,.15) -- (6.03,.15)
		node[midway,above,yshift=1pt] {$J_{F,G}$};
		
		\path[draw=teal!55,fill=teal!3]
		(6.30,-1.20) -- (9.70,-1.20) -- (10.25,1.20)
		-- (6.85,1.20) -- cycle;
		\node at (8.35,1.43)
		{ $(\mathcal N_{F,G})_w$};
		\coordinate (sliceorigin) at (8.20,0);
		\draw[densely dashed,draw=teal!45]
		(sliceorigin) ellipse (.65 and .435);
		\draw[line width=.95pt]
		(sliceorigin) ellipse (1.18 and .79);
		\coordinate (imagepoint) at (9.104,.508);
		\draw[->,line width=.75pt] (sliceorigin) -- (imagepoint);
		\fill (sliceorigin) circle (1.35pt) node[below left] {$0$};
		\fill (imagepoint) circle (1.45pt);
		\node at (9.55,0.81) {\tiny $J_{F,G}(z)$};
		
		\draw[->] (8.20,-.88) -- (8.20,-2.02)
		node[midway,right,xshift=2pt,yshift=-2pt] {leaf space projection};
		\draw[->] (6.60,-2.12) -- (10.30,-2.12)
		node[right] {$\kappa_{F,G}K_F$};
		\fill (6.60,-2.12) circle (1.1pt) node[below] {$0$};
		\fill (8.20,-2.12) circle (1.45pt) node[below] {$\kappa_{F,G}r_F$};
		
		\begin{scope}[shift={(-12,0.0)}]
			
			\path[draw=teal!55,fill=teal!3]
			(6.30,-1.20) -- (9.70,-1.20) -- (10.25,1.20)
			-- (6.85,1.20) -- cycle;
			\node at (8.37,1.46)
			{ $(E_F)_b\cong (V_F^\perp,\GG_F^\perp)$};
			\coordinate (sliceorigin) at (8.20,0);
			\node at (7.45,.9) {$\mathcal L_{r_F}$};
			\draw[densely dashed,draw=teal!45]
			(sliceorigin) ellipse (.65 and .435);
			\draw[line width=.95pt]
			(sliceorigin) ellipse (1.18 and .79);
			\coordinate (imagepoint) at (9.104,.508);
			\draw[->,line width=.75pt] (sliceorigin) -- (imagepoint);
			\fill (sliceorigin) circle (1.35pt) node[below left] {$0$};
			\fill (imagepoint) circle (1.45pt);
			\node at (9.55,0.71) {$J_{F}(z)$};
			
			\draw (6.6,-2.28)
			.. controls (7.10,-2.42) and (8.55,-1.74) .. (9.4,-2.02);
			\draw[->] (8.20,-.88) -- (8.20,-2.02)
			node[midway,right,xshift=2pt,yshift=-2pt] {$\rho_F$};
			
			\node at (6.3,-2.12) {$L_F$};
			\fill (8.20,-2.02) circle (1.45pt) node[below] {$b$};
		\end{scope}
	
	\draw[->,line width=.75pt] (-.36,.15) -- (-1.8,.15)
	node[midway,above,yshift=1pt] {$J_{F}$};
	\draw[->, line width=.75pt]  (-2.2,-2.12) -- (-.36,-2.12)  node[midway,above,yshift=1pt] {$\psi_{F,G}$};
		
	\end{tikzpicture}
	\caption{Diagram exemplifying the construction of $A_{F,G}$.}
	\label{fig: comparison embedding}
\end{figure}
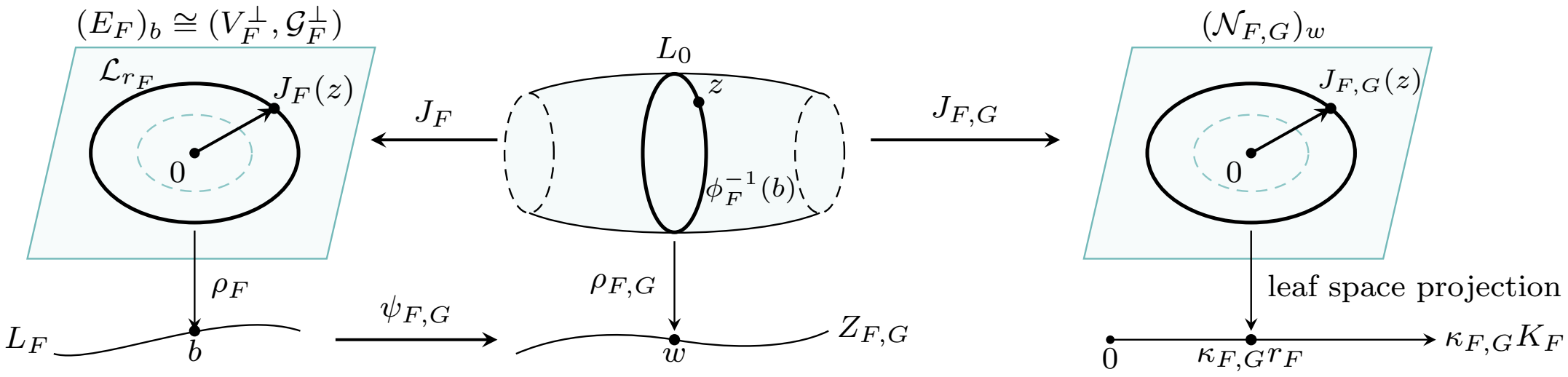

The map $\rho_{F,G}$ is a surjective submersion, while $J_{F,G}$ is a diffeomorphism onto a principal leaf of $\mathcal N_{F,G}$ with quotient coordinate $\kappa_{F,G}r_F$ (see Figure \ref{fig: comparison embedding}). Recall that the chamber of $\mathcal N_{F,G}$ is given by $K_uK_G^\perp=\kappa_{F,G}K_F^\perp$. These two maps, serve as to compare the normal geometry obtained from the incidence $G\preceq F$ and the weight directly attached to $F$.·

\begin{definition}\th\label{def-compatible-weights}
	A weighted Coxeter domain $(C,\mathcal D)$ is said to be \emph{legally weighted} if, for every incidence $G\preceq F$ with $G$ singular, the following two compatibility conditions hold:
	\begin{enumerate}[(i)]
		\item For all $z,z'\in L_0$,
		\[
			\phi_F(z)=\phi_F(z')
			\quad\Longleftrightarrow\quad
			\rho_{F,G}(z)=\rho_{F,G}(z').
		\]
		\item Whenever $\phi_F(z)=\phi_F(z')$, we have
		\[
			\bigl\langle J_F(z),J_F(z')\bigr\rangle_{E_F}
			=
			\bigl\langle  J_{F,G}(z), J_{F,G}(z')\bigr\rangle_{\mathcal N_{F,G}}.
		\]
	\end{enumerate}
\end{definition}

		The first condition makes the second meaningful. The second compatibility condition compares the ambient Euclidean inner products of the fibers of $E_F$ with the Euclidean inner products of the fibers of $\mathcal N_{F,G}$. A priori the compatibility conditions depend on the choice of $u\in \tau_{F,G}$. Now we show that this is not the case.
		
		\begin{lem}\label{lem-u-independent}
			Let $u$ and $u'$ be two possibly different points of $\tau_{F,G}$. The compatibility conditions of \th\ref{def-compatible-weights} hold with respect to $u$ if and only if they hold with respect to $u'$.
		\end{lem}
		\begin{proof}
			We set $Z\coloneqq P_G\times_{H_G}\mathcal L_u$ and $Z'\coloneqq P_{G}\times_{H_G}\mathcal L_{u'}$. These are the leaves of $(E_G,\FF_G)$ with quotient coordinates $u$ and $u'$, respectively. Similarly we denote the respective essential normal bundles by $\mathcal N$ and $\mathcal N'$, respectively. The construction of the map $\rho_{F,G}$ above yields, for the two choices $u$ and $u'$ in $\tau_{F,G}$, the pair of maps $\rho,\rho' \colon L_0\lra E_G$ defined by $z\mapsto \eta_G(z,u)$ and $z\mapsto \eta_G(z,u')$, respectively. We recall that $\rho$ and $\rho'$ define a fiber bundle over its image $Z$ and $Z'$, respectively. Note that since $u$ and $u'$, lie in the same face of $K_G^\perp$, then $\eta_G(\cdot,u)$ and $\eta_G(\cdot,u')$ have the same fibers by the uniqueness of face cross-sections. This implies that the first compatibility condition is independent of the choice of $u\in \tau_{F,G}$.

			On the other hand, the construction of the map $J_{F,G}$ above remains unchanged for $u$ or $u'$. The only difference, is that for $u$, we consider $J_{F,G}(z)$ an element of $\mathcal N$ and for $u'$, we consider the vector $J_{F,G}(z)$ as an element of $\mathcal N'$. To remind us of this subtle difference, we keep the notation $J \colon L_0\lra \mathcal N$ and $J' \colon L_0\lra \mathcal N'$. Let $w\in Z$ be fixed. Since $\rho$ and $\rho'$ have the same fibers, set $w'\in Z'$ as the unique point of $Z'$ for which $\rho'(z)=w'$ for all $z\in \rho^{-1}(w)$. To see that the second compatibility condition is independent of the choice of $u$, we need only to see that $\mathcal N_w$ and $\mathcal N'_{w'}$ coincide as vector subspaces of a fixed fiber $(E_G)_b$, where $b=\phi_G(z)$, for any $z\in \rho^{-1}(w)$. We may identify $(E_G)_{b}$ and its induced foliation with $(V_G^\perp,\GG_G^\perp)$. Under this identification, $\mathcal N_w$ and $\mathcal N_{w'}$ are the stratum normal slices of two points lying in the same chamber and in the same face of the chamber. Thus, by \th\ref{lem stratum slice bundle is trivial},  $\mathcal N_w$ and $\mathcal N_{w'}$ are related by ambient parallel transport. Since the ambient space is Euclidean space, parallel transport identifies $\mathcal N_w=\mathcal N_{w'}$ as vector subspaces. This completes the proof. 
		\end{proof}	 
		 
		 Let $(C,\mathcal D)$ be a legally weighted Coxeter domain. Fix an incidence $G\preceq F$ and a choice of $u\in \tau_{F,G}$. We define the map $\psi_{F,G} \colon L_F\lra Z_{F,G}$ given by $\phi_F(z)\mapsto\rho_{F,G}(z)$. The compatibility conditions imply that $\psi_{F,G}$ is a  well-defined bijection. Since both $\phi_F$ and $\rho_{F,G}$ are fiber bundle projections, we have that $\psi_{F,G}$ is a smooth diffeomorphism.

		 Fix $b\in L_F$ and write $w=\psi_{F,G}(b)$. By the compatibility conditions, we have that $\phi_F^{-1}(b)=\rho_{F,G}^{-1}(w)$. It follows that $J_{F,G}$ maps $\phi_F^{-1}(b)$ diffeomorphically onto a principal leaf of the stratum slice foliation $(\mathcal N_{F,G})_w$ at $w$ with quotient coordinate $\kappa_{F,G}r_F$ (see Figure \ref{fig: comparison embedding}). Hence, we obtain a map
		 \[
		 	\widetilde A_{F,G} \colon  J_F(L_0)\lra J_{F,G}(L_0), \qquad J_F(z)\lra J_{F,G}(z).
		 \]
		 Both $J_F(L_0)$ and $J_{F,G}(L_0)$ are fiber subbundles of $E_F$ and $\mathcal N_{F,G}$, respectively. The map $\widetilde A_{F,G}$ is fiber-preserving by the first compatibility condition and in each fiber is a diffeomorphism. Since $\widetilde A_{F,G}$ covers the diffeomorphism $\psi_{F,G} \colon L_F\lra Z_{F,G}$, we obtain that $\widetilde A_{F,G}$ is a diffeomorphism. The intersection of $J_F(L_0)$ and $J_{F,G}(L_0)$ with the fibers of $E_F$ and $\mathcal N_{F,G}$, respectively, are full submanifolds of the respective fibers. In particular a point $e\in (E_F)_b$ may be written as
		 \[
		 	e=\sum_{i=1}^N c_iJ_{F}(z_i), \qquad z_i\in \phi_F^{-1}(b)\subset L_0, \; c_i\in \R.
		 \]
		 We define the map $A_{F,G} \colon E_F\lra \mathcal N_{F,G}$ by 
		 \[
		 A_{F,G}\Bigr(  \sum_{i=1}^N c_i J_F(z_i)  \Bigr) \coloneqq \sum_{i=1}^N c_i J_{F,G}(z_i),
		 \]
		 where the $z_i$ above belong to the same fiber of $\phi_F$. We claim that $A_{F,G}$ is well-defined. Indeed, if $\sum_ic_iJ_F(z_i)=0$. Then, by the second compatibility condition, we have
		 \begin{align*}
		 	\Bigr\Vert \sum_{i=1}^N c_i J_{F,G}(z_i) \Bigr\Vert^2_{\mathcal N_{F,G}}&= \sum_{i,j} c_ic_j \langle J_{F,G}(z_i),J_{F,G}(z_j) \rangle_{\mathcal N_{F,G}} \\ &= \sum_{i,j} c_i c_j \langle J_F(z_i),J_F(z_j)\rangle_{E,F} = \Bigr\Vert\sum_{i=1}^N c_i J_{F}(z_i) \Bigr\Vert^2_{E,F}=0.  
		 \end{align*}
		This implies that $A_{F,G}$ is well-defined and fiberwise linear. Clearly, the restriction of $A_{F,G}$ to $J_F(L_0)$ coincides with $\widetilde A_{F,G}$. In particular, $A_{F,G}$ is fiberwise a linear isometry.
		
		\begin{thm}\th\label{thm normal comparison}
				Let $(C,\mathcal D)$ be a legally weighted Coxeter domain. For every incidence $G\preceq F$, with $G$ singular, there are a unique diffeomorphism
			$
			\psi_{F,G} \colon L_F\lra Z_{F,G}
			$
			and a Euclidean vector-bundle isomorphism
			$
			A_{F,G} \colon E_F\lra\mathcal N_{F,G}
			$
			covering $\psi_{F,G}$, such that
			\[
				\psi_{F,G}\circ \phi_F=\rho_{F,G},
				\qquad
				A_{F,G}\circ J_F=J_{F,G}.
			\]
			The map $A_{F,G}$ is foliated and its induced quotient map is $\kappa_{F,G}$.
		\end{thm}
		\begin{proof}
			The existence and construction of $A_{F,G}$ and $\psi_{F,G}$ have already been proven. We need only to show that $A_{F,G}$ is foliated and its quotient map is $\kappa_{F,G} \colon K_F^\perp\lra K_{u}K_{G}^\perp$. Note that, fiberwise, $A_{F,G}$ takes the principal leaf $\mathcal L_{r_F}$ of $(V_F^\perp,\GG_F^\perp)$ diffeomorphically onto the principal leaf $\mathcal L_{F,G}$ of $(\mathcal N_{F,G})_w$ with quotient coordinate $\kappa_{K,F}r_F$ for some $w\in Z_{F,G}$. Since these principal leaves are isoparametric submanifolds, then the foliations are given by the image of the endpoint maps of parallel field along them. Hence, $A_{F,G}$ is fiberwise foliated. Since the structure group of $E_F$ and of $\mathcal N_{F,G}$ is $H_F$, we have that $A_{F,G}$ is foliated. Its quotient map extends by linearity to an isometry of sections $S_F\lra \kappa_{F,G}S_F$ that preserves the chambers. Moreover, this map sends $r_F$ to $\kappa_{F,G}r_F$. Since $r_F$ satisfies property (G), we have that $\kappa_{F,G}$ is the unique map that does this. This completes the proof.·
		\end{proof}
		\begin{cor}
			If $(C,\mathcal D)$ is a legally weighted Coxeter domain, then for every incidence $G\preceq F$ the end-point maps are related by
			\[
				A_{F,G}\circ \eta_F(z,s) = \eta_G(z,\kappa_{F,G}s), \qquad s\in K_F^\perp.
			\]
			In particular, for any $a\in \tau_{F,G}$, the map $L_F\lra E_G$ given by $\phi_F(z)\mapsto \eta_G(z,a)$ is a diffeomorphism onto the leaf of $(E_G,\FF_G)$ with quotient coordinate $a\in \tau_{F,G}\subset K_G^\perp$.
		\end{cor}
		
	Let $L$ be a leaf of $(E_G,\FF_G)$ with quotient coordinate $a_0\in \tau_{F,G}$. Let $A$ be an open neighborhood of $a_0$ in $\tau_{F,G}$ that is relatively compact in $\tau_{F,G}$. Then, there exists some $\epsilon>0$ such that the set 
		\[
		O= \{a+\kappa_{F,G}s\mid a\in A, s\in K_{F}^\perp, \;\Vert s\Vert<\epsilon \}
		\] 
		is an open neighborhood of $a_0$ in $K_G^\perp$ that only meets faces of $K_{G}^\perp$ that are $\preceq$-comparable with $F$. Therefore, $U=\pi_{E_G}^{-1}(O)$ is a saturated tubular neighborhood of $L$ in $E_G$. By \th\ref{th tubneigh of stratum}, the normal neighborhood of $L$ in $E_{G}$, with its induced foliation, is foliated vector isomorphic to $T_a(\tau_{F,G})\times \mathcal N_{F,G}$. Hence, using the expression of the fiberwise Euclidean normal exponential and \th\ref{thm normal comparison}, we obtain the following.

		\begin{thm}\th\label{th tubular comparison}
			Let $(C,\mathcal D)$ be a legally weighted Coxeter domain. Fix an incidence $G\preceq F$. Let $L$ be a leaf of $(E_G,\FF_G)$ having quotient coordinate $a_0\in \tau_{F,G}$. Then, there exists an open neighborhood $A$ of $a_0$ in $\tau_{F,G}$, and some $\epsilon>0$ such that the map 
			\[
				\mathcal T \colon A \times E_F^\epsilon \lra U,\qquad (a,\eta_F(z,s))\mapsto \eta_G(z,a+\kappa_{F,G}s),
			\]
			is a foliated diffeomorphism, where $U$ is a saturated tubular neighborhood of $L$ in $E_G$ and $E_F^\epsilon$ is the disk subbundle of $E_F$ of radius $\epsilon$. The induced quotient map is given by $(a,s)\mapsto a+\kappa_{F,G}s$, where $a\in A$ and $s\in K_F^\perp$ has radius $<\epsilon$. Here we consider the (Coxeter polar) foliation on $A\times E_{F}^\epsilon$ given by the product of the trivial foliation on $A$ by points and the restriction of $\FF_{F}$ to $E_F^\epsilon$.
 		\end{thm}
 	
 	\subsection{Weight-preserving diffeomorphisms} 
 	We want to reconstruct a Coxeter polar foliation out of a legally weighted Coxeter domain. Moreover, we also want to recognize when two legally weighted Coxeter domains yield the same Coxeter polar foliation, up to foliated diffeomorphism. To this end, we introduce the notion of weight-preserving diffeomorphisms.
 	
 	Let $C,C'$ be Coxeter domains. Recall that a reflection diffeomorphism $\Theta \colon C\lra C'$ is a face-preserving homeomorphism which, in reflected charts, admits smooth local diffeomorphic lifts intertwining the reflections in the corresponding walls (see Section \ref{sect corners}). By \th\ref{lem reflection diffeos}, there is an associated bijection $\alpha$ between the faces of $C$ and the faces of $C'$. Let $F$ be a face of $C$ and put $F'=\alpha(F)$. By \th\ref{lem reflection diffeos}, for any $x\in F$, the derivative $(d\Theta)_x$ maps the normal cone $K_F^\perp$ onto $K_{F'}^\perp$. Denote by $R_x$ the normal derivative $d^\perp\Theta_x \colon S_F\lra S_{F'}$. Note that $R_x$ need not be an isometry, however, $\kappa^\Theta_F\coloneqq R_x(R_x^\ast R_x)^{-1/2}$ is a linear isometry sending each inward unit normal to its corresponding unit normal  and is independent of the choice of $x\in F$. Moreover, for every incidence $G\preceq F$, putting $G'=\alpha(G)$, we have
 	\[
 		\kappa_G^\Theta\circ\kappa_{F,G}
 		=\kappa'_{F',G'}\circ\kappa_F^\Theta.
 	\]
 	Now suppose that $\mathcal D=\bigr\{L_0,((V_F^\perp,\GG_F^\perp),P_F,J_F)_F\bigr\}$ and $\mathcal D'=\bigr\{L_0',((V'_{F'},\GG'_{F'}),P'_{F'},J'_{F'})_{F'}\bigr\}$ are a system of weights for $C$ and $C'$, respectively.
 	\begin{definition}\label{def-weight-isomorphism}
 		 A \emph{weight-preserving diffeomorphism} $(C,\mathcal D)\lra (C',\mathcal D')$ consists of
 		 a reflection diffeomorphism $\Theta \colon C\lra C'$, a diffeomorphism $f \colon L_0\lra L'_0$, and, for every singular face $F$ a foliated Euclidean vector-bundle isomorphism $\Phi_F \colon E_F\lra E'_{F'}$ whose induced map on the quotients is $\kappa_F^\Theta$, and satisfying
 		\begin{equation}\label{eq-smooth-weight-attachment}
 			\Phi_F(J_F(z))
 			=\eta'_{F'}\bigl(f(z),\kappa_F^\Theta(r_F)\bigr),
 			\qquad z\in L_0.
 		\end{equation}
 		The base diffeomorphism covered by $\Phi_F$ is denoted by $f_F \colon L_F\lra L'_{F'}$. 
 	\end{definition}
 	
 	We remark that a weight-preserving diffeomorphism does not require the auxiliary choices $r'_{F'}$ and $\kappa_F^\Theta(r_F)$ to agree. If they do agree, equation \eqref{eq-smooth-weight-attachment} reads simply as $\Phi_FJ_F=J'_{F'}f$. In general, Equation \eqref{eq-smooth-weight-attachment} compares $J_F$ with the parallel principal leaf of $E'_{F'}$ labeled by $\kappa_F^\Theta(r_F)$. By composing with the projection $\rho_{F'}'$, we obtain  $f_F \circ \phi_F = \phi'_{F'} \circ f$. Moreover, since the induced map on the quotients is $\kappa^\Theta_F \colon K_F^\perp\lra K^\perp_{F'}$, we have
 	\begin{equation}\label{eq-smooth-weight-endpoints}
 		\Phi_F\bigl(\eta_F(z,s)\bigr)
 		=\eta'_{F'}\bigl(f(z),\kappa_F^\Theta s\bigr),
 		\qquad s\in S_F.
 	\end{equation}
	
	\begin{rmk}\th\label{change of generic parameter}
		Let $(C,\mathcal D)$ be a weighted domain. Define another system of weights $\mathcal D'$ as follows. Leave $L_0$, $(V_F^\perp,\GG_F^\perp)$ and $\rho_F \colon P_F\lra L_F$ unchanged. For each singular face choose another $\bar r_F\in\operatorname{int}K_F^\perp$ satisfying condition (G) and put
		\[
		\bar J_F(z)=\eta_F(z,\bar r_F).
		\]
		Then, the identity of $C$, the identity of $L_0$, and the identity maps of the Euclidean bundles $E_F$ define a weight-preserving diffeomorphism $(C,\mathcal D)\lra (C,\mathcal D')$.
	\end{rmk}

\subsection{Geometric weights}\label{SS: Geometric Weights}

We now start with a Coxeter polar foliation $(M,\FF)$ and construct a weight system for its leaf space $C=M^*$. We show that, together with this system of weights, $C$ is a legally weighted Coxeter domain.

Fix a chamber $C$ and a regular leaf $L_0$. By identifying the leaf space $M^*$ with $C$, we obtain the end-point map $\eta \colon L_0\times C\lra M$ defined by $\eta(z,s)=\iota_z(s)$, where $\iota_z \colon C\lra M$ is the unique chamber cross-section passing through $z$. It is well known that $\eta$ defines a smooth foliated surjection with respect to the foliation $L_0\times \{pts\}$ on $L_0\times C$, see \cite{ToDi06,Ale10}. Fix a point $z_0\in L_0$. For every singular face $F$, choose $x_F\in F$ and put $p_F=\eta(z_0,x_F)$. For every singular face $F$ set $L_F=L_{x_F}$, $(V_F^\perp,\GG_F^\perp) = (V_{p_F}^\perp, \FF_{p_F}^\perp)$ and $H_F=\mrm O(\GG_F^\perp)$. By the slice theorem, and because $(M,\FF)$ is Coxeter polar, there exists an $H_F$-principal bundle $P_F\lra L_F$ such that $E_F=P_F\times_{H_F}V_F^\perp$, is identified with the essential normal bundle of $L_F$. We endow it with the (Coxeter polar) foliation $\FF_F=P_F\times_{H_F}\GG_F^\perp$. For a face $F$, choose any point $r_F$ in $\mrm{int}K_F^\perp$ satisfying condition (G). For sufficiently small $\epsilon>0$, the point
$\
x_{F,\epsilon}=\exp_{x_F}(\epsilon r_F)
$ is regular and corresponds to a leaf contained in a  saturated  tubular neighborhood $U_F$ of $L_F$. We write $\xi_F \colon U_F\lra \nu L_F$ for the (smooth) inverse of the normal exponential. We define 
\[
	J_F \colon L_0\lra E_F,\qquad z\mapsto \tfrac 1 \epsilon \xi_F\bigl(\eta(z,x_{F,\epsilon})\bigr).
\]
The vector $J_F(z)$ lies in $\nu_{q}N_F$, where $q=\eta(z,x_F)$ since the geodesic $t\mapsto \eta(z,x_{F,t})$ is horizontal and projects to a geodesic in $C$ that is normal to $F$ with tangent vector $r_F$ at  its initial point $x_F$. It follows that $J_F(z)=(d\iota_z)_{x_F}r_F$, where $\iota_z$ is the cross-section passing through $z$. Therefore, the definition of $J_F$ is independent of the sufficiently small choice of $\epsilon$. Horizontal identification of $L_0$ with the regular leaf $L_{x_{F,\epsilon}}$ is a (horizontal) diffeomorphism. The inverse normal exponentiation, and the homothethies are foliated diffeomorphisms. Hence, $J_F$ is a diffeomorphism onto the principal leaf of $(E_F,\FF_F)$ with quotient coordinate $r_F$; i.e. $J_F \colon L_0\lra P_F\times_{H_F}\mathcal L_{r_F}$, where $\mathcal L_{r_F}$ is the (principal) leaf of $(V_F^\perp,\GG_F^\perp)$ with quotient coordinate $r_F$. 

\begin{definition}
	The system of weights $\mathcal D=\bigr\{L_0,((V_F^\perp,\GG_F^\perp),P_F,J_F)_F\bigr\}$ of $C$ obtained above are called the \emph{geometric weights of} $(M,\FF)$.
\end{definition}

\begin{rmk}
	It may seem that the geometric weights of $(M,\FF)$ depend on the choice of principal leaf $L_0$ with a point $z_0\in L_0$, and base-points $x_F\in F$. However, \th\ref{lem stratum slice bundle is trivial} and \th\ref{th tubneigh of stratum} imply that the weighted Coxeter domains obtained from two different sets of such choices are weight-preserving diffeomorphic with the identity map on $C$.
\end{rmk}

Recall that we put $\phi_F=\rho_F\circ J_F \colon L_0\lra L_F$. In the geometric weights, the end-point maps $\eta_F \colon L_0\times K_F^\perp\lra E_F$ are related to the global end-point map $\eta \colon L_0\times C\lra M$ by 
\begin{equation}\label{eq-geometric-endpoints}
	\exp_{\phi_F(z)}\bigl(t\eta_F(z,s)\bigr)
	=\eta\bigl(z,\exp_{x_F}(ts)\bigr),
	\qquad s\in K_F^\perp,
\end{equation}
for sufficiently small $t\ge0$. Indeed, note that
$(d\iota_z)_{x_F}=\eta_F(z,\cdot) \colon K_F^\perp\lra E_F$ is the chamber cross-section for $(E_F,\FF_F)$ passing through $J_F(z)$. Hence, we have
\begin{align*}
	\exp_{\phi_F(z)}(t\eta_F(z,s))&=\exp_{\phi_F(z)}((d\iota_z)_{x_F}(ts))=\iota_z (\exp_{x_F}(ts))=\eta(z,\exp_{x_F}(ts)).
\end{align*}

We finish this section by showing that the geometric weights satisfy the compatibility conditions of \th\ref{def-compatible-weights}.·

\begin{thm}\th\label{thm-geometric-compatibility}
	Let $(M,\FF)$ be a Coxeter polar foliation with chamber $C=M^\ast$. Let $\mathcal D$ denote the geometric weights of $(M,\FF)$. Then $(C,\mathcal D)$ is a legally weighted Coxeter domain. 
\end{thm}
\begin{proof}
	Fix an incidence $G\preceq F$ of singular faces. The normal exponential restricts to a foliated diffeomorphism $\exp_G \colon \mathcal V_G\lra U_G$, where $\mathcal V_G$ is an open neighborhood of the zero section of $\nu L_G\lra L_G$. We may choose $u\in\tau_{F,G}$ sufficiently small that the leaf $Z_{F,G}$ of $(E_G,\FF_G)$ with quotient coordinate $u$ is contained in $\mathcal V_G$. Put $x=\exp_{x_G}^C(u)\in F$.
	
	By \th\ref{th tubneigh of stratum}, parallel transport from $x_F$ to $x$ induces a foliated Euclidean vector-bundle isomorphism $\mathcal P \colon E_F\lra N_F\vert_{L_x}$ covering the horizontal diffeomorphism $h \colon L_F\lra L_x$ given by $h(\phi_F(z))=\eta(z,x)$. Since parallel transport preserves the inward wall normal fields along each face cross-section, we have·
	\[
	\mathcal P(J_F(z))=(d\iota_z)_x\bigl(r_F(x)\bigr).
	\]
	Thus $P\circ J_F \colon L_0\lra E_x$ is a diffeomorphism from $L_0$ onto the principal leaf subbundle of $E_x$ with quotient coordinate $r_F$.  Now we make the following  replacement of the weight attached to $F$ for the incidence under consideration 
	\[
	L_F=L_x,\qquad
	E_F=\nu N_F|_{L_x},\qquad
	J_F(z)=(d\iota_z)_x(r_F), \;z\in L_0
	\]
	Replacing the weight attached to $F$ by this ``transported'' weight based at $x$ changes neither the fibers of $\phi_F=\eta(\cdot,x)$ nor the inner products of the image vectors of the regular leaf identification in each fiber.

	By the geometric end-point identity~\eqref{eq-geometric-endpoints}, we have
	\[
	\exp_G\bigl(\rho_{F,G}(z)\bigr) = \exp_G\bigl(\eta_G(z,u)\bigr) = \eta(z,x)
	= \phi_F(z).
	\]
	Since $\exp_G$ is injective on $\mathcal V_G$, the first compatibility condition follows.
	
	Now we prove that the second compatibility condition holds. Let $\xi$ be a parallel inward wall normal field along $F$ associated to a wall through $F$. Let $r$ be the associated reflection on $\widetilde \Sigma$. We have
	\begin{align*}
		(dr)_x\circ (d\exp_{x_G})_u \bigl((\xi(x_G)\bigr)&= d(\exp_{x_G}\circ (dr)_{x_G})(\xi(x_G)) \\
		&= -(d\exp_{x_G})_u \bigl(\xi(x_G)\bigr).
	\end{align*}
	Hence, $R\coloneqq (d\exp_{x_G})_u$ sends an inward normal in $U_{F,G}^\perp=\kappa_{F,G}S_F$ to a vector proportional to an inward wall normal (of the same wall) in $S_F$. Hence, it defines a linear isomorphism $R \colon \kappa_{F,G}S_F\lra S_F$ that preserves the incident faces. Fix a point $w\in Z_{F,G}$. Differentiating equation \eqref{eq-geometric-endpoints} at $s=u$ yields
	\[ 
	(d\exp_{G})_w\circ (d\iota_z)_{x_G}(\zeta)=(d\iota_z)_{x}\circ R(\zeta),\qquad \zeta\in \kappa_{F,G}K_F^\perp, \; z\in \rho_{F,G}^{-1}(w).
	\]
	Hence $D\coloneqq (d\exp_G) \colon \mathcal N_{F,G}\lra E_F$ is a fiberwise foliated linear map  with induced quotient map $\kappa_{F,G}K_F^\perp\lra K_F^\perp$ given by $\zeta\mapsto R(\zeta)$. The first compatibility condition implies that $D$ is injective, and the fact that $D$ is foliated with surjective induced quotient map shows that $D$ is fiberwise a linear isomorphism that takes sections to section. As in \th\ref{lem from isomor to isomet}, we may take fiberwise the orthogonal part $Q=D(D^*D)^{-1/2} \colon \mathcal N_{F,G}\lra E_{F}$. Then $Q$ is foliated, takes sections to sections and is fiberwise a linear isometry. Its induced quotient map is the orthogonal part of $R$; i.e. $\kappa_{F,G}^{-1}$. In particular, for $z\in \rho_{F,G}^{-1}(w)$, we have
	\[
		Q_w(J_{F,G}(z))= Q_w((d\iota_z)_{x_G}(\kappa_{F,G}r_F))=(d\iota_z)_{x_F}(r_F)=J_F(z).
	\]
	Since $J_F$ and $J_{F,G}$ are related by a fiberwise isometry, the second compatibility condition follows.
\end{proof}

\section{Reconstruction and Classification of Coxeter Polar foliations}

We now show that a legally weighted Coxeter Polar domain determines a Coxeter polar foliation, and this foliated manifold is unique up to section-preserving foliated diffeomorphism.

\begin{thm}\th\label{reconstruction thm}
	Let $(C,\mathcal D)$ be a legally weighted Coxeter domain. There exists a Coxeter polar foliation $(M(\mathcal D),\FF(\mathcal D))$ whose weighted leaf space is weight-preserving diffeomorphic to $(C,\mathcal D)$. Conversely, if $(M,\FF)$ is some Coxeter polar foliation whose weighted leaf space is weight-preserving diffeomorphic to $(C,\mathcal D)$, then $(M,\FF)$ is section-preserving foliated diffeomorphic to $(M(\mathcal D),\FF(\mathcal D))$.
\end{thm}
We dedicate the following sections to the proof of the theorem above.

\subsection{The reconstruction}
As usual, the weights are denoted by $\mathcal D=\bigr\{L_0,((V_F^\perp,\GG_F^\perp),P_F,J_F)_F\bigr\}$.  Consider the equivalence relation $\sim$ on $L_0\times C$ defined by
\begin{equation*}\label{eq-reconstructed-space}
	(z,x)\sim(z',x')
	\;\text{ if }\;
	\begin{cases}
		x=x'\in F,\\
		\phi_F(z)=\phi_F(z').
	\end{cases}
\end{equation*}
We consider $M(\mathcal D)=(L_0\times C)/\sim$ endowed with the quotient topology induced by the quotient map $\Psi \colon L_0\times C\lra M(\mathcal D)$, and the partition $\FF(\mathcal D)$ of $M(\mathcal D)$, by sets of the form $L_x=\Psi(L_0\times\{x\})$, where $x$ varies among the points of $C$. We refer to $(M(\mathcal D),\FF(\mathcal D))$ as the \emph{reconstructed foliation} of $(C,\mathcal D)$. In this section we prove the first statement of \th\ref{reconstruction thm}. Namely, we prove the following.

\begin{thm}
	$M(\mathcal D)$ admits a smooth structure and a complete Riemannian metric for which the reconstructed foliation $(M(\mathcal D),\FF(\mathcal D))$ is a Coxeter polar foliation whose quotient is isometric to $C$. The leaf over $x\in F$ is diffeomorphic to $L_F$ and its essential normal bundle is isomorphic to $E_F$.
\end{thm}
\begin{proof}
	Choose a fixed countable locally finite cover $\{C_\alpha\}$ of $C$ by small normal metric balls $C_\alpha=C(q_\alpha,\epsilon_\alpha)$ centered at $q_\alpha$. For every $\alpha$, fix an exponential chart $\chi_\alpha \colon A_\alpha\lra C_\alpha$
	centered at $(0,0)$, where $A_\alpha$ is an open subset of  $T_{q_\alpha}G\times K_G$, where $G$ is the face containing $q_\alpha$. We shrink $C_\alpha$ so that if $C_\alpha\cap F\neq \emptyset,$ then $G\preceq F$, for any face $F$ of $C$. For any $\alpha$, we put $\mathcal O_\alpha\coloneqq \Psi(L_0\times C_\alpha)$. It follows from the properties of quotient spaces that $\{\mathcal O_\alpha\}$ is an open cover of $M(\mathcal D)$.  Let $G$ be the face containing $q_\alpha$. We construct a chart over $\mathcal O_\alpha$ based on the foliated model
	\[
	\mathcal U_\alpha
	=\bigl\{(a,v)\in T_{q_\alpha}G\times E_G \mid
	(a,\pi^{E_G}(v))\in A_\alpha\bigr\},\qquad
	\FF_\alpha=\{\mathrm{pts}\}\times\FF_G.
	\]
	The leaf projection map $\pi_\alpha \colon \mathcal U_\alpha\lra A_\alpha$ is given by
	$
	\pi_\alpha(a,v)=(a,\pi_{E_G}(v))
	$. We define the chart $\mathcal E_\alpha \colon O_\alpha\lra \mathcal U_\alpha$ by
	\[
		\Psi\bigl( z, \chi_{\alpha}(a,s)\bigr) \mapsto \bigl( a , \eta_G(z,s)  \bigr),\qquad a\in T_{q_\alpha}G, \;s\in K_{G}^\perp 
	\] 
	\begin{lem}\th\label{lem smooth overlaps}
		The charts $\mathcal E_\alpha \colon \mathcal O_\alpha\lra \mathcal U_\alpha$ are foliated homeomorphisms. At the overlaps $\mathcal O_\alpha\cap \mathcal O_\beta$ the transition maps $G_{\alpha\beta}=\mathcal E_\alpha\circ \mathcal E_\beta^{-1}$ are smooth, foliated and satisfy the cocycle conditions.
	\end{lem}
	\begin{proof}[Proof of the lemma]
		Note that $\mathcal E_\alpha$ is induced by the foliated surjection $\widetilde{\mathcal E}_\alpha \colon L_0\times C_\alpha\lra \mathcal U_\alpha$ defined by  $(z,\chi_\alpha(a,s))\mapsto (a.\eta_G(z,s))$. Note also that $\widetilde{\mathcal E}_\alpha$ is smooth in the reflected charts of $C_\alpha$. In particular, it is continuous. Moreover, the first compatibility condition implies that
		\[
			\widetilde {\mathcal E}_\alpha(z,x)=\widetilde{\mathcal E}_\alpha(z',x')
			\quad\text{if and only if}\quad x=x'\; \text{ and } \phi_F(z)=\phi_F(z').
		\]
		It follows that $\mathcal E_\alpha \colon \mathcal O_\alpha\lra \mathcal U_\alpha$ is a continuous bijection. It is also easy to see that $\widetilde{\mathcal E}_\alpha$ is a proper surjection between locally compact Hausdorff spaces. Hence, it is a quotient map. This implies that $\mathcal E_\alpha$ is a homeomorphism.

		Now we prove that the transitions are smooth and foliated. Let $x_0\in C_\alpha\cap C_\beta$ and let $F$ denote the face to which $x_0$ belongs to. We denote by $G_\alpha$ and $G_\beta$ the central faces of $C_\alpha$ and $C_ \beta$, respectively.  By construction, we have that $G_\alpha\preceq F$. We fix an open neighborhood $O$ of $x_0$ contained in the intersection $C_\alpha\cap C_\beta$. Write $(a_\alpha,u_\alpha)=\chi_\alpha^{-1}(x_0)$. It follows that $u_\alpha\in \tau_{F,G}$. Choose also an exponential chart $\chi_0 \colon A_0\lra O$, where $A_0$ is an open neighborhood of $(0,0)$ in $K_{x_0}C$. Let $Q_{\alpha}$ be the open neighborhood of $(a_\alpha,u_\alpha)$ in $A_\alpha$ for which $\chi_\alpha(Q_{\alpha})=O$ (see Figure \ref{fig: transition maps}).
		
		\begin{figure}[h!]
	\centering

	\begin{tikzpicture}[
		x=1cm,y=1cm,
		line width=.45pt,
		>=stealth,
		font=\footnotesize
		]
	
		\begin{scope}[shift={(1.15,0)}]
			\path[fill=teal!8]
			(.70,0)
			arc[start angle=0,end angle=180,radius=.70]
			--cycle;
			
			\draw (-1.20,0) node[left,inner sep=2pt] {$T_{x_0}F$}--(1.20,0);
			\draw (.70,0)
			arc[start angle=0,end angle=180,radius=.70];
			
			\fill (0,0) circle (1.3pt)
			node[below,inner sep=2pt] {$0$};
			
			\node at (0,.31) {$A_0$};
			\node at (0,-.91) {$K_{x_0}C=T_{x_0}F\oplus K_F^\perp$};
		\end{scope}
		
		\begin{scope}[shift={(9,0)}]
			\path[fill=teal!4]
			(0,0)--(2.65,0)
			arc[start angle=0,end angle=60,radius=2.65]
			--cycle;
			
			\draw (0,0)--(2.65,0);
			\draw (0,0)--(60:2.65);

			\fill (0,0) circle (1.1pt)
			node[below left,inner sep=2pt] {$0$};

			\path[fill=teal!12]
			(2.15,0)
			arc[start angle=0,end angle=180,radius=.55]
			--cycle;
			
			\draw (2.15,0)
			arc[start angle=0,end angle=180,radius=.55];
			
			\fill (1.60,0) circle (1.3pt)
			node[below,inner sep=3pt] {$(a_\alpha,u_\alpha)$};
			
			\node at (3.1,-0.1) {$\tau_{F,G_{\alpha}}$};
			
			\node at (1.60,.24) {$Q_\alpha$};
			\node[right, inner sep=2pt] at (2.2,1.5) {$A_\alpha\subset K_{q_\alpha}C$};
		\end{scope}
		
		\node at (5.7,0.85) {$K_{q_\alpha}C$};

		\begin{scope}[shift={(4.15,0)},rotate=-12]
			\path[fill=teal!4]
			(0,0)
			.. controls (.70,.7774) and (.60,1.60) ..
			(1.90,2.35)
			--(2.65,.45)
			.. controls (1.65,-.58) and (1,-.2126) ..
			(0,0)
			--cycle;
			
			\path[fill=teal!12]
			(1.0768,-.2300832)
			.. controls (1.4096,-.2653312)
			and (1.7312,-.2259552) ..
			(2.0864,-.0127296)
			.. controls (2.15,.72) and (1.15,.60) ..
			(1.0768,-.2300832)
			--cycle;
			
			\draw
			(1.0768,-.2300832)
			.. controls (1.15,.60) and (2.15,.72) ..
			(2.0864,-.0127296);

			\draw (0,0)
			.. controls (1,-.2126) and (1.65,-.58) ..
			(2.65,.45);
			
			\draw (0,0)
			.. controls (.70,.7774) and (.60,1.60) ..
			(1.90,2.35);
			
			\fill (0,0) circle (1.3pt)
			node[below left,inner sep=.6pt] {$q_\alpha\in G_\alpha$};
			
			\fill (1.5732,-.2145888) circle (1.3pt)
			node[below,inner sep=3pt] {$x_0$};
			
			\node at (1.57,.17) {$O$};
			\node[below right,inner sep=2pt] at (2.38,.20)
			{$F$};
			
		\node at (1.59,1.1) {\small $C_\alpha$};
		\end{scope}
		
		\draw[->] (1.15,.85)
		.. controls (1.45,1.40) and (3.25,1.65) ..
		node[pos=.53,above,inner sep=3pt] {$\chi_0$}
		(5.2,.1);
		
		\draw[<-] (7,.93)--
		node[above,inner sep=3pt] {$\chi_\alpha$}
		(9.3,.93);

	\end{tikzpicture}
	\caption{Recentered charts in a two-dimensional chamber}
	
	\label{fig: transition maps}
\end{figure}
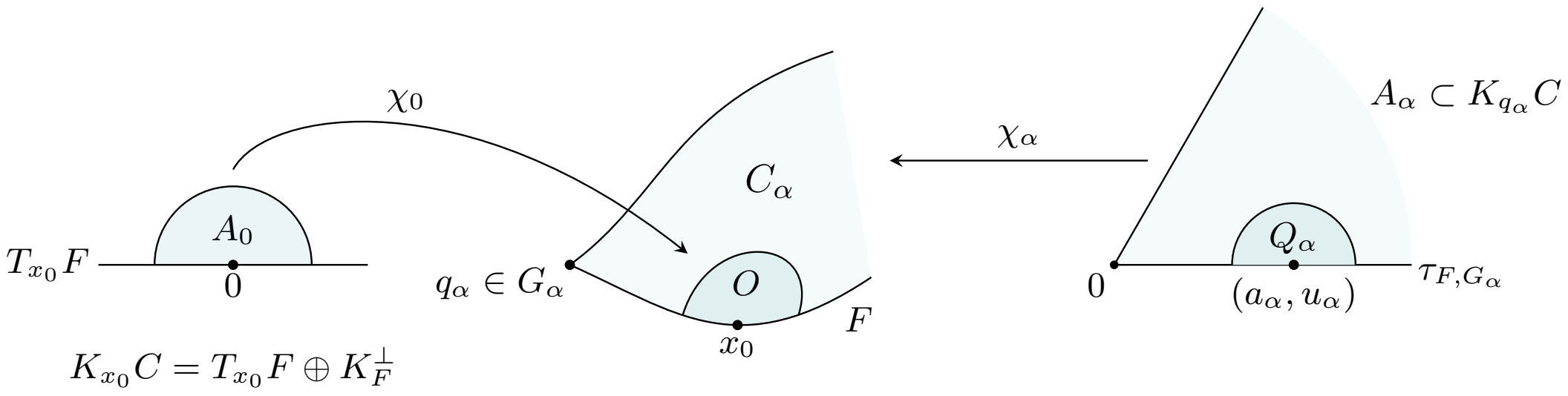
		
		 A tubular neighborhood of the leaf of $(\mathcal U_\alpha,\FF_\alpha)$ with quotient coordinate $(a_\alpha,u_\alpha)$ is given by $\mathcal N_{\alpha}=\pi_\alpha^{-1}(Q_\alpha)$.  Since $C$ is legally weighted, by \th\ref{th tubular comparison} there exists a foliated diffeomorphism $\mathcal T_\alpha \colon \mathcal U_0\lra \mathcal N_{\alpha}$, where
		\[
			\mathcal U_0=\{ (p,v)\in T_{x_0}F\times E_F \mid (p,\pi_{E_F}(v))\in A_0 \},\qquad \FF_0=\{pts\}\times \FF_{F}.
		\]
		Moreover, $\mathcal T_\alpha$ is given by $(p,\eta_F(z,s))\mapsto \widetilde{\mathcal E}_\alpha(z,x)$, where $x= \chi_0(p,s)$. In particular, the induced quotient map $A_0\lra A_\alpha$ is given by $\chi_\alpha^{-1}\circ \chi_0$. An analogous construction is obtained by replacing $\alpha$ with $\beta$. Hence, we have a foliated diffeomorphism $\mathcal T_\beta \colon \mathcal U_0\lra \mathcal N_\beta$, where $\mathcal N_\beta$ is a saturated tubular neighborhood of the leaf of $(\mathcal U_\beta,\FF_\beta)$ with quotient coordinate $(a_\beta,u_\beta)=\chi_\beta^{-1}(x_0)$. The induced quotient map of $\mathcal T_\beta$ is $\chi_\beta^{-1}\circ \chi_0 \colon A_0\lra A_\beta$. In particular, on $\mathcal N_\beta$ we have
		\[
			\mathcal T_\alpha\circ \mathcal T_\beta^{-1} \widetilde{\mathcal E}_\beta(z,x)=\widetilde{\mathcal E}_\alpha(z,x).
		\]
		This implies that the transition maps $G_{\alpha\beta}=\mathcal E_\alpha\circ \mathcal E_\beta^{-1}$ are smooth and foliated. Their induced quotient maps are $\chi_\alpha^{-1}\circ\chi_\beta$. The cocycle conditions $G_{\alpha\beta}^{-1}=G_{\beta\alpha}$ and $G_{\alpha\beta}\circ G_{\beta\gamma}=G_{\alpha\gamma}$ follow immediately.
	\end{proof}

	We claim that $M(\mathcal D)$ is Hausdorff. Indeed, points with different projections to $C$ can be separated by inverse images of disjoint open sets in $C$. Points with the same projection belong to one common open chart, where they can be separated. It is also clear that $M(\mathcal D)$ is second countable, since each $\mathcal U_\alpha$ is. It follows that $M(\mathcal D)$ has the structure of a smooth manifold.
	
	The local foliations $\FF_\alpha$ agree under the transitions. They define a smooth singular foliation whose leaves are exactly the sets $L_x=\Psi(L_0\times\{x\})$. In particular, all leaves are connected and closed, since they are the fibers of the continuous projection
	\[
	\pi \colon M(\mathcal D)\lra C,\qquad [z,x]\mapsto x.
	\]
	For $x\in F$, the map $\phi_F(z)\mapsto[z,x]$ is a diffeomorphism from $L_F$ onto $L_x$. This follows in a centered $F$-chart, where it is the identification with the zero section. The quotient map $\Psi \colon L_0\times C\lra M(\mathcal D)$ is smooth in the chamber coordinates, because its expression in $\mathcal U_\alpha$ is $\widetilde{\mathcal E}_\alpha$. On $L_0\times c$ it is a diffeomorphism onto the regular part. For fixed $z$, the maps $\iota_z \colon C\lra M(\mathcal D)$ given by $x\mapsto \Psi(z,x)$ are immersions that meet all the leaves of $\FF(\mathcal D)$.

	We now construct a complete Riemannian metric $\mathtt g$ on $M(\mathcal D)$ such that $(M(\mathcal D),\FF(\mathcal D))$ is a polar singular Riemannian foliation, with respect to $\mathtt{g}$ so that its leaf space $M(D)^\ast$ is isometric to $C$. By following the proof of \cite[Lemma 3.6]{CoFePe23}, or following the proof of \cite[Lemma 23]{MenRad19} using that there are no conjugate points in $C_\alpha$ we obtain a smooth basic partition of unity $\{\rho_\alpha\}$ subordinated to the cover $\{\mathcal O_\alpha\}$.
	
	Recall that each foliated chart $(\mathcal U_\alpha,\FF_\alpha)$ carries a Riemannian metric $\mathtt h_\alpha$ for which $\FF_\alpha$ is a locally polar foliation and the leaf space $\mathcal U_\alpha^\ast$ is isometrically identified with $A_\alpha$. By means of the exponential chart $\chi_\alpha \colon A_\alpha\lra C_\alpha$, we may pull-back the Riemannian metric on $C$, restricted to $C_\alpha$ to a new metric on $A_\alpha$. By \th\ref{extendingthemetric}, there exists a Riemannian metric $\mathtt g_\alpha$ on $\mathcal U_\alpha$ adapted to $\FF_\alpha$ for which $\FF_\alpha$ is locally polar and the leaf space is isometrically identified with $C_\alpha$. Using the partition of unity $\{\rho_\alpha\}$, we may glue the local metrics $\mathtt g_\alpha$ to obtain a global Riemannian metric $\mathtt g$ on $M(\mathcal D)$. Note that $G_{\beta\alpha}$ sends a horizontal tangent vector in $(\mathcal U_\alpha,\mathtt g_{a})$ to a horizontal tangent vector in $(\mathcal U_{\beta},\mathtt g_{\beta})$. Therefore, the global metric $\mathtt g$ on $M(\mathcal D)$ is adapted to $\FF(\mathcal C)$; i.e.\ $(M( \mathcal D),\FF( \mathcal D))$ is a singular Riemannian foliation. In particular, on each chart $\mathcal U_\alpha$, the horizontal distribution on the regular stratum with respect to $\mathtt g$ coincides with the horizontal distribution on the regular stratum with respect to $\mathtt g_\alpha$. This implies that $(M(\mathcal D),\FF(\mathcal D))$ is locally polar, and its leaf space $M(\mathcal D)^*$ is isometric to $C$. The same argument at the end of the proof of \th\ref{extendingthemetric} shows that $\mathtt g$ is complete.

	Every leaf has trivial leaf holonomy. Indeed, any leaf is contained in a saturated chart $\mathcal U_\alpha$, where all leaf holonomy groups are trivial. In the universal covering $\widetilde \Sigma$ of a section, take a chamber $K$ for the lifted reflection group. Its map to $C$ is locally a chamber identification given by $K\lra K/(\widetilde W/\widetilde R)\cong C$. By \th\ref{leaf holonomy and lifted weyl group} trivial leaf holonomy implies that $\widetilde W/\widetilde R$ acts freely on $K$. Therefore, the map $K\lra C$ is a covering. Since  $C$ is simply connected, this covering has one sheet. Hence, $\widetilde W=\widetilde R$. This proves that the reconstructed foliation is Coxeter polar. This completes the proof.
\end{proof}
	\begin{rmk}\th\label{rmk chart of reconstr}
		We remark that within the proof of \th\ref{lem smooth overlaps} we have shown the following. Let $x\in C$ be an arbitrary point and let $F$ be the face containing $x$. Consider a sufficiently small normal exponential chart $\chi \colon A\lra O$ at $x$. Then, a saturated tubular neighborhood of the leaf $L_x$ in $(M(\mathcal D), \FF(\mathcal D))$ is foliated diffeomorphic to $(\mathcal U_x,\FF_x)$, where
		\[
		\mathcal U_x=\{ (p,v)\in T_{x}F\times E_F \mid (p,\pi_{E_F}(v))\in A \},\qquad \FF_x=\{pts\}\times \FF_{F}.
		\]
		With respect to a linear chart metric $\mathtt h_x\vert_{T_xF}\times \mathtt g_{E_F}$ on $\mathcal U_x$, the leaf space $\mathcal U_x^\ast$ is isometric to $A$. With respect to the reconstructed metric $\mathtt g$ on $M(\mathcal D)$, the leaf space $\mathcal U_x^\ast$ is isometric to $O$.
	\end{rmk}
	
\subsection{Classification}

Now we prove the second statement of \th\ref{reconstruction thm}. We start with a Coxeter polar foliation $(M,\FF)$. Let $C$ be a chamber with which we identify the leaf space $M^\ast=C$. Let $\mathcal D$ denote the geometric weights of $C$. 

We will need the following lemma.

\begin{lem}\th\label{reconstructed-diffeo}
	A weight-preserving diffeomorphism $\Theta \colon (C,\mathcal D)\lra (C',\mathcal D')$ of legally weighted Coxeter domains induces a section-preserving foliated diffeomorphism
	\[
		\Phi \colon M(\mathcal D)\lra M(\mathcal D'),\qquad
		[z,x]\mapsto[f(z),\Theta(x)].
	\]
\end{lem}
\begin{proof}
	Recall that $f \colon L_0\lra L_0'$ is a diffeomorphism. For every face $F$, we have a Euclidean vector bundle isomorphism $\Phi_F \colon E_F\lra E'_{F'}$ covering the diffeomorphism $f_F \colon L_F\lra L'_{F'}$, where $F'=\Theta(F)$. Moreover, for $z\in L_0$ we have
	\[
	\phi_F(z)=\phi_F(z')
	\quad\text{ if and only if }\quad
	\phi'_{F'}(f(z))=\phi'_{F'}(f(z')).
	\]
	Thus the map $\Phi$ is well-defined and bijective.
	
	We prove smoothness in charts centered at $x\in F$ and $x'=\Theta(x)\in F'$. Write $\theta \colon K_xC\lra K_{x'}C'$ for the derivative of $\Theta$ at $x$. With respect to the splittings $K_{x}C=T_xF\oplus K_F^\perp$ and $K_{x'}C'=T_{x'}F'\oplus K_{F'}^\perp$, we write $\theta=(\theta_1,\theta_2)$. 
	Choose exponential charts $\chi \colon A\lra O\subset C$ and $\chi' \colon A'\lra O'\subset C'$ centered at $x$ and $x'$, respectively, where $A\subset K_xC$ and $A'\subset K_{x'}C'$. By \th\ref{rmk chart of reconstr}, we identify a tubular neighborhood of $L_x$ and $L'_{x'}$ in $M(\mathcal D)$ and $M(\mathcal D')$, respectively, with the models
	\[
	\mathcal U_x=\{ (p,v)\in T_{x}F\times E_F \mid (p,\pi_{E_F}(v))\in A \},\qquad \FF_x=\{pts\}\times \FF_{F}.
	\]
	and $(\mathcal U'_{x'},\FF'_{x'})$ analogously. In these charts, 
	the local expression of $\Phi$ is the continuous map
	\[
		(a,\eta_F(z,s))\longmapsto
		\bigl(\theta_1(a,s),
		\eta'_{F'}(f(z),\theta_2(a,s))\bigr).
	\]
	
	Let $R$ and $R'$ denote the finite reflection groups of the tangent spaces at $x$ and $x'$, acting trivially on $T_xF$ and $T_{x'}F'$, respectively.
	Since $\Theta$ is a reflection diffeomorphism, $\theta$ admits a smooth equivariant extension
	$R(A)\longrightarrow\widetilde R'(A')$, that we still denote by $\theta$. Let $D=(d\theta)_0 \colon T_xC\lra T_{x'}C'$, and take its orthogonal part·
	\[
	Q=D(D^*D)^{-1/2} \colon T_xF\oplus S_F\lra T_{x'}F'\oplus S'_{F'}.
	\]
	The map $D$ is equivariant. It follows that $D^*D$ commutes
	with $R$ and $Q$ is equivariant as well. By \th\ref{lem reflection diffeos}, $ Q=\ell\oplus\kappa ^\theta_F$ for some linear isometry $\ell \colon T_xF\lra T_{x'}F'$.
	In particular,
	$h=Q^{-1}\circ\theta=(h_1,h_2) \colon T_xC\lra T_{x'}C'$ 
	is $R$-equivariant. Define the smooth diffeomorphism
	\[
	B \colon T_xF\times E_F\lra T_{x'}F'\times E'_{F'},
	\qquad B(a,v)=(\ell(a),\Phi_F(v)).
	\]
	Next we set $H=B^{-1}\circ \Phi \colon \mathcal U_x\lra \mathcal U_x$. Since $B$ is a smooth foliated diffeomorphism, it remains only to prove that the $H$ is smooth. Note that we may write
	\[
		H(a,\eta_F(z,s))=(h_1(a,s),\eta_F(z,h_2(a,s)))
	\]
	
	Consider the $R$-invariant $1$-form on $R(A)\subset T_xC$ given by $\alpha_u(\zeta)=\langle h(u),\zeta\rangle=\langle \theta(u),Q\zeta\rangle$. By a theorem of Alexandrino and Gorodski (see
	\cite[Theorem 1.2]{AleGod07}), there exists a smooth basic $1$-form $\beta$ on $\mathcal U_x$ that extends $\alpha$. Here, we consider $A \subset T_xC$ as section of $(\mathcal U_x,\FF_x,\mathtt g_{x})$.
	
	Let $X$ be the vector field that is dual to $\beta$ with respect to $\mathtt g_x$.  Since $\beta$ is basic, $X$ is normal to the leaves of $\FF_x$. Therefore, $X$ is tangent to the fibers of $\mathcal U_x\lra L_x$. Hence, for every $b\in L_F$, $X$ may be regarded as a smooth function $T_xF\times (E_F)_b\lra (E_F)_b$. This function yields globally a smooth bundle map $\widetilde X \colon \mathcal U_x\lra \mathcal U_x$. We now prove that $\widetilde X=H$.
	
	For fixed $z\in L_0$, the cross-sections $j_z \colon A\lra \mathcal U_x$ given by $(a,s)\mapsto (a,\eta_F(z,s))$ extend by linearity to the immersion $R(A)\lra \mathcal U_{x}$ of a flat section of $\FF_x$ that we still denote by $j_z$. Since $\beta$ is basic and extends $\alpha$, we have $j_z^*\beta=\alpha$ for all $z\in L_0$. At a regular point $u=(a,s)$, this implies that
	$
	X_{j_z(u)}=(dj_z)_u\,h(u).
	$
	Because $j_z$ is linear inside the fibers of $\mathcal U_x$, we get
	\[
	\widetilde X(a,\eta_F(z,s))
	=(dj_z)_{(a,s)} h(a,s)=j_z(h_1(a,s),h_2(a,s)) =\bigl(h_1(a,s),\eta_F(z,h_2(a,s))\bigr).
	\]
	Therefore $\widetilde X=H$ on the regular stratum. Both maps are continuous, so this equality extends to the singular stratum by density. Thus $H$ is smooth, and so is $\Phi$ near $L_x$. Since $x$ was arbitrary, $\Phi$ is smooth.
	
	The same construction for the inverse weight-preserving diffeomorphism $\Theta^{-1} \colon C'\lra C$, yields the inverse $\Phi^{-1}$, which is again smooth, foliated and section preserving.
\end{proof}

Now we are ready to prove the recognition theorem for weighted leaf spaces. This is the second statement of \th\ref{reconstruction thm}.

\begin{thm}
	Let $(C,\mathcal D)$ be a legally weighted Coxeter domain. Let $(M(\mathcal D),\FF(\mathcal D))$ be the reconstructed foliation of $(C,\mathcal D)$. If $(M,\FF)$ is a Coxeter foliation whose weighted leaf space is weight-preserving diffeomorphic to $(C,\mathcal D)$, then $(M,\FF)$ is foliated diffeomorphic to $(M(\mathcal D),\FF(\mathcal D))$.
\end{thm}
\begin{proof}
	In view of \th\ref{reconstructed-diffeo}, we may assume that $(C,\mathcal D)$ is the chamber of $(M,\FF)$ with its geometric weights. We prove that the map 
	\[
	\mathscr R \colon M(\mathcal D)\lra M,\qquad \mathscr R(\Psi(z,x))=\eta(z,x)
	\]
	is a section-preserving foliated diffeomorphism, where $\eta \colon L_0\times C\lra M$ is the global end-point map used for the construction of the geometric weights.
	
	For $x\in F$, the map $\eta_x=\eta(\cdot,x)$ and $\phi_F=\eta_{x_F}$ have the same fibers by the uniqueness of face cross-sections. Thus $\mathscr R$ is well-defined and injective on each reconstructed leaf. It is surjective onto every leaf of $\FF$. Since it induces the identity on $C$, it is a bijection globally.
	
	Fix $x\in F$. Let $A$ be a sufficiently small open neighborhood of $0$ in $K_xC=T_xF\oplus K_F^\perp$. Consider an exponential chart $\chi \colon A\lra O\subset C$. By \th\ref{rmk chart of reconstr}, we have that a saturated tube near the leaf over $x$ in $M(\mathcal D)$ is given by
	\[
	\mathcal U_x=\{(a,v)\in T_xF\times E_F\mid (a,\pi^{E_F}v)\in A\} \qquad \FF_x=\{pts\}\times \FF_F,
	\]
	By \th\ref{th tubneigh of stratum}, there is a Euclidean bundle isomorphism $\mathcal P_F \colon F\times E_F\lra \nu N_{F}$. For $(a,v)\in \mathcal U$, write $b=\rho_F(v)$ and $y=\exp_x(a)$. Let $j_b \colon F\lra M$ be the face cross-section passing through $b$. We claim that the following expression for $\mathcal R$ holds in this neighborhood.
	\[
	\mathscr R (a,v)=
	\exp_{j_b(y)}\bigl(\mathcal P_F(\exp_x (a),v)\bigr).
	\]
	Indeed, for $v=\eta_F(z,s)$ both sides lie on the same chamber cross-section $\iota_z$ and have the quotient coordinate $\exp_y^C(s)$.  In the domain of definitions, all the maps appearing above are smooth and foliated. Thus both $\mathscr R$ and its inverse are smooth and foliated near every point of the leaf. Since the point $x$ and the face $F$ are arbitrary, then $\mathscr R$ is a smooth foliated diffeomorphism. Finally, for any $z\in L_0$, we have that $\mathscr R$ sends the chamber $\Psi(z,C)$ through $z$ to $\iota_z(C)$. Thus $\mathcal R$ preserves sections.
\end{proof}

\section{Relation with other known invariants}

In this section we describe how the weights system introduced here compare to other invariants in the literature that have been used to understand polar foliations.

\subsection{Codimension one foliations}

Let $M$ be a simply-connected compact Riemannian manifold that admits a  singular Riemannian foliation $\FF$ of codimension one. It is clear that $(M,\FF)$ is a Coxeter polar foliation. Moreover, the leaf space $M^\ast$ is isometric, up to rescaling the metric, to the unit interval $I=[0,1]$. The points in the open subinterval $(0,1)$ correspond to principal leaves. The endpoints $F_{-}=\{0\}$ and $F_+=\{1\}$ of $[0,1]$ correspond to singular leaves $L_{-}$ and $L_+$, respectively. Let $V_\pm$ be the normal space of $L_\pm$ at any point $p_{\pm}\in L_\pm$. The infinitesimal foliation $(V_{\pm},\FF_\pm)$ at $p_\pm$ is given by the concentric spheres on $V_\pm$. The tubular neighborhood of $L_{\pm}$ is, according to the Slice Theorem, foliated diffeomorphic to $E_\pm=P_{\pm}\times_{\mrm{O}(V_{\pm})}V_{\pm}$ for some principal $\mrm{O}(V_\pm)$-bundle $P_{\pm}$ over $L_\pm$. Let $D_\pm\lra L_\pm$ and $S_\pm\lra L_\pm$ be the corresponding (closed) disk subbundle and sphere subbundle of $E_\pm$, respectively, both of radius $\tfrac 1 2$. We have that $S_\pm$ is a principal leaf of $(E_\pm,\FF_\pm)$. Since all principal leaves are diffeomorphic, there exist diffeomorphisms $J_\pm \colon L_0\lra S_\pm$, where $L_0$ is the principal leaf in $(M,\FF)$ whose projection in $M^\ast$ is the point $\tfrac 1 2\in[0,1]$. Then, $\varphi\coloneqq J_+\circ J_-^{-1} \colon S_-\lra S_+$ is a diffeomorphism and we have a foliated diffeomorphism (see e.g. \cite{QianTang2015})
	\[ M \cong D_-\cup_{\varphi}D_+.	\] 
The system of weights proposed here are precisely the principal bundles $P_\pm\lra L_\pm$ and the diffeomorphisms $J_\pm \colon L_0\lra S_\pm$ defined there. With the same reference radii $r_\pm=\tfrac12$, their local end-point maps are
\[
\eta_\pm \colon L_0\times [0,\infty)\lra E_\pm,\qquad
\eta_\pm(z,s)=2sJ_\pm(z).
\]
The endpoint faces are not incident, so no compatibility condition couples these two weights. The reconstruction therefore gives exactly $M(\mathcal D)\cong D_-\cup_{\varphi}D_+$, with $\varphi=J_+\circ J_-^{-1}$ as before. This is the double disk construction discussed also in \cite{Galaz-Garcia} and \cite{Radeschi-doubledisk}. We point out that if the weights $J_\pm$ are modified to $J_\pm'$, then the modified diffeomorphism $\varphi'$ produces a reconstructed manifold $M(\mathcal D')$ which need not be diffeomorphic to $M(\mathcal D)$, this can be seen in \cite{QianTang2015}, where polar foliations on exotic spheres are constructed. 

\subsection{Homogeneous Coxeter polar foliations}

Since the aim of this work is to extend the work \cite{GroZi12} of Grove and Ziller to the setting of inhomogeneous foliations, it is natural to relate our results with theirs. We will briefly recall their main result (Theorem A in \cite{GroZi12}).

In \cite{GroZi12}, the authors define a polar $G$-manifold $M$ to be Coxeter polar if there are no exceptional orbits and for Weyl group $W(\Sigma)$ of any section $\Sigma$, the subgroup $W(\Sigma)$ stabilizing a Weyl Chamber $K$ is trivial. We remark that a chamber $K$ in \cite{GroZi12} refers to the fundamental domain of $R(\Sigma)$, in contrast to our definition, where we require $C$ to be a fundamental domain of the lifted reflection group $\widetilde R(\widetilde \Sigma)$. The notion of Coxeter polar presented here is stronger than the one presented in \cite{GroZi12}. The main difference is that our definition forces the orbit space $M^*=M/G$ to be simply connected. 

\begin{prop}\th\label{prop relation cox polar grozil}
	Let $G$ be a connected Lie group acting polarly on $M$. Let $\FF$ denote the associated homogeneous polar foliation. If $(M,\FF)$ is Coxeter polar as in \th\ref{def Cox polar}, then $M$ is Coxeter polar $G$-manifold in the sense of \cite{GroZi12}. Conversely, if $M$ is a Coxeter polar $G$-manifold in the sense of \cite{GroZi12}, then $\widetilde W/\widetilde R=\pi_1(M^*)$ and is Coxeter polar in the sense of \th\ref{def Cox polar} precisely when $M^*$ is simply connected. 
\end{prop}
\begin{proof}
	Write $K\subset \Sigma$ for a fundamental domain of $R=R(\Sigma)$ and write $C$ for the fundamental domain of $\widetilde R$ on $\widetilde \Sigma$.
	
	First suppose that $(M,\FF)$ is Coxeter polar in the sense of \th\ref{def Cox polar}. Since all leaf holonomy groups are trivial, there are no exceptional orbits. Moreover, $K=M/G$. Consequently, if $w\in W=W(\Sigma)$ preserves $K$, then for every $x\in K$, both $x$ and $w(x)$ lie in $K$ and represent the same $G$-orbit in the orbit space. Hence $w(x)=x$.
	Thus $w$ fixes the $K$ pointwise. Therefore the subgroup of $W$ preserving $K$ is trivial. Thus $(G,M)$ is Coxeter polar in the sense of \cite{GroZi12}.
	
	Now suppose that $(G,M)$ is Coxeter polar in the sense of \cite{GroZi12}. By Lemma 2.4 in \cite{GroZi12}, all the leaf holonomy groups are trivial. This implies that $C\lra K=C/(\widetilde W/\widetilde R)=M^*$ is a covering. Since $C$ is simply connected, we have that $C$ is the universal covering of $M^*$ and consequently $\pi_1(M^\ast)=\widetilde W/\widetilde R$. We have that $K=C$ if and only if $(M,\FF)$ is Coxeter polar in the sense of \th\ref{def Cox polar} if and only if $\pi_1(M^*)=1$.
\end{proof}

\begin{rmk}
	Given a closed polar foliation $(M,\FF)$ on a complete Riemannian manifold. The action of $\Gamma\coloneqq \widetilde W/\widetilde R$ on a chamber $C\subset \widetilde \Sigma$ satisfies $M^*=C/\Gamma$.  Since $C$ is simply connected, the $\Gamma$-action determines a surjective group homomorphism $\rho \colon \Gamma\lra \pi_1(M^*)$. The proof of \th\ref{prop relation cox polar grozil} suggests that the notion of Coxeter polar in \th\ref{def Cox polar} could be relaxed so as to call $(M,\FF)$ \emph{Coxeter polar} if $\rho \colon \Gamma\lra\pi_1(M^*)$ is an isomorphism. It would be interesting to see to which extent the results presented here hold for this relaxed notion. We remark that in this paper we use extensively the existence of global chamber cross-sections, which in this relaxed setting could potentially exist only locally.
\end{rmk}

Let $G$ be a connected Lie group acting in a Coxeter polar fashion on $M$ and assume that the orbit spaces is simply connected. Write $H$ for the principal isotropy. Observe that for any face $F$ of the orbit space, the isotropy $G_F$ of any point over $F$ is constant. 
Let $G\lra \mrm O(V_F)$ be the slice representation of any point over the face. Set $V_F^\perp$ to be the largest $G$-submodule of $V_F$ containing no non-zero fixed points. Choose a principal vector $v_F\in V_F^\perp$ with stabilizer $H$. The corresponding weights for the homogeneous Coxeter polar foliation $(M,\FF)$ obtained by the $G$-orbits have the form
\[
L_0=G/H,\qquad,\qquad L_F=G/G_F,\qquad
P_F=G\times_{G_F}H_F,\qquad 
J_F(gH)=[g,v_F]\in G\times_{G_F} V_F^\perp,
\]
where $G_F$ acts on $G$ by right multiplication and on $H_F$ by left multiplication inside $\mrm{O}(V_F^\perp)$. Note that by Lemma 2.4 of \cite{GroZi12}, the image of the (essential) slice representation $G_F\lra \mrm{O}(V_F^\perp)$ lies in $H_F$. In particular, $\phi_F(gH)=gG_F$. The associated bundle contains both the essential slice geometry and its attachment to the common principal orbit. This recovers the geometric data used in polar reconstruction by Grove and Ziller in \cite{GroZi12}.

\subsection{Products}

We point out that when we consider two polar foliations $(M_1,\FF_1)$ and $(M_2,\FF_2)$, with respective sections $\Sigma_1$, $\Sigma_2$, then  $(M_1\times M_2,\FF_1\times \FF_2)$ is a polar foliation with section $\Sigma_1\times \Sigma_2$ with respect to the product metric. Moreover, in the case when both $\FF_1$, and $\FF_2$ are Coxeter polar with respective weights $(C_1,\mathcal{D}_1)$ and $(C_2,\mathcal{D}_2)$ (see Subsection~\ref{SS: Geometric Weights}), then $\FF_1\times \FF_2$ is Coxeter polar, and the weights of $\FF_1\times \FF_2$ are given by the product $(C_1\times C_2, \mathcal{D}_1\times \mathcal{D}_2)$. This is due to the fact that the normal bundle of a product leaf $L_1\times L_2\in \FF_1\times \FF_2$ in $M_1\times M_2$ is the product of the normal bundles of each factor.

Simply-connected symmetric spaces of non-negative sectional curvature with polar foliations decompose as Riemannian products of polar manifolds by \cite[Theorem 1.2]{Lytchak12}. Given that polar foliations on simply-connected manifolds are Coxeter polar (see \th\ref{rmk simplyconn-coxeterpolar}), our invariants reduce to the ones of each factor. Lytchak also notes that the factors that have foliations of codimension $3$ are isometric to irreducible rank one symmetric spaces and the foliation lifts to a polar foliation of the round sphere. Such foliations can be decomposed into reducible factors \cite{Terng85}, and such factors are either homogeneous or belong to the OT-FKM family \cite{Thorb91,FKM}. Moreover, such a lift and decomposition can be combined with the legal weights of Subsection~\ref{SS: Geometric Weights} to get relationships between the weights of the irreducible factors of the sphere, and the ones of the factorization by Lytchak. Our work also classifies the rest of the factors, but does not give a list of models for these factors. Thus it remains an open problem to list all geometries admitting a hyperpolar foliation, and all geometries admitting Coxeter polar foliations of codimension $1$ or $2$ (see \cite{DominguezGorodski2018, DominguezRadeschi26, Wisendorf26}). 

\section{A legally weighted hyperbolic square with an inhomogeneous foliation}

The classical examples of inhomogeneous singular Riemannian foliations are the parallel foliations of isoparametric hypersurfaces of the round sphere. Most notably, the family of OT-FKM hypersurfaces (see \cite{CecilPatrick15}, \cite{Cecil-Chi} and \cite{Thorb22}) contains several inhomogeneous examples. One can take the cone of these foliations, thus obtaining a codimension-two infinitesimal polar foliation. The next example constructs the geometric weights of one member of this family.  

\begin{example}[An inhomogeneous foliation of codimension two]
	\label{ex-inhomogeneous-weighted-sector}
	Let $P_0,\ldots,P_3$ be symmetric endomorphisms of $\R^{16}$ satisfying
	$P_iP_j+P_jP_i=2\delta_{ij}\id$, and consider the isoparametric map $f \colon \R^{16}\lra \R$ defined by 
	\[
	f(x)=\|x\|^4-2\sum_{i=0}^3\langle P_i x,x\rangle^2.
	\]
	Consider the restriction of $f$ to $\S^{15}$. Its fibers define the inhomogeneous
	OT--FKM isoparametric foliation $\FF$ with multiplicities $(3,4)$;
	see \cite[Theorems~4.1 and~5.2]{FKM}. Let $(\R^{16},\GG)$ be the cone of this foliation; i.e. $\GG$ consists
	of the origin and the leaves $tL$, where $t>0$ and $L$ is a leaf of
	the spherical foliation $\FF$. Thus each leaf has a fixed radius. We now describe its geometric weights.

	Identify a linear
	section $S\subset \R^{16}$ with $\R^2$ so that, in polar coordinates of $\R^2$, the isoparametric map $f$ defined above satisfies  $f\vert_S(t\cos\theta,t\sin\theta)=t^4\cos(4\theta)$ . Then, a chamber is given by
	\[
	K=\{t(\cos\theta,\sin\theta) \mid t\geq0,\ 0\leq\theta\leq\tfrac\pi4\}.
	\]
	Choose the point $r=(\cos\tfrac\pi{12},\sin\tfrac\pi{12})\in K$. Its regular reference leaf is $L_0=X_r=f\vert_{S^{15}}^{-1}(\tfrac 12)$. The point $r$ satisfies condition (G) as one can readily check. For $z\in L_0$ write $I_z \colon \R^2\lra\nu_zL_0$ for the unique immersion of the section passing through $z$, so that $I_z(r)=z$.
	
	The singular faces are the vertex $o=\{0\}$ and the two open rays
	$F_i=\{ta_i \mid t>0\}$, where
	\[
	a_0=(1,0),\quad a_1=\tfrac1{\sqrt2}(1,1),\qquad
	n_0=(0,1),\quad n_1=\tfrac1{\sqrt2}(1,-1).
	\]
	Here $n_i$ is the unit inward wall normal to $F_i$. We identify $K_{F_i}^\perp$ with $[0,\infty)$ via the map $sn_i\lra s$. Under this identification the geometric weights are given by
	\[
	\begin{aligned}
		L_o&=\{\ast\}, & E_o&=\R^{16}, & J_o(z)&=z, & r_o&=r,\\
		L_{F_i}&=X_{a_i}, & E_{F_i}&=\nu^{\S^{15}}X_{a_i},
		& J_{F_i}(z)&=I_z(n_i), & r_{F_i}&=1.
	\end{aligned}
	\]
	The vertex model is $(\R^{16},\GG)$, and the fibers of $E_{F_0}$
	and $E_{F_1}$, of ranks $4$ and $5$, carry the foliations by
	concentric spheres. The vector $J_{F_i}(z)\in E_{F_i}$ has foot point $q_i(z)=I_z(a_i)$. Each $J_{F_i}$ is a diffeomorphism onto the
	unit sphere bundle:  its inverse is
	$(q,v)\mapsto\cos(d_i)q+\sin(d_i)v$, where
	$d_0=\pi/12$ and $d_1=\pi/6$.
	The only strict incidences between singular faces are $o\preceq F_i$.
	Taking $u=a_i$, their comparison data satisfy
	\[
	\rho_{F_i,o}=q_i=\phi_{F_i},\qquad
	\mathcal N_{F_i,o}=E_{F_i},\qquad
	J_{F_i,o}=J_{F_i}.
	\]
	Indeed, the corresponding ray stratum is $\R_{>0}X_{a_i}$,
	whose essential normal bundle along $X_{a_i}$ is
	$\nu^{\S^{15}}X_{a_i}$.
\end{example}

Finally, we use the example above to construct a $16$-dimensional manifold equipped with an inhomogeneous Coxeter polar foliation whose leaf space is a hyperbolic square.

\begin{example}[An inhomogeneous legally weighted hyperbolic square]
	\th\label{ex-inhomogeneous-weighted-square}
	Let $C$ be the regular geodesic square with angles $\pi/4$ in the
	hyperbolic plane of curvature $-1$. Note that $C$ is a compact Coxeter chamber \cite{AKLM07}. Label its four open edges cyclically with labels
	$0,1,0,1$.
	
	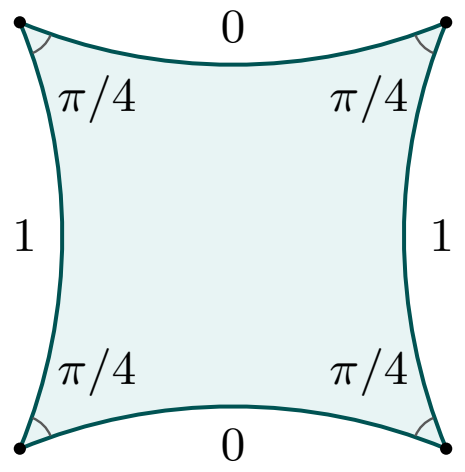
\begin{figure}[!htbp]
	\centering
	\begin{tikzpicture}[x=1cm,y=1cm,line width=.45pt,font=\footnotesize]
		\coordinate (A) at (-1.41, 1.41);
		\coordinate (B) at ( 1.41, 1.41);
		\coordinate (C) at ( 1.41,-1.41);
		\coordinate (D) at (-1.41,-1.41);
		
		\filldraw[fill=teal!9,draw=teal!65!black,line width=.75pt]
		(A) arc (-112.5:-67.5:3.686542)
		arc (157.5:202.5:3.686542)
		arc (67.5:112.5:3.686542)
		arc (-22.5:22.5:3.686542) -- cycle;
		
		\node at (0, 1.38) {$0$};
		\node at (1.38, 0) {$1$};
		\node at (0,-1.38) {$0$};
		\node at (-1.38,0) {$1$};
		
		\draw[black!65] (A) ++(292.5:.22) arc (292.5:337.5:.22);
		\draw[black!65] (B) ++(202.5:.22) arc (202.5:247.5:.22);
		\draw[black!65] (C) ++(112.5:.22) arc (112.5:157.5:.22);
		\draw[black!65] (D) ++(22.5:.22)  arc (22.5:67.5:.22);
		\node at (-.90, .90) {$\pi/4$};
		\node at ( .90, .90) {$\pi/4$};
		\node at ( .90,-.90) {$\pi/4$};
		\node at (-.90,-.90) {$\pi/4$};
		\fill (A) circle (1.15pt) (B) circle (1.15pt)
		(C) circle (1.15pt) (D) circle (1.15pt);
	\end{tikzpicture}
	\caption{Labeled hyperbolic square}
	\label{fig: hyperbolic square}
\end{figure}
	
	 We say that an edge $e$ is of type $i$ if its corresponding label is $i=0,1$. On $V=\R^{16}$, let $\GG$
	be the cone extension of the spherical OT--FKM foliation of Example \ref{ex-inhomogeneous-weighted-sector}. We keep the notation therein. In particular, we identify $V^*$ with the sector
	\[
	K=\{t(\cos\theta,\sin\theta) \mid t\geq0,\ 0\leq\theta\leq\tfrac\pi4\}.
	\]
	For $i=0,1$, we write $j_i$ for the diffeomorphism $J_{F_i} \colon L_0\lra S(\nu^{S^{15}}X_{a_i})$ of Example \ref{ex-inhomogeneous-weighted-sector}. At each vertex $v$, choose a linear isometry $A_v \colon \R^2\lra T_v\mathbb H^2$ taking $K$ onto the normal cone $K_v$ and the ray through $a_i$ onto the tangent ray of the incident edge of type $i$. Identify each edge normal cone $K_e$ with $[0,\infty)$ using its parallel unit inward normal as before. For every vertex $v$ and every edge $e$ of type $i$, prescribe
	\[
	\begin{aligned}
		L_v&=\{\ast\}, & E_v&=V, & J_v(z)&=z, & r_v&=A_vr,\\
		L_e&=X_{a_i}, & E_e&=\nu^{\S^{15}}X_{a_i},
		& J_e(z)&=j_i(z), & r_e&=1.
	\end{aligned}
	\]
	The vertex weight carries $\GG$;
	the edge bundles carry the foliations by concentric spheres in each
	fiber. Each edge uses the same bundle and attachment at both
	endpoints, with $\phi_e=q_i$.
	For an incidence $v\preceq e$, take $u=A_va_i\in \tau_{e,v}$. Since the edges are
	geodesic, $\kappa_{e,v}(1)=A_vn_i$; the section identifications in
	the vertex model are $I_z^v=I_z\circ A_v^{-1}$. Consequently,
	\[
	\begin{aligned}
		\rho_{e,v}(z)&=I_z^v(A_va_i)=q_i(z)=\phi_e(z),\\
		\mathcal N_{e,v}&=\nu^{\S^{15}}X_{a_i}=E_e,\\
		J_{e,v}(z)&=I_z^v(A_vn_i)=j_i(z)=J_e(z).
	\end{aligned}
	\]
	The normal-bundle identification is Euclidean: along $X_{a_i}$,
	the ray stratum $\R_{>0}X_{a_i}$ has essential normal bundle
	$\nu^{\S^{15}}X_{a_i}$. Thus the compatibility conditions hold identically at all eight vertex--edge incidences,
	and the weights are legal. By \th\ref{reconstruction thm}, there exists a compact $16$-dimensional manifold $M(\mathcal D)$
	with a complete Coxeter polar foliation of codimension two, whose leaf space is isometric to the negatively curved square $C$. This foliation contains exactly four point leaves. At every such point the infinitesimal foliation is linearly
	equivalent to $(\R^{16},\GG)$, hence
	foliated isometric to it by \th\ref{lem from isomor to isomet}. Hence the reconstructed foliation is inhomogeneous.
\end{example}

\begin{rmk}
    We point out that the foliation in \th\ref{ex-inhomogeneous-weighted-square} has, by construction, principal leaves that are the leaves of an irreducible OT-FKM foliation. The reconstructed foliation is not a product of two codimension-one foliations as the angles of incidence between adjacent faces would be of $\pi/2$.
\end{rmk}

\subsection*{Declaration on AI Usage.}\hfill\\
\noindent This paper is entirely the intellectual work of the authors. Large language models were used as for performing final grammar checks. The authors take full responsibility for the content of the manuscript.

		\bibliographystyle{siam}
		\bibliography{references}
	\end{document}